%% file: main.tex
\documentclass[11pt]{article}
\usepackage[a4paper,text={170mm,240mm},centering]{geometry}
\usepackage[affil-it]{authblk}
\usepackage{amsmath,amsthm,amssymb,thmtools,mathtools}
\usepackage{indentfirst}
\usepackage{enumitem}
\usepackage{graphicx}
\usepackage[colorlinks=true,linkcolor=blue,citecolor=red]{hyperref}

\newtheorem{theorem}{Theorem}[section]
\newtheorem{corollary}[theorem]{Corollary}
\newtheorem{lemma}[theorem]{Lemma}
\newtheorem{proposition}[theorem]{Proposition}
\theoremstyle{definition}
\newtheorem{definition}[theorem]{Definition}
\newtheorem{remark}[theorem]{Remark}

\numberwithin{equation}{section}

\allowdisplaybreaks[4]

\input{symbol.tex}

\begin{document}

\title{Weak Coupling Limit, Triviality and\\ Renormalized Solution of Elliptic $\Phi_4^4$ Model\\ with Explosive Boundary Condition}

\author{Chunrong Feng\thanks{chunrong.feng@durham.ac.uk}}
\author{Huaizhong Zhao\thanks{huaizhong.zhao@durham.ac.uk}}
\author{Yanpeng Zhi\thanks{yanpeng.zhi@durham.ac.uk}}

\affil{{\small Department of Mathematical Sciences, Durham University, DH1 3LE, U.K.}}

%%%%%%%%%%%%%%%%%%%%%%%%%%%%%%%%%%%%%%%%%%%%%%%%%%%%%%%%%%%%%%%%%%%%%

\maketitle

\begin{abstract}
We study the elliptic $\Phi^4_4$ equation driven by spatial white noise on a four-dimensional cube with explosive boundary data. After Wick renormalization, we construct a weak large solution for every real mass. Above a finite, noise-dependent mass threshold, we prove pathwise uniqueness. Boundary blow-up prevents direct testing by the difference of two solutions, but it produces a positive inverse-square potential which absorbs the error from differentiating the boundary cutoff. A sufficiently large mass controls the lower-order random terms.
In this large-mass regime, for a fixed Wick prescription, the non-linear remainder depends continuously on the mass and the enhanced noise in a boundary-weighted norm. When the mass and enhanced noise converge to an admissible pair, all solutions of the approximating remainder equations that satisfy the prescribed truncated boundary condition converge to the corresponding remainder.
For the unrenormalized equations with bounded noise intensities, the variance of the Gaussian component generates a linear damping term. Finite damping gives a deterministic large solution in the weak noise regime, while divergent damping gives a zero interior limit in the strong noise regime.

\medskip

\noindent
{\bf MSC2020 subject classifications:} 60H15; 60H17; 35J61


\end{abstract}

%%%%%%%%%%%%%%%%%%%%%%%%%%%%%%%%%%%%%%%%%%%%%%%%%%%%%%%%%%%%%%%%%%%%%

\section{Introduction}

We consider the boundary blow-up problem for the following elliptic stochastic partial differential equation (SPDE) with the cubic non-linearity on the four-dimensional hypercube $D=(0,\pi)^4$:
\begin{equation}
\label{eq:spde}
\left\{
\begin{aligned}
&-\xD u+au+u^3=\xs\xi && \text{in }D,\\
&u=\i && \text{on }\partial D.
\end{aligned}
\right.
\end{equation}
In the above, $a,\xs\in\R$ are constants and $\xi$ denotes a space white noise on $D$.

Equations of this form (commonly with other boundary conditions) occur in elliptic stochastic quantization of Euclidean fields. The dimensional reduction proposed by Parisi-Sourlas \cite{Parisi-Sourlas-1979} has been proved for related elliptic models under suitable assumptions in Albeverio-De Vecchi-Gubinelli \cite{Albeverio-DeVecchi-Gubinelli-2020,Albeverio-DeVecchi-Gubinelli-2021}. Here we study the effect of prescribing an infinite boundary value.

The deterministic theory suggests what boundary behaviour to expect.
Keller \cite{Keller-1957} initiated the discussion of such boundary condition for the partial differential equation (PDE), $-\xD u+h(u)=0$.
The corresponding inequality, $-\xD u+h(u)\les0$, was examined by Osserman \cite{Osserman-1957}.
The function $h:\R\to\R$ is usually assumed positive, increasing on some interval $[t,\i)$, and satisfies the Keller-Osserman condition:
\[
\int_{t}^{\i}\bigg(\int_t^{s}h(r)\d r\bigg)^{-\frac{1}{2}}\d s<\i.
\]
Obviously, the Keller-Osserman condition is true if $h(u)=u^p+au$ for any $p>1$ and $a\in\R$.

The solution attaining infinity on the boundary is often called a ``large solution''.
A special case $h(u)=u^{\frac{d+2}{d-2}}$ arises in conformal differential geometry, where existence and uniqueness of large solutions in smooth domains were proved by Loewner-Nirenberg \cite{Loewner-Nirenberg-1974}.
Marcus and V\'eron \cite{Marcus-Veron-1997,Marcus-Veron-2006} studied large solutions with a non-negative forcing term $f\ges0$ under hypotheses on the non-linearity and the domain. On a cube, the homogeneous equation $-\xD u+au+u^3=0$ has a unique positive large solution for every $a\in\R$, with blow-up of order $\dist(\bx,\partial D)^{-1}$ \cite[Corollary~2.3 and Theorem~2.5]{Marcus-Veron-1997}.
Garc\'ia-Meli\'an \cite{Garcia-Melian-2016} allowed the source term $f$ to change its sign in the domain, but required continuity and certain boundary behaviour of $f$ to prove existence and uniqueness.
The large solutions for elliptic equations with gradient terms were investigated in Leonori \cite{Leonori-2007}, for existence only.

An infinite boundary value also occurs in the Cole--Hopf formulation of the KPZ equation. At positive times, the logarithm of a positive solution of the multiplicative stochastic heat equation with zero Dirichlet data tends to $-\i$ at the endpoint \cite{Barraquand-Krajenbrink-LeDoussal-2020,Parekh-2022}. Gerencs\'er and Hairer developed solution theories for singular SPDEs on domains \cite{Gerencser-Hairer-2019} and identified a divergent boundary renormalization for certain parabolic equations with Neumann or Robin data \cite{Gerencser-Hairer-2022}.

A feature of our problem is that the solution itself blows up to $+\i$.
This poses two difficulties simultaneously: the cubic term must be renormalized,
and the boundary condition must be formulated for a distribution-valued
solution. The boundary blow-up also has a less obvious role in the
uniqueness proof. A lower bound on the blow-up rate produces a confining potential in the difference equation. This potential
absorbs the error from the boundary cutoff, whereas a sufficiently large
mass controls the remaining random terms.

The SPDEs driven by white noise, like \eqref{eq:spde}, are known to be singular in high dimensions.
Recall the regularity of spatial white noise $\xi$ is slightly worse than $-\frac{d}{2}$.
Solving the linear elliptic equation gains two derivatives. In dimension four, the linear part has negative regularity arbitrarily close to zero. Thus the ordinary cube of the solution has no pointwise meaning.
The usual theory of stochastic equations cannot apply (such as Da Prato-Zabczyk \cite{DaPrato-Zabczyk-1996,DaPrato-Zabczyk-2014}), and one must give a meaning to the cubic term. We do so below by means of Wick powers.

To see the relevant scales, consider \eqref{eq:spde} formally in dimension $d$. Let $r>0$ be a spatial scale tending to zero, and put
\[
D_r=\{\by:\bx_0+r\by\in D\},\qquad
\xi_r(\by)=r^{d/2}\xi(\bx_0+r\by).
\]
Then $\xi_r$ is white noise on $D_r$. The scaling of the linear part gives $U_r(\by)=r^{d/2-2}u(\bx_0+r\by)$, whereas the balance of the Laplacian and the cubic gives $V_r(\by)=ru(\bx_0+r\by)$. Their respective equations are formally
\[
\begin{aligned}
-\xD U_r+ar^2U_r+r^{6-d}U_r^3&=\xs\xi_r,\\
-\xD V_r+ar^2V_r+V_r^3&=\xs r^{3-d/2}\xi_r .
\end{aligned}
\]
Both scalings give the critical dimension $d=6$, and our setting $d=4$ is so-called subcritical. The first subcriticality makes the interior coercivity possible when mass $a$ is large enough.
The second subcritical scaling preserves the deterministic blow-up rate, and brings some boundary coercivity.

To reduce the roughness of \eqref{eq:spde}, truncate the Dirichlet-Laplacian eigenfunction expansion of $\xi$ at frequency $|\bk|\les n$, and this gives an approximating sequence of smooth Gaussian fields $\xi_n$, $n\in\Z_+$.
Then we deal with the following regularized equations:
\begin{equation}
\label{eq:spde-regularized}
\left\{
\begin{aligned}
&-\xD u_n+au_n+u_n^3=\xs_n\xi_n && \text{in }D,\\
&u_n=\i && \text{on }\partial D.
\end{aligned}
\right.
\end{equation}
As $\xi_n$ converges to $\xi$, we allow the intensity $\xs_n$ to vary, and study the asymptotic behaviour of their solutions $u_n$.
At this stage, the interior singularity disappears, and we care about the meaning of the infinite boundary value.
To tackle the issue, we introduce a notion of ``weak large solution'', which encodes boundary explosion through truncated boundary traces.
For the renormalized equation we impose this condition on the non-linear remainder. We use a weight comparable to $\dist(\bx,\partial D)$ to measure convergence up to the boundary.

We first investigate the limit of solutions $u_n$ of equation \eqref{eq:spde-regularized} without renormalization, and divide the analysis into two cases according to the noise strength:
\begin{equation}
\label{eq:noise-regime}
\lim_{n\to\i}\xs_n^2\log n
\left\{\begin{aligned}
&<\i&&\text{(weak noise)};\\
&=\i&&\text{(strong noise)}.
\end{aligned}\right.
\end{equation}
We then take unit noise intensity and subtract the divergent part of the cubic term. This gives the regularized equations
\begin{equation}
\label{eq:renormalized-regularized}
\left\{
\begin{aligned}
&-\xD u_n+au_n+\col u_n^3\col=\xi_n&&\text{in }D,\\
&u_n=\i&&\text{on }\partial D,
\end{aligned}
\right.
\end{equation}
where the Wick product is specified below.

In the weak noise regime, we prove the solutions of unrenormalized equations \eqref{eq:spde-regularized} converge to the large solution of a PDE.
The random fluctuation is weak enough that the limiting object is deterministic, but it is still strong enough to produce an additional linear damping term.
To see where the additional mass comes from, write $u_n=z_n+v_n$. Here $z_n$ solves $-\xD z_n=\xs_n\xi_n$ with zero Dirichlet data, and $v_n$ carries the explosive boundary condition.
In the expansion of $(z_n+v_n)^3$, writing $z_n^2=\col z_n^2\col+\E[z_n^2]$ gives the linear term $3\E[z_n^2]v_n$, whose coefficient converges to $3b/(8\pi^2)$ when $\xs_n^2\log n\to b$.
This limit solution is said to be the weak coupling limit of the elliptic $\Phi_4^4$ model with boundary blow-up.
See also Gabriel-Rosati-Zygouras \cite{Gabriel-Rosati-Zygouras-2025} and Hairer-L\^e-Rosati \cite{Hairer-Le-Rosati-2023} for weak coupling limits of Allen-Cahn equations with random initial data.
Our first main result is stated as below.

\begin{theorem}\label{thm:weak-coupling-limit}
Let $u_n$, $n\in\Z_+$, be weak large solutions to SPDE \eqref{eq:spde-regularized}.
Suppose
\[
\lim_{n\to\i}\xs_n^2\log n=b\in[0,\i).
\]
Then for any $s<0$, any $\psi\in W^{1,\i}(D)$ with $\psi(\bx)\sim\dist(\bx,\partial D)$ near the boundary,
\[
\lim_{n\to\i}\E\big[\lVe\psi u_n-\psi v\rVe_{W^{s,2}(D)}^2\big]=0,
\]
where $v$ is the large solution of the following PDE:
\begin{equation}
\label{eq:weak-coupling-limit}
\left\{
\begin{aligned}
&-\xD v+\bigg(a+\frac{3b}{8\pi^2}\bigg)v+v^3=0 && \text{in }D,\\
&v=\i && \text{on }\partial D.
\end{aligned}
\right.
\end{equation}
\end{theorem}

The conclusion connects to earlier work on stochastic Allen-Cahn and wave equations, see Hairer-Ryser-Weber \cite{Hairer-Ryser-Weber-2012} and Oh-Okamoto-Robert \cite{Oh-Okamoto-Robert-2020}.
These authors treated parabolic and hyperbolic equations on the two-dimensional torus. In our elliptic problem the sign-changing forcing may allow several solutions at the regularized level. There is no time variable to localize the evolution, while weighted energy estimates give compactness. The uniqueness of the deterministic large solution identifies the limit for every choice of $u_n$.

For the strong noise case, we prove the triviality for unrenormalized solutions of equations \eqref{eq:spde-regularized}.
The effective mass now diverges, and forces the interior limit to vanish although each approximation has infinite boundary values. The distance weight accounts for the prescribed blow-up rate, and gives convergence on the whole cube in the following sense.

\begin{theorem}
\label{thm:triviality}
Let $u_n$, $n\in\Z_+$, be weak large solutions of SPDE \eqref{eq:spde-regularized}.
If $\xs_n$ is uniformly bounded, and if
\[
\lim_{n\to\i}\xs_n^2\log n=\i,
\]
then for any $s<0$, any $\psi\in W^{1,\i}(D)$ with $\psi(\bx)\sim\dist(\bx,\partial D)$ near the boundary,
\[
\lim_{n\to\i}\E\big[\lVe\psi u_n\rVe_{W^{s,2}(D)}^2\big]=0.
\]
\end{theorem}

Theorems \ref{thm:weak-coupling-limit} and \ref{thm:triviality} identify two effects of the same variance term $3\E[z_n^2]$. In the weak coupling regime, it produces a finite shift of the mass; at fixed nonzero noise intensity it produces divergent damping, and the unrenormalized interior limit is zero. This explains the choice of Wick counterterm -- subtracting $3\E[z_n^2]u_n$ cancels precisely the linear term responsible for that damping. At unit noise intensity, we now ask whether the resulting renormalized equation admits a solution that retains the explosive boundary condition:
\begin{equation}
\label{eq:renormalized-spde}
\left\{
\begin{aligned}
&-\xD u+au+\col u^3\col=\xi && \text{in }D,\\
&u=\i && \text{on }\partial D.
\end{aligned}
\right.
\end{equation}

We return to the linear decomposition introduced above with $\xs_n\equiv1$, and introduce the Wick powers:
\[
\col z_n^2\col=z_n^2-\E[z_n^2],\qquad
\col z_n^3\col=z_n^3-3\E[z_n^2]z_n.
\]
Then one can show both of them have limits as distribution-valued random variables, denoted by $\col z^2\col$ and $\col z^3\col$.
Writing $u=z+v$, the non-linear term can be defined by
\[
\col u^3\col=\col(z+v)^3\col
=\col z^3\col+3\col z^2\col v+3zv^2+v^3.
\]
Accordingly, at the regularized level \eqref{eq:renormalized-regularized}, we have
\[
\col u_n^3\col=u_n^3-3\E[z_n^2]u_n.
\]
After this operation, the weighted estimates give a renormalized weak large solution for every real value of $a$.

\begin{theorem}
\label{thm:renormalized-solution}
On the probability space carrying $\xi$, there exists a $\sigma(\xi)$-measurable random distribution $u=z+v$ which is a renormalized weak large solution of SPDE \eqref{eq:renormalized-spde}.
More precisely, $z\in W^{s,\i}(D)$ a.s. for any $s<0$, and it solves
\[
\left\{
\begin{aligned}
&-\xD z=\xi&&\text{in }D,\\
&z=0&&\text{on }\partial D.
\end{aligned}
\right.
\]
For any $\psi\in W^{1,\i}(D)$ satisfying $0<\psi\les1$ in $D$ and $\psi(\bx)\sim\dist(\bx,\partial D)$ near the boundary, and any $\xg\ges4$,
\[
v\in W^{1,2}(D,\psi^{\xg})\cap L^4(D,\psi^{\xg})\qquad\text{a.s.}
\]
Moreover, $(v-k)^-\in W_0^{1,2}(D)$ a.s. for every $k\in\Z_+$, and $v$ is a large solution of
\begin{equation}
\label{eq:renormalized-limit}
\left\{
\begin{aligned}
&-\xD v+az+av+\col z^3\col+3\col z^2\col v+3zv^2+v^3=0&&\text{in }D,\\
&v=\i&&\text{on }\partial D.
\end{aligned}
\right.
\end{equation}
\end{theorem}

Solving $\Phi^4$ equations on tori $\T^d$ or whole Euclidean spaces $\R^d$ has been an important target for various theories of singular SPDEs.
The construction of local-in-time solutions for parabolic $\Phi_3^4$ models is an application of the framework of regularity structures developed by Hairer \cite{Hairer-2014}.
Subsequently, Catellier-Chouk \cite{Catellier-Chouk-2018} established a similar local-in-time result based on the method of paracontrolled distributions, while Kupiainen \cite{Kupiainen-2016} implemented Wilson's renormalization group analysis.
For global-in-time dynamics of parabolic $\Phi_d^4$ equations ($d=2,3$), we refer to Mourrat-Weber \cite{Mourrat-Weber-2017-2,Mourrat-Weber-2017-1}.
The existence of renormalized solutions of hyperbolic $\Phi_2^4$ equations was achieved by using the I-method in Gubinelli-Koch-Oh \cite{Gubinelli-Koch-Oh-2018}, Gubinelli-Koch-Oh-Tolomeo \cite{Gubinelli-Koch-Oh-Tolomeo-2022}.

Yet another work to address elliptic $\Phi_d^4$ models ($d=4,5$), facilitated by a localization technique, is presented in Gubinelli-Hofmanov\'a \cite{Gubinelli-Hofmanova-2019}.
A major difference is that they assumed the coefficient of the linear term is non-negative, where we allow $a$ to be negative and the boundary to be explosive.
We not only take care of the non-positivity of the operator $-\xD+a$, but also control the boundary singularity.

Nevertheless, it is natural to associate the uniqueness of renormalized solutions with the positivity of $-\xD+a$, but the singular coefficients, $z$, $\col z^2\col$ in equation \eqref{eq:renormalized-limit} indicate that a simple condition $a\ges0$ may not fulfil the need.
In \cite{Gubinelli-Hofmanova-2019}, the authors speculated the uniqueness of elliptic $\Phi_4^4$ models on the whole space is possible when $a$ is large.
Our uniqueness argument uses an ingredient that has no counterpart in the whole-space elliptic problem: a positive inverse-square potential created by the blow-up of the solution itself.
This is also distinct from the divergent boundary renormalization studied by \cite{Gerencser-Hairer-2022} for parabolic equations with Neumann or Robin boundary conditions.

Write $\rho(\bx)=\dist(\bx,\partial D)$, and let $v_1,v_2$ be the remainders of two solutions. Their difference may have infinite global energy. A rescaling technique gives
\[
\liminf_{\rho(\bx)\downarrow0}\rho(\bx)v_i(\bx)\ges\sqrt{2},\qquad i=1,2.
\]
This bound holds also at edges and corners. It implies $v_i\ges4/(3\rho)$ in a sufficiently thin boundary strip. A logarithmic Caccioppoli inequality controls the terms involving the Wick powers at a cost sublinear in $a$ and leaves three quarters of the potential $v_1^2+v_1v_2+v_2^2$. In the strip this fraction is at least $4/\rho^2$. It absorbs the error from differentiating the square of the distance cutoff, while a sufficiently large mass controls the loss in the interior.

\begin{theorem}\label{thm:uniqueness}
There is an event $\xO_0\in\xs(\xi)$ with $\P(\xO_0)=1$, and a $\xs(\xi)$-measurable random variable $a_*>0$ such that for every $\xo\in\xO_0$, $a_*(\xo)<\i$. For every $\xo\in\xO_0$ and every $a>a_*(\xo)$, the renormalized SPDE \eqref{eq:renormalized-limit} with the enhanced noise evaluated at $\xo$ admits at most one weak large solution in the class of Theorem~\ref{thm:renormalized-solution}.
\end{theorem}

In this large-mass regime, Corollary~\ref{cor:approximation-stability} shows that the remainder depends continuously on the mass and enhanced noise on the admissible set $\AA$ and that approximating remainders satisfying the prescribed truncated boundary condition converge whenever the data tend to a pair in $\AA$.

We discuss possible generalisation of our results to higher odd powers $u^{2r+1}$ using higher Wick products.
However, there is essential difficulty for an extension in higher dimensions, especially the existence of renormalized solutions.
In a more singular case, existing approaches are able to prove the well-posedness of renormalized equations with some common boundary conditions.
The regularity structures and renormalization group method rely on the mild solution formulation, but the explosive boundary condition has no corresponding Green's functions.
If switching to the paracontrolled distributions, we need a proper paracontrolled ansatz that is compatible with boundary blow-up.
To reconcile these theoretical frameworks with the singular boundary behaviour is a non-trivial task, and is out of the scope.

This paper is organized as follows.
In Section \ref{sec:preliminaries}, we give some notations and inequalities.
In Section \ref{sec:regularized-equation}, we propose the notion of weak large solutions for stochastic elliptic PDEs driven by smooth noise.
In Section \ref{sec:weak-coupling-limit} and Section \ref{sec:triviality}, we analyse the convergence of regularized equations \eqref{eq:spde-regularized} without renormalization.
The former is concerned with the weak coupling limit in the weak noise case, and the latter deals with the interior triviality under the strong noise condition.
Section \ref{sec:renormalized-solution} constructs a renormalized solution of \eqref{eq:renormalized-spde}, and provides a non-trivial object for the elliptic $\Phi_4^4$ model with boundary blow-up.
Section~\ref{sec:regularity-renormalized-solution} proves local H\"older regularity and a pointwise boundary lower bound for the remainder \eqref{eq:renormalized-limit}, and Section~\ref{sec:uniqueness-renormalized-solution} uses coercive estimates to prove uniqueness.

\section{Preliminaries}\label{sec:preliminaries}

Firstly, we introduce some notation for the remainder of the paper.
We will use $C$ to denote a generic constant, which may vary from line to line.
For a real number $r$, write the positive part and negative part as $r^+:=\max\{r,0\}$, $r^-:=\max\{-r,0\}$, respectively.
Let $\sgn(r)$ represent the sign of $r$, and $\lfloor r\rfloor$ the greatest integer that is no greater than $r$.
For a real vector $\bv=(v_1,\dots,v_d)$, $\lve\bv\rve$ represents the usual Euclidean $2$-norm, while the $p$-norm is written as $\lve\bv\rve_p:=(\lve v_1\rve^p+\cdots+\lve v_d\rve^p)^{1/p}$.
The ball centred at $\bx$ with radius $r$ is denoted by $B_r(\bx)$, and $Q_r(\bx):=\bx+(-r,r)^d$ is a box.
A domain $D\subset\R^d$ is said to be Lipschitz, if its boundary $\partial D$ is locally a graph of a Lipschitz function, and we denote the Lebesgue measure of $D$ by $\lve D\rve$.
If $D'\subset D$ is a compact subdomain, we shortly write $D'\Subset D$.
For two real-valued functions $f(\bx)$ and $g(\by)$, the tensor product of them is defined by $(f\otimes g)(\bx,\by):=f(\bx)g(\by)$, and $f^{\otimes n}$ denotes the $n$-fold tensor product.
The norm of a Banach space $\X$ is denoted by $\lVe\cdot\rVe_{\X}$, and for the intersection of two Banach spaces $\X,\Y$, its norm is $\lVe\cdot\rVe_{\X\cap \Y}:=\lVe\cdot\rVe_{\X}+\lVe\cdot\rVe_{\Y}$.

\subsection{Function spaces}

In this part, we review the definitions regarding Sobolev spaces and Triebel-Lizorkin spaces that will be frequently used.
Let $D\subset\R^d$ be a bounded Lipschitz domain.
For $s\in\Z_+$, $1\les p<\i$, the Sobolev space $W^{s,p}(D)$ is defined as below:
\[
W^{s,p}(D)=\bigg\{f\in L^p(D) : \lVe f\rVe_{W^{s,p}(D)}:=\sum_{\bk\in\N^d,\lve\bk\rve_1\les s}\lVe\partial^{\bk}f\rVe_{L^p(D)}<\i\bigg\},
\]
where $\partial^{\bk}=\partial_{x_1}^{k_1}\cdots\partial_{x_d}^{k_d}$.
For the fractional order, if $0<s<1$ and $1\les p<\i$, then
\[
\begin{aligned}
W^{s,p}(D)=\bigg\{f\in L^p(D) :\ &\lVe f\rVe_{W^{s,p}(D)}:=\lVe f\rVe_{L^p(D)}
+\bigg(\iint_{D\times D}\frac{\lve f(\bx)-f(\by)\rve^p}{\lve\bx-\by\rve^{d+sp}}\d\bx\d\by\bigg)^{1/p}<\i\bigg\}.
\end{aligned}
\]
If $s=s'+\xk$ with $s'\in\Z_+$, $0<\xk<1$, and if $1\les p<\i$, then
\[
\begin{aligned}
W^{s,p}(D)=\bigg\{f\in W^{s',p}(D) :\ &\lVe f\rVe_{W^{s,p}(D)}:=\lVe f\rVe_{W^{s',p}(D)}
+\sum_{\bk\in\N^d,\lve\bk\rve_1=s'}\lVe\partial^{\bk}f\rVe_{W^{\xk,p}(D)}<\i\bigg\}.
\end{aligned}
\]

We denote by $C_c^{\i}(D)$ the space of compactly supported smooth functions on $D$, and $W_0^{s,p}(D)$ by the closure of $C_c^{\i}(D)$ in $W^{s,p}(D)$.
If $s<0$ and $1<p\les\i$, define $W^{s,p}(D)$ to be the dual space of $W_0^{-s,q}(D)$, with $q$ the conjugate exponent of $p$.
That is to say,
\[
W^{s,p}=\big(W_0^{-s,q}\big)^{\ast},\qquad\frac{1}{p}+\frac{1}{q}=1.
\]
Suppose $0\les s_1<s<s_2$, $p,p_1,p_2\in[1,\i]$, $\theta\in(0,1)$ satisfy $s=\theta s_1+(1-\theta)s_2$ and $\frac{1}{p}=\frac{\theta}{p_1}+\frac{1-\theta}{p_2}$.
According to Brezis-Mironescu \cite{Brezis-Mironescu-2018}, the interpolation inequality holds:
\begin{equation}
\label{eq:sobolev-interpolation}
\lVe f\rVe_{W^{s,p}(D)}\les C\lVe f\rVe_{W^{s_1,p_1}(D)}^{\theta}\lVe f\rVe_{W^{s_2,p_2}(D)}^{1-\theta},
\end{equation}
if and only if the following condition fails
\[
s_2\in\Z_+,\quad p_2=1,\quad s_2-s_1\les1-\frac{1}{p_1}.
\]
There is another estimation on multiplications in Sobolev spaces of negative order.
Let $0<s<t<1$ and $p\in(1,\infty)$.
By the definition of fractional Sobolev norms and H\"older's
inequality, we have
\begin{align*}
    \|g\xf\|_{W^{s,1}(D)}
    &\les \|g\|_{L^p(D)}
             \|\xf\|_{L^{p'}(D)}\\
    &\no{=}+
    \int_D\int_D
    \frac{|g(x)-g(y)||\xf(x)|}
         {|x-y|^{d+s}}\,dx\,dy
    +
    \int_D\int_D
    \frac{|g(y)||\xf(x)-\xf(y)|}
         {|x-y|^{d+s}}\,dx\,dy\\
    &\les C\Big(
        \|g\|_{W^{t,p}(D)}
        \|\xf\|_{L^{p'}(D)}
        +\|g\|_{L^p(D)}
        \|\xf\|_{W^{t,p'}(D)}
    \Big)\\
    &\les C\|g\|_{W^{t,p}(D)}
             \|\xf\|_{W^{t,p'}(D)},
\end{align*}
where $p'$ is the conjugate exponent of $p$, and the
penultimate inequality follows from $t>s$ and the
boundedness of $D$.
For $\xf\in C_c^\infty(D)$, we also have
$g\xf\in W_0^{s,1}(D)$ by approximation.
The dual representation then gives
\begin{equation}
\label{eq:sobolev-negative-multiplication}
    \|fg\|_{W^{-t,p}(D)}
    \les C\|f\|_{W^{-s,\infty}(D)}
          \|g\|_{W^{t,p}(D)}.
\end{equation}

Also, we say a function $f$ belongs to the local Sobolev space $W_{\loc}^{s,p}(D)$ if $f\in W^{s,p}(D')$ for any $D'\Subset D$.
The Kato inequality gives some information on the Laplacian of a locally integrable function (see Kato \cite{Kato-1972}).
If $u, f\in L_{\loc}^1(D)$ satisfies $-\xD u=f$ in the distributional sense, then
\begin{equation}
\label{eq:kato-inequality}
-\xD\lve u\rve\les\sgn(u)f,\qquad
-\xD u^+\les\one_{\{u>0\}}f.
\end{equation}
The inequalities above also hold in the distributional sense, when acting on non-negative test functions.
Let $\psi\in L_{\loc}^1(D)$ be a weight function satisfying $\psi>0$ on $D$.
Then the weighted Sobolev spaces $W^{s,p}(D,\psi)$ can be defined likewise.
If $s\in\Z_+$,
\[
\lVe f\rVe_{W^{s,p}(D,\psi)}:=\sum_{\bk\in\N^d,\lve\bk\rve_1\les s}\bigg(\int_D\psi(\bx)\big\lve\partial^{\bk}f(\bx)\big\rve^p\d\bx\bigg)^{1/p};
\]
if $0<s<1$,
\[
\lVe f\rVe_{W^{s,p}(D,\psi)}:=\bigg(\int_D\psi(\bx)\lve f(\bx)\rve^p\d\bx\bigg)^{1/p}+\bigg(\iint_{D\times D}\psi(\bx)\frac{\lve f(\bx)-f(\by)\rve^p}{\lve\bx-\by\rve^{d+sp}}\d\bx\d\by\bigg)^{1/p};
\]
or if $s=s'+\xk$ with $s'\in\Z_+$, $0<\xk<1$,
\[
\lVe f\rVe_{W^{s,p}(D,\psi)}:=\lVe f\rVe_{W^{s',p}(D,\psi)}
+\sum_{\bk\in\N^d,\lve\bk\rve_1=s'}\lVe\partial^{\bk}f\rVe_{W^{\xk,p}(D,\psi)}.
\]
From now on, we take $\psi\in W^{1,\i}(D)$ with $0<\psi\les1$ in $D$ and decaying like the distance function to the boundary, $\psi(\bx)\sim\dist(\bx,\partial D)$ near $\partial D$.
In particular, the weight will be some power $\psi^{\xg}$, with $\xg>0$.

When the domain $D=(0,\pi)^d$, we may utilize the Fourier expansion of a function:
\[
f(\bx)=\sum_{\bk\in\Z^d}\fht(\bk)\e^{2\iu\bk\cdot\bx},\qquad
\fht(\bk):=\frac{1}{\pi^d}\int_Df(\bx)\e^{-2\iu\bk\cdot\bx}\d\bx.
\]
Here opposite faces are identified for the Fourier expansion. For $s\ges0$ and $1<p<\i$ the corresponding periodic Bessel potential norm is given by
\[
H^{s,p}(D)=\bigg\{f\in L^p(D) : \lVe f\rVe_{H^{s,p}(D)}:=\bigg\lVe\sum_{\bk\in\Z^d}\big(1+4\lve\bk\rve^2\big)^{s/2}\fht(\bk)\e^{2\iu\bk\cdot\bx}\bigg\rVe_{L^p(D)}<\i\bigg\}.
\]
For $s<0$ and $1<p<\i$ we use the same Fourier multiplier on periodic distributions, or equivalently the dual of the full periodic space $H^{-s,p'}(D)$, with $1/p+1/p'=1$. The notation $W^{s,p}(D)$ continues to refer to the ordinary spaces on the open cube defined above.

Using Littlewood-Paley blocks, we can separate frequency modes of $f$ by defining
\[
f_j(\bx):=\sum_{\bk\in\Z^d}\chi_j(\bk)\fht(\bk)\e^{2\iu\bk\cdot\bx},\quad j\in\N,
\]
where $\chi_j$, $j\in\N$, is a dyadic partition of unity on $\R^d$.
This means $\chi_0$ is supported in the ball $B_2(\zero)$, $\chi_j$ is supported in the annulus $B_{2^{j+1}}(\zero)\setminus B_{2^{j-1}}(\zero)$ for $j\in\Z_+$, and $\sum_j\chi_j=1$.
For $s\in\R$, $1\les p,q<\i$ (or $p=q=\i$), periodic Triebel-Lizorkin spaces are defined as
\[
F_{p,q}^s(D)=\bigg\{f\in \DD'\big((\R/\pi\Z)^d\big) : \lVe f\rVe_{F_{p,q}^s(D)}:=\big\lVe(2^{js}f_j)_{\ell_j^q}\big\rVe_{L^p(D)}<\i\bigg\}.
\]
Here, $(\cdot)_{\ell_j^q}$ denotes the norm of the $\ell^q$ space.
For $1<p,q<\i$ the duality for these spaces likewise uses periodic distributions and periodic test functions.
We recall the following identifications on the torus or on $\R^d$, with all spaces in each identity taken on the same domain \cite{Sickel-Triebel-1995,Triebel-2006,Triebel-2020}. For functions supported in a compact subdomain, the cube and periodic norms can be compared after localization. In particular, compactly supported $W^{1,2}$ tests in Section~\ref{sec:weak-coupling-limit} can be extended periodically.
\begin{itemize}
\item $W^{s,p}=H^{s,p}$, $s\in\Z,\ 1<p<\i$;
\item $H^{s,p}=F_{p,2}^s$, $s\in\R$, $1<p<\i$;
\item $W^{s,p}=F_{p,p}^s$, $s\in\R\setminus\Z$, $1<p<\i$;
\item $F_{1,2}^0\hookrightarrow L^1$ and $F_{p,2}^0=L^p$, $1<p<\i$.
\end{itemize}

\subsection{Probability spaces}

In the meantime, we need to work with a probability space $(\xO,\FF,\P)$.
We recall some basic tools from stochastic analysis, including Hermite polynomials, white noise, Wick renormalization and Wiener integrals (see Da Prato-Tubaro \cite{DaPrato-Tubaro-2023} for more details).
Let $H_n$, $n\in\Z_+$, be monic Hermite polynomials defined by the following series expansion:
\[
\e^{tx-t^2y^2/2}=\sum_{n=0}^{\i}\frac{t^n}{n!}H_n(x,y^2).
\]
We list a few of them,
\[
H_1(x,y^2)=x,\qquad
H_2(x,y^2)=x^2-y^2,\qquad
H_3(x,y^2)=x^3-3xy^2,\qquad
\dots
\]
Every monomial can be expressed by a Hermite expansion as follows:
\begin{equation}
\label{eq:monomial-hermite}
x^n=\sum_{k=0}^{\lfloor n/2\rfloor}\frac{n!}{2^kk!(n-2k)!}y^{2k}H_{n-2k}(x,y^2),
\end{equation}
and we note the last summand is $(n-1)!!y^n$ if $n$ is even, or $n!!y^{n-1}x$ if $n$ is odd.

A space white noise $\xi$ on a domain $D\subset\R^d$ is an isometry from $L^2(D)$ to the space of centred Gaussian random variables, namely
\[
\lan f,\xi\ran\sim\NN\big(0,\lVe f\rVe_{L^2(D)}^2\big),\qquad\E[\lan f,\xi\ran\lan g,\xi\ran]=\lan f,g\ran_{L^2(D)}.
\]
Suppose $D$ is bounded Lipschitz, and then we can write
\[
\xi=\sum_{k=1}^{\i}\eta_ke_k,
\]
where $\eta_k$, $k\in\Z_+$, is an independent sequence of $\NN(0,1)$-random variables, and $e_k$, $k\in\Z_+$, is an $L^2$-orthonormal basis consisting of eigenfunctions of $(-\xD)$ with the Dirichlet boundary condition on $D$.
Indeed, $\eta_k$ can be simply taken as $\xi(e_k)$ for all $k$.

If $X=\lan f,\xi\ran$ is a Gaussian variable with zero mean, we call the pairing as the Wiener integral $I_1(f)$.
For $n\in\Z_+$, the Wick renormalization $\col X^n\col$ is defined to be $H_n\big(X,\E(X^2)\big)$, which also equals the $n$-fold Wiener integral $I_n(f^{\otimes n})$.
For example,
\[
\col X\col=X,\qquad
\col X^2\col=X^2-\E(X^2),\qquad
\col X^3\col=X^3-3\E(X^2)X.
\]
Actually, Wick powers of different orders are orthogonal to each other, i.e.,
\[
\E\big[\big(\col X^m\col\big)\big(\col Y^n\col\big)\big]=\xd_{m,n}n!\big[\lan f,g\ran_{L^2(D)}\big]^n,\qquad
X=\lan f,\xi\ran,\ Y=\lan g,\xi\ran.
\]
Denote by $\HH_n$ the closed linear subspace in $L^2(\xO,\FF,\P)$ generated by random variables $\col\lan f,\xi\ran^n\col$, $f\in L^2(D)$.
Let $\HH_0$ be the set of constants accordingly.
We call the space $\HH_n$ the Wiener chaos of order $n$, and we have the It\^o-Wiener decomposition:
\[
L^2(\xO,\xs(\xi),\P)=\bigoplus_{n=0}^{\i}\HH_n.
\]
Due to Nelson \cite{Nelson-1973}, the following hypercontractivity property holds for $X\in\HH_n$ and $p\ges2$,
\begin{equation}
\label{eq:nelson-hypercontractivity}
\lVe X\rVe_{L^p(\P)}\les(p-1)^{n/2}\lVe X\rVe_{L^2(\P)}.
\end{equation}
We refer to Nualart \cite{Nualart-2006} for more information on Wiener spaces.

For $1\les p<\i$, $s\in\R$ and admissible $q\ges1$, the space $L^p(\xO;W^{s,q}(D))$ consists of strongly measurable $W^{s,q}(D)$-valued random variables satisfying
\[
\lVe\Phi\rVe_{L^p(\xO;W^{s,q}(D))}:=\Big(\E\big[\lVe\Phi\rVe_{W^{s,q}(D)}^p\big]\Big)^{1/p}<\i.
\]
We define $L^p(\xO;W_0^{s,q}(D))$ as a subspace of above, with the requirement that $\Phi\in W_0^{s,q}(D)$ almost surely.
A random distribution $\Phi$ belonging to $L^p(\xO;W_{\loc}^{s,q}(D))$ means $\Phi\in L^p(\xO;W^{s,q}(D'))$ for all $D'\Subset D$, and the weighted norm of $L^p(\xO;W^{s,q}(D,\psi))$ is defined by
\[
\lVe\Phi\rVe_{L^p(\xO;W^{s,q}(D,\psi))}:=\Big(\E\big[\lVe\Phi\rVe_{W^{s,q}(D,\psi)}^p\big]\Big)^{1/p}.
\]

\section{Elliptic SPDEs with boundary explosion}
\label{sec:regularized-equation}

Let $D\subset\R^d$ be a bounded Lipschitz domain, let $e_k$, $k\in\Z_+$, be eigenfunctions of the Dirichlet-Laplacian operator on $D$, and denote by $\xl_k$, $k\in\Z_+$, the corresponding eigenvalues.
Define the $n$-smoothing white noise on $D$ by $\xi_n:=\sum_{k=1}^n\eta_ke_k$ with $\eta_k\overset{\text{i.i.d.}}{\sim}\NN(0,1)$.
This part starts with an existence theorem of a solution to the following stochastic elliptic equation:
\begin{equation}\label{eq:m-boundary}
\left\{
\begin{aligned}
&-\xD u+au+\lve u\rve^{p-1}u=\xs_n\xi_n &&\text{in }D,\\
&u=m &&\text{on }\partial D,
\end{aligned}
\right.
\end{equation}
for fixed $m,n\in\N$.
We allow the coefficient $a$ to be negative here, so the uniqueness may not hold.
The exponent $p>1$ is loosened to be real values, because we focus on regularized equations with no need for renormalization at this moment.
The solutions we look for are weak in the Sobolev sense, as defined below.

\begin{definition}\label{def:weak-solution}
A random function $u\in L^2(\xO;W^{1,2}(D))\cap L^{p+1}(\xO\times D)$ is called a weak solution of equation \eqref{eq:m-boundary}, if $u-m\in L^2(\xO;W_0^{1,2}(D))$, and if for all $\xf\in L^2(\xO;W_0^{1,2}(D))\cap L^{p+1}(\xO\times D)$,
\[
\E\bigg[\int_D\big(\nabla u\cdot\nabla\xf+au\xf+\lve u\rve^{p-1}u\xf\big)\d\bx\bigg]
=\E\bigg[\int_D\xs_n\xi_n\xf\d\bx\bigg].
\]
\end{definition}

Our method is based on the classical one of sub-solutions and super-solutions, which was motivated by the well-known Perron arguments on sub-harmonic and super-harmonic functions.
The theory applied to semi-linear elliptic equations dates back to Nagumo \cite{Nagumo-1954}.
Via a comparison theorem, a solution is constructed as the limit function of a monotone sequence.
Notice that the compact embedding of usual Sobolev spaces no longer holds for random Sobolev spaces, and for example, $L^2(\xO;W^{1,2}(D))$ is not compactly embedded into $L^2(\xO\times D)$ (see Bally-Saussereau \cite{Bally-Saussereau-2004}).
The variational method, like Hess \cite{Hess-1974}, is not suitable here to find solutions.

\begin{lemma}\label{lem:m-boundary}
Let $D\subset\R^d$ be a bounded Lipschitz domain.
If $a\in L^{\i}(D)$ and $m\in\R$, then the SPDE \eqref{eq:m-boundary} has a weak solution in $L^2(\xO;W^{1,2}(D))\cap L^{p+1}(\xO\times D)$.
\end{lemma}

\begin{proof}
By translating the range of $u$, it suffices to consider the following equation
\[
\left\{
\begin{aligned}
&-\xD u+a(u+m)+\lve u+m\rve^{p-1}(u+m)=\xs_n\xi_n=:f &&\text{in }D,\\
&u=0 &&\text{on }\partial D.
\end{aligned}
\right.
\]
Define two $\R$-valued random variables by
\[
\uba:=\big(\lVe f\rVe_{L^{\i}(D)}+\lVe a\rVe_{L^{\i}(D)}\big)^{1/(p-1)}+\lve m\rve+1,\qquad
\ulb:=-\uba.
\]
Then we have $\uba,\ulb\in L^q(\xO)$ for all $q\ges1$, and the inequalities below hold,
\begin{align*}
&\left\{\begin{aligned}
&-\xD\uba+a(\uba+m)+\lve\uba+m\rve^{p-1}(\uba+m)\ges f &&\text{in }D,\\
&\uba\ges0 &&\text{on }\partial D;
\end{aligned}\right.\\
&\left\{\begin{aligned}
&-\xD\ulb+a(\ulb+m)+\lve\ulb+m\rve^{p-1}(\ulb+m)\les f &&\text{in }D,\\
&\ulb\les0 &&\text{on }\partial D.
\end{aligned}\right.
\end{align*}
Set $A:=p(\uba+\lve m\rve)^{p-1}+\lVe a\rVe_{L^{\i}(D)}$ to be another random variable, and beginning from $u_0=\uba$, we define inductively a sequence $u_k$ of random functions by
\[
\left\{\begin{aligned}
&-\xD u_k+Au_k=Au_{k-1}-a(u_{k-1}+m)-\lve u_{k-1}+m\rve^{p-1}(u_{k-1}+m)+f &&\text{in }D,\\
&u_k=0 &&\text{on }\partial D.
\end{aligned}\right.
\]
Since $A>0$, each of the solutions $u_k$ is uniquely determined.
To show the existence of a solution to SPDE \eqref{eq:m-boundary}, the rest of proof is divided into several steps.

(i) We first want to show that $\ulb\les u_k\les u_{k-1}\les\uba$ for any $k\in\Z_+$.
If $k=1$, the difference $u_1-\uba$ satisfies
\[
\left\{\begin{aligned}
&-\xD(u_1-\uba)+A(u_1-\uba)\les0 &&\text{in }D,\\
&u_1-\uba\les0 &&\text{on }\partial D.
\end{aligned}\right.
\]
According to the Maximum Principle, it follows $u_1\les\uba$.
For $\ulb-u_1$, its differential inequality becomes
\[
\left\{\begin{aligned}
&-\xD(\ulb-u_1)+A(\ulb-u_1)\les\big[A\ulb-a(\ulb+m)-\lve\ulb+m\rve^{p-1}(\ulb+m)\big] &&\\
&\no{-\xD(\ulb-u_1)+A(\ulb-u_1)\les[]}
-\big[A\uba-a(\uba+m)-\lve\uba+m\rve^{p-1}(\uba+m)\big] &&\text{in }D,\\
&\ulb-u_1\les0 &&\text{on }\partial D.
\end{aligned}\right.
\]
Notice the function, $u\mapsto Au-a(u+m)-\lve u+m\rve^{p-1}(u+m)$, is increasing on the interval $[\ulb,\uba]$, so the Maximum Principle also applies to this case.
By an inductive reasoning, there indeed holds $\ulb\les u_k\les u_{k-1}\les\uba$ for any $k\in\Z_+$.

(ii) Next, we want to show $u_k$ is bounded in $L^2(\xO;W_0^{1,2}(D))\cap L^{p+1}(\xO\times D)$.
Just test the equation of $u_k$ by itself, and it gives
\[
\begin{aligned}
\E\int_D\big(\lve\nabla u_k\rve^2+Au_k^2\big)
&=\E\int_D\big(Au_{k-1}u_k-a(u_{k-1}+m)u_k
-\lve u_{k-1}+m\rve^{p-1}(u_{k-1}+m)u_k+fu_k\big).
\end{aligned}
\]
By (i), the integrand on the right side is bounded by a power of $\uba$, which implies
\[
\sup_{k\in\Z_+}\E\int_D\lve\nabla u_k\rve^2<\i.
\]
At the same time, we have
\[
\sup_{k\in\Z_+}\E\int_D\lve u_k\rve^{p+1}\les\E\int_D\uba^{p+1}<\i.
\]

(iii) The final step is to construct a solution for SPDE \eqref{eq:m-boundary}.
The result in (i) tells that $u_k$ is decreasing, and thus, it converges pointwise to some $u$ on $\xO\times D$.
On the other hand, (ii) entails that $u_k$ has a weakly convergent subsequence in $L^2(\xO;W_0^{1,2}(D))$.
Still denote this subsequence by $u_k$, and its weak limit must be $u$.
This means $u\in L^2(\xO;W_0^{1,2}(D))$.
To see $u\in L^{p+1}(\xO\times D)$, we apply Fatou's lemma,
\[
\E\int_D\lve u\rve^{p+1}
\les\liminf_{k\to\i}\E\int_D\lve u_k\rve^{p+1}
\les\sup_{k\in\Z_+}\E\int_D\lve u_k\rve^{p+1}<\i.
\]
Take $\xf\in L^2(\xO;W_0^{1,2}(D))\cap L^{p+1}(\xO\times D)$ as a test function, and we have
\begin{equation}\label{pf:m-boundary-1}
\begin{aligned}
\E\int_D\nabla u_k\cdot\nabla\xf
&=\E\int_D\big(A(u_{k-1}-u_k)\xf-a(u_{k-1}+m)\xf
-\lve u_{k-1}+m\rve^{p-1}(u_{k-1}+m)\xf+\xs_n\xi_n\xf\big).
\end{aligned}
\end{equation}
Due to weak convergence,
\[
\lim_{k\to\i}\E\int_D\nabla u_k\cdot\nabla\xf=\E\int_D\nabla u\cdot\nabla\xf.
\]
Also, it follows from the dominated convergence theorem that
\begin{align*}
&\lim_{k\to\i}\E\int_D\big(A(u_{k-1}-u_k)\xf-a(u_{k-1}+m)\xf-\lve u_{k-1}+m\rve^{p-1}(u_{k-1}+m)\xf+\xs_n\xi_n\xf\big)\\
&\no{\lim_{k\to\i}\E\int_D}
=\E\int_D\big(-a(u+m)\xf-\lve u+m\rve^{p-1}(u+m)\xf+\xs_n\xi_n\xf\big).
\end{align*}
Taking the limit in \eqref{pf:m-boundary-1} results in
\[
\E\int_D\big(\nabla u\cdot\nabla\xf+a(u+m)\xf+\lve u+m\rve^{p-1}(u+m)\xf\big)=\E\int_D\xs_n\xi_n\xf.
\]
This means $u$ is actually a weak solution, so the proof is completed.
\end{proof}

Next, we switch the boundary condition to an explosive type, namely:
\begin{equation}\label{eq:i-boundary}
\left\{
\begin{aligned}
&-\xD u+au+\lve u\rve^{p-1}u=\xs_n\xi_n &&\text{in }D,\\
&u=\i &&\text{on }\partial D.
\end{aligned}
\right.
\end{equation}
Before proving a solution exists, we need to specify in which space we are seeking, and in what sense a solution blows up at the boundary.
Considering it attains infinity at the boundary, $u$ may not be integrable over $D$, and in this case, local Sobolev spaces turn out to be our choice, say $L^2(\xO;W_{\loc}^{1,2}(D))\cap L^{p+1}(\xO;L_{\loc}^{p+1}(D))$.
Once a solution is regular enough, the infinite boundary value can be interpreted in the sense of truncated boundary traces.
Now, we give the definition of weak large solutions to SPDE \eqref{eq:i-boundary}.

\begin{definition}\label{def:weak-large-solution}
We call a random function $u\in L^2(\xO;W_{\loc}^{1,2}(D))\cap L^{p+1}(\xO;L_{\loc}^{p+1}(D))$ is a weak large solution for equation \eqref{eq:i-boundary}, if $(u-k)^-\in L^2(\xO;W_0^{1,2}(D))$ for all $k\in\Z_+$, and if for $\xf\in L^2(\xO;W_0^{1,2}(D'))\cap L^{p+1}(\xO\times D')$ with some $D'\Subset D$,
\begin{align*}
\E\bigg[\int_D\big(\nabla u\cdot\nabla\xf+au\xf+\lve u\rve^{p-1}u\xf\big)\d\bx\bigg]
=\E\bigg[\int_D\xs_n\xi_n\xf\d\bx\bigg].
\end{align*}
\end{definition}

The following result justifies that our definition is a valid generalization of classical large solutions, which requires $u\in C^2(D)$ and $u(\bx)\to\i$ as $\dist(\bx,\partial D)\to0$.

\begin{proposition}
\label{prop:weak-large-solution-classical}
Let $D\subset\R^d$ be a bounded Lipschitz domain.
Suppose $a\in C^{0,\xa}(\Dba)$ with $\xa\in(0,1)$, and $u\in W_{\loc}^{1,2}(D)\cap L_{\loc}^{p+1}(D)$ is a distributional solution of the PDE:
\[
-\xD u+au+\lve u\rve^{p-1}u=0\quad\text{in }D.
\]
If $(u-k)^-\in W_0^{1,2}(D)$ for all $k\in\Z_+$, then $u$ is a classical large solution.
Moreover, $u$ is positive when $a\in\R$ is constant.
\end{proposition}

\begin{proof}
Firstly, we want to show $u\in C^2(D)$ by the interior regularity theory of elliptic operators.
Write $A=\lVe a^-\rVe_{L^{\i}(D)}$, and it follows from Kato's inequality that 
\[
-\xD\lve u\rve\les-a\lve u\rve-\lve u\rve^{p}\les A\lve u\rve.
\]
According to Gilbarg-Trudinger \cite[Theorem 8.17]{Gilbarg-Trudinger-2001}, Moser's iteration gives $u\in L_{\loc}^{\i}(D)$.
So we have $-\xD u=-au-\lve u\rve^{p-1}u\in L_{\loc}^{\i}(D)$.
By the Sobolev regularity lifting (see \cite[Theorem 8.8]{Gilbarg-Trudinger-2001}), there holds $u\in W_{\loc}^{2,2}(D)$.
The interior $L^q$ regularity lemma \cite[Lemma~9.16]{Gilbarg-Trudinger-2001} implies $u\in W_{\loc}^{2,q}(D)$ for $q\in(1,\i)$. Taking $q>d$ gives a locally Lipschitz $u$, so the right-hand side of the Poisson equation is locally $\xa$-H\"older continuous.
Then apply Schauder's theory \cite[Theorem 9.19]{Gilbarg-Trudinger-2001}, and we obtain $u\in C^{2,\xa}_{\loc}(D)$.

Secondly, we want to show $u(\bx)$ diverges as $\bx$ approaches the boundary $\partial D$.
For $k\in\Z_+$, set $w_k:=(k-u)^+\in W_0^{1,2}(D)$.
We observe from the Kato inequality \eqref{eq:kato-inequality} that
\[
-\xD w_k\les\one_{\{u<k\}}(au+\lve u\rve^{p-1}u)
\les\sup_{\bx\in D,\,t<k}\big(a(\bx)t+\lve t\rve^{p-1}t\big)=:C_k.
\]
Take $\xt\in C(\Dba)$ as the solution of $-\xD\xt=1$ with $\xt\rve_{\partial D}=0$.
Since $w_k-C_k\xt$ is sub-harmonic in $D$, it follows from the weak maximum principle that
\[
w_k\les C_k\xt,\qquad
u\ges k-C_k\xt.
\]
Let $\dist(\bx,\partial D)\to0$, and we have
\[
\liminf_{\dist(\bx,\partial D)\to0}u(\bx)\ges k.
\]
Then letting $k\to\i$ proves the uniform blow-up of $u$ near the boundary.

Thirdly, it remains to show $u>0$ when $a\in\R$ is constant.
By boundary blow-up, there is some interior point $\bx_0\in D$ at which the minimum $m:=\min_Du$ is attained, so we obtain $0\les\xD u(\bx_0)=am+\lve m\rve^{p-1}m$.
This implies that $m\ges-(a^-)^{1/(p-1)}$, and the strong maximum principle reinforces to $m>-(a^-)^{1/(p-1)}$.
If $a\ges0$, then $u$ is positive.
Now, suppose the constant $a<0$.
Let $h(t)$ solve the following ODE:
\[
h''=ah+\lve h\rve^{p-1}h,\qquad
\lim_{t\to-\i}h(t)=-(a^-)^{1/(p-1)},\qquad
\lim_{t\to\i}h(t)=(a^-)^{1/(p-1)},
\]
Such an increasing $h$ is obtained by integrating $h'=\sqrt{2(F(h)-F(b))}$, where $F(s)=as^2/2+|s|^{p+1}/(p+1)$ and $b=(-a)^{1/(p-1)}$. The two non-degenerate minima at $\pm b$ are reached only at infinite time.
Define
\[
g(t):=\min_{\bx\in D}(u(\bx)-h(x_1+t)).
\]
The function $g$ is continuous since $h'$ is bounded. We observe that $g(t)\to m+(a^-)^{1/(p-1)}>0$ as $t\to-\i$.
Assume $g(t_0)=0$ for some $t_0\in\R$, and the strong maximum principle gives $u(\bx)\equiv h(x_1+t_0)$, contradicting boundary blow-up.
Consequently $g(t)>0$ for all $t\in\R$.
Letting $t\to\i$ yields $u\ges(a^-)^{1/(p-1)}$ in $D$, which finishes the proof.
\end{proof}

We construct a weak large solution by letting the finite boundary value tend to infinity. The distance weight gives uniform integral bounds at the scale of the deterministic blow-up rate in Marcus-V\'eron \cite{Marcus-Veron-1997}. The zero traces of the negative truncations specify what boundary condition the limit satisfies.

\begin{proposition}\label{prop:i-boundary}
Let $D\subset\R^d$ be a bounded Lipschitz domain.
If $a\in L^{\i}(D)$, then the SPDE \eqref{eq:i-boundary} has a weak large solution $u\in L^2(\xO;W^{1,2}(D,\psi^{\xg}))\cap L^{p+1}(\xO;L^{p+1}(D,\psi^{\xg}))$ for any $\xg\ges\frac{2(p+1)}{p-1}$.
\end{proposition}

\begin{proof}
Let $u_0$, $u_m$, $m\in\Z_+$, be solutions of the following SPDEs:
\begin{align}
\label{eq:i-boundary-0}
&\left\{
\begin{aligned}
&-\xD u_0+au_0+\lve u_0\rve^{p-1}u_0=\xs_n\xi_n &&\text{in }D,\\
&u_0=0 &&\text{on }\partial D,
\end{aligned}
\right.\\
\label{eq:i-boundary-m}
&\left\{
\begin{aligned}
&-\xD u_m+a^+u_m+\lve u_m\rve^{p-1}u_m=a^-u_{m-1}+\xs_n\xi_n &&\text{in }D,\\
&u_m=m &&\text{on }\partial D,
\end{aligned}
\right.
\end{align}
The existence of weak solutions to \eqref{eq:i-boundary-0} and \eqref{eq:i-boundary-m} is guaranteed by Lemma~\ref{lem:m-boundary}, and we want to show $u_m$ has a limit which solves SPDE \eqref{eq:i-boundary}.

(i) The first step is to show that for any $m\in\Z_+$, $u_{m-1}\les u_m$.
Taking the difference of equations of $u_0$ and $u_1$, we obtain
\[
\left\{
\begin{aligned}
&-\xD(u_0-u_1)+a^+(u_0-u_1)+(\lve u_0\rve^{p-1}u_0-\lve u_1\rve^{p-1}u_1)=0 &&\text{in }D,\\
&u_0-u_1=-1 &&\text{on }\partial D.
\end{aligned}
\right.
\]
Test it by $(u_0-u_1)^+$, and this gives
\[
0\les\E\int_D\Big(\big\lve\nabla(u_0-u_1)^+\big\rve^2+a^+\big((u_0-u_1)^+\big)^2+(\lve u_0\rve^{p-1}u_0-\lve u_1\rve^{p-1}u_1)(u_0-u_1)^+\Big)=0.
\]
So we have $(u_0-u_1)^+=0$ and that $u_0\les u_1$ follows.
Using the method of induction, we assume $u_{m-1}\les u_m$ and need to show $u_m\les u_{m+1}$.
In the same manner, the difference $u_m-u_{m+1}$ satisfies
\begin{equation}\label{pf:i-boundary-1}
\left\{
\begin{aligned}
&-\xD(u_m-u_{m+1})+a^+(u_m-u_{m+1})&&\\
&\no{-\xD(u_m-u_{m+1})}
+(\lve u_m\rve^{p-1}u_m-\lve u_{m+1}\rve^{p-1}u_{m+1})=a^-(u_{m-1}-u_m) &&\text{in }D,\\
&u_m-u_{m+1}=-1 &&\text{on }\partial D.
\end{aligned}
\right.
\end{equation}
Testing by $(u_m-u_{m+1})^+$ yields
\begin{align*}
0&\les\E\int_D\Big(\big\lve\nabla(u_m-u_{m+1})^+\big\rve^2+a^+\big((u_m-u_{m+1})^+\big)^2\\
&\no{\les\E\int_D}
+(\lve u_m\rve^{p-1}u_m-\lve u_{m+1}\rve^{p-1}u_{m+1})(u_m-u_{m+1})^+\Big)\\
&=\E\int_Da^-(u_{m-1}-u_m)(u_m-u_{m+1})^+\les0.
\end{align*}
This implies $(u_m-u_{m+1})^+=0$ and $u_m\les u_{m+1}$.

(ii) The next step is to show $u_m$ is bounded in
\[
L^2(\xO;W^{1,2}(D,\psi^{\xg}))\cap L^{p+1}(\xO;L^{p+1}(D,\psi^{\xg})).
\]
Let $\psi\in W^{1,\i}(D)$ with $0<\psi\les1$ in $D$ and $\psi(\bx)\sim\dist(\bx,\partial D)$ near $\partial D$.
Test \eqref{eq:i-boundary-0} by $\psi^{\xg}u_0$, where $\xg>0$ is a constant to be determined later, and we obtain
\begin{equation}\label{pf:i-boundary-2}
\begin{aligned}
&\E\int_D\big(\psi^{\xg}\lve\nabla u_0\rve^2+a\psi^{\xg}u_0^2+\psi^{\xg}\lve u_0\rve^{p+1}\big)\\
&\quad=\E\int_D\big(\psi^{\xg}fu_0-\xg\psi^{\xg-1}u_0\nabla\psi\cdot\nabla u_0\big),
\qquad\text{with }f:=\xs_n\xi_n.
\end{aligned}
\end{equation}
It follows from Young's inequality that
\begin{align}
\label{pf:i-boundary-3}
\psi^{\xg}fu_0&\les\frac{1}{2}\psi^{\xg}f^2+\frac{1}{2}\psi^{\xg}u_0^2,\\
\label{pf:i-boundary-4}
-\xg\psi^{\xg-1}u_0\nabla\psi\cdot\nabla u_0&\les\frac{1}{2}\psi^{\xg}\lve\nabla u_0\rve^2+\frac{\xg^2}{2}\lVe\nabla\psi\rVe_{L^{\i}(D)}^2\psi^{\xg-2}u_0^2.
\end{align}
Set $\xg\ges\frac{2(p+1)}{p-1}$ such that $\xg-2\ges\frac{2\xg}{p+1}$.
Combining \eqref{pf:i-boundary-2}-\eqref{pf:i-boundary-4} and applying H\"older's inequality, we have
\begin{align*}
\E\int_D&\bigg(\frac{1}{2}\psi^{\xg}\lve\nabla u_0\rve^2+\psi^{\xg}\lve u_0\rve^{p+1}\bigg)\\
&\les\E\int_D\bigg(\frac{1}{2}f^2+\Big(\lve a\rve+\frac{1}{2}+\frac{\xg^2}{2}\lVe\nabla\psi\rVe_{L^{\i}(D)}^2\Big)\psi^{2\xg/(p+1)}u_0^2\bigg)\\
&\les\E\int_D\frac{1}{2}f^2+\Big(\lVe a\rVe_{L^{\i}(D)}+\frac{1}{2}+\frac{\xg^2}{2}\lVe\nabla\psi\rVe_{L^{\i}(D)}^2\Big)
\lve D\rve^{(p-1)/(p+1)}\bigg(\E\int_D\psi^{\xg}\lve u_0\rve^{p+1}\bigg)^{2/(p+1)}.
\end{align*}
By Young's inequality, the above means
\begin{align*}
\E\int_D&\bigg(\psi^{\xg}\lve\nabla u_0\rve^2+\frac{2p}{p+1}\psi^{\xg}\lve u_0\rve^{p+1}\bigg)\\
&\les\E\int_Df^2+\frac{p-1}{p+1}\lve D\rve\Big(1+2\lVe a\rVe_{L^{\i}(D)}+\xg^2\lVe\nabla\psi\rVe_{L^{\i}(D)}^2\Big)^{(p+1)/(p-1)}=:B_0.
\end{align*}
For $m\in\Z_+$, set $B_m$ to be a positive real number by the recursive formula
\begin{align*}
B_m&:=\lVe a\rVe_{L^{\i}(D)}\lve D\rve^{(p-1)/(p+1)}\bigg(\frac{(p+1)B_{m-1}}{2p}\bigg)^{2/(p+1)}+\E\int_Df^2\\
&\no{:=}
+\frac{p-1}{p+1}\lve D\rve\Big(1+\lVe a\rVe_{L^{\i}(D)}+\xg^2\lVe\nabla\psi\rVe_{L^{\i}(D)}^2\Big)^{(p+1)/(p-1)}.
\end{align*}
Now suppose $\E\int_D(\psi^{\xg}\lve\nabla u_{m-1}\rve^2+\frac{2p}{p+1}\psi^{\xg}\lve u_{m-1}\rve^{p+1})\les B_{m-1}$, and we want to show
\[
\E\int_D\bigg(\psi^{\xg}\lve\nabla u_m\rve^2+\frac{2p}{p+1}\psi^{\xg}\lve u_m\rve^{p+1}\bigg)\les B_m.
\]
The test function $\psi^{\xg}u_m$ acting on \eqref{eq:i-boundary-m} gives
\[
\begin{aligned}
&\E\int_D\big(\psi^{\xg}\lve\nabla u_m\rve^2+a^+\psi^{\xg}u_m^2+\psi^{\xg}\lve u_m\rve^{p+1}\big)\\
&\qquad=\E\int_D\big(a^-\psi^{\xg}u_{m-1}u_m+\psi^{\xg}fu_m
               -\xg\psi^{\xg-1}u_m\nabla\psi\cdot\nabla u_m\big).
\end{aligned}
\]
Apply Young's inequality to every summand on the right side, and we have
\begin{align*}
\E\int_D&\big(\psi^{\xg}\lve\nabla u_m\rve^2+a^+\psi^{\xg}u_m^2+\psi^{\xg}\lve u_m\rve^{p+1}\big)\\
&\les\E\int_D\bigg(\frac{1}{2}a^-\psi^{\xg}u_{m-1}^2+\frac{1}{2}a^-\psi^{\xg}u_m^2
+\frac{1}{2}\psi^{\xg}f^2+\frac{1}{2}\psi^{\xg}u_m^2\\
&\no{\les\E\int_D\bigg(}
+\frac{1}{2}\psi^{\xg}\lve\nabla u_m\rve^2+\frac{\xg^2}{2}\lVe\nabla\psi\rVe_{L^{\i}(D)}^2\psi^{\xg-2}u_m^2\bigg).
\end{align*}
It then follows from H\"older's inequality that
\begin{align}
\notag
\E\int_D&\bigg(\frac{1}{2}\psi^{\xg}\lve\nabla u_m\rve^2+\psi^{\xg}\lve u_m\rve^{p+1}\bigg)\\
\notag
&\les\E\int_D\bigg(\frac{1}{2}a^-\psi^{2\xg/(p+1)}u_{m-1}^2+\frac{1}{2}f^2
+\frac{1}{2}\Big(1+\lVe a\rVe_{L^{\i}(D)}+\xg^2\lVe\nabla\psi\rVe_{L^{\i}(D)}^2\Big)\psi^{2\xg/(p+1)}u_m^2\bigg)\\
\notag
&\les\frac{1}{2}\lVe a\rVe_{L^{\i}(D)}\lve D\rve^{(p-1)/(p+1)}\bigg(\E\int_D\psi^{\xg}\lve u_{m-1}\rve^{p+1}\bigg)^{2/(p+1)}+\E\int_D\frac{1}{2}f^2\\
\label{pf:i-boundary-5}
&\no{\les}
+\frac{1}{2}\Big(1+\lVe a\rVe_{L^{\i}(D)}+\xg^2\lVe\nabla\psi\rVe_{L^{\i}(D)}^2\Big)\lve D\rve^{(p-1)/(p+1)}\bigg(\E\int_D\psi^{\xg}\lve u_m\rve^{p+1}\bigg)^{2/(p+1)}.
\end{align}
Use Young's inequality to the last term, and there holds
\begin{align}
\notag
&\no{=}
\frac{1}{2}\Big(1+\lVe a\rVe_{L^{\i}(D)}+\xg^2\lVe\nabla\psi\rVe_{L^{\i}(D)}^2\Big)\lve D\rve^{(p-1)/(p+1)}\bigg(\E\int_D\psi^{\xg}\lve u_m\rve^{p+1}\bigg)^{2/(p+1)}\\
\label{pf:i-boundary-6}
&\les\frac{p-1}{2(p+1)}\lve D\rve\Big(1+\lVe a\rVe_{L^{\i}(D)}+\xg^2\lVe\nabla\psi\rVe_{L^{\i}(D)}^2\Big)^{(p+1)/(p-1)}+\frac{1}{p+1}\E\int_D\psi^{\xg}\lve u_m\rve^{p+1}.
\end{align}
Hence, we combine \eqref{pf:i-boundary-5} and \eqref{pf:i-boundary-6} to get an upper bound
\begin{align*}
\E\int_D&\bigg(\psi^{\xg}\lve\nabla u_m\rve^2+\frac{2p}{p+1}\psi^{\xg}\lve u_m\rve^{p+1}\bigg)\\
&\les\lVe a\rVe_{L^{\i}(D)}\lve D\rve^{(p-1)/(p+1)}\bigg(\frac{(p+1)B_{m-1}}{2p}\bigg)^{2/(p+1)}+\E\int_Df^2\\
&\no{=}
+\frac{p-1}{p+1}\lve D\rve\Big(1+\lVe a\rVe_{L^{\i}(D)}+\xg^2\lVe\nabla\psi\rVe_{L^{\i}(D)}^2\Big)^{(p+1)/(p-1)}
=B_m.
\end{align*}
Note that $B_m$ is a continued root, and by Jones \cite[Theorem 2]{Jones-1991}, $B_m$ is a bounded sequence.
Then we know
\[
\sup_{m\in\Z_+}\E\int_D\big(\psi^{\xg}\lve\nabla u_m\rve^2+\psi^{\xg}\lve u_m\rve^{p+1}\big)<\i.
\]

(iii) We turn to show that $u_m$ converges in $L^2(\xO;W^{1,2}(D,\psi^{\xg}))\cap L^{p+1}(\xO;L^{p+1}(D,\psi^{\xg}))$.
By statement (i), $u_m$ has a pointwise limit $u$ on $\xO\times D$.
Step (ii) tells us $\E\int_D\psi^{\xg}\lve u_m\rve^{p+1}$ is bounded uniformly in $m$, and Fatou's lemma gives $u\in L^{p+1}(\xO;L^{p+1}(D,\psi^{\xg}))$.
It follows from the Vitali convergence theorem that
\begin{equation}\label{pf:i-boundary-7}
\lim_{m\to\i}\E\int_D\psi^{2\xg/(p+1)}\lve u_m-u\rve^2=0.
\end{equation}
Consider the summation of \eqref{pf:i-boundary-1} from $m_1$ to $m_2-1$,
\[
\left\{
\begin{aligned}
&-\xD(u_{m_1}-u_{m_2})+a^+(u_{m_1}-u_{m_2})&&\\
&\no{-\xD(u_{m_1}-u_{m_2})}
+(\lve u_{m_1}\rve^{p-1}u_{m_1}-\lve u_{m_2}\rve^{p-1}u_{m_2})=a^-(u_{m_1-1}-u_{m_2-1}) &&\text{in }D,\\
&u_{m_1}-u_{m_2}=m_1-m_2 &&\text{on }\partial D.
\end{aligned}
\right.
\]
Take the test function $\psi^{\xg}(u_{m_1}-u_{m_2})$, repeat the procedure in \eqref{pf:i-boundary-2}-\eqref{pf:i-boundary-4}, and we have
\begin{align*}
&\E\int_D\big(\psi^{\xg}\lve\nabla(u_{m_1}-u_{m_2})\rve^2+\psi^{\xg}(\lve u_{m_1}\rve^{p-1}u_{m_1}-\lve u_{m_2}\rve^{p-1}u_{m_2})(u_{m_1}-u_{m_2})\big)\\
&\no{\E\int_D}
\les C\E\int_D\big(\psi^{\xg}(u_{m_1-1}-u_{m_2-1})^2+\psi^{2\xg/(p+1)}(u_{m_1}-u_{m_2})^2\big).
\end{align*}
Since $(\lve\xa\rve^{p-1}\xa-\lve\xb\rve^{p-1}\xb)(\xa-\xb)\ges2^{1-p}\lve\xa-\xb\rve^{p+1}$ for $\xa,\xb\in\R$, and since $\xg\ges\frac{2\xg}{p+1}$, there holds
\begin{align}
\notag
&\E\int_D\big(\psi^{\xg}\lve\nabla(u_{m_1}-u_{m_2})\rve^2+\psi^{\xg}\lve u_{m_1}-u_{m_2}\rve^{p+1}\big)\\
\label{pf:i-boundary-8}
&\no{\E\int_D}
\les C\E\int_D\big(\psi^{2\xg/(p+1)}(u_{m_1-1}-u_{m_2-1})^2+\psi^{2\xg/(p+1)}(u_{m_1}-u_{m_2})^2\big).
\end{align}
Putting \eqref{pf:i-boundary-7}, \eqref{pf:i-boundary-8} together, and we see that $u_m$ is a Cauchy sequence in
\[
L^2(\xO;W^{1,2}(D,\psi^{\xg}))\cap L^{p+1}(\xO;L^{p+1}(D,\psi^{\xg})).
\]
The limit must be $u$, so we get a stronger convergence
\[
\lim_{m\to\i}\E\int_D\big(\psi^{\xg}\lve\nabla(u_m-u)\rve^2+\psi^{\xg}\lve u_m-u\rve^{p+1}\big)=0.
\]

(iv) Lastly, we show the existence of a solution to SPDE \eqref{eq:i-boundary}.
Let $D'\Subset D$ be a compact subdomain, and let $\xf\in L^2(\xO;W_0^{1,2}(D'))\cap L^{p+1}(\xO\times D')$, then it acts on equation \eqref{eq:i-boundary-m} as below
\[
\E\int_D\big(\nabla u_m\cdot\nabla\xf+au_m\xf+\lve u_m\rve^{p-1}u_m\xf\big)
=\E\int_D\big(a^-(u_{m-1}-u_m)\xf+\xs_n\xi_n\xf\big).
\]
Letting $m$ goes to $\i$ results in
\[
\E\int_D\big(\nabla u\cdot\nabla\xf+au\xf+\lve u\rve^{p-1}u\xf\big)
=\E\int_D\xs_n\xi_n\xf.
\]
Also, we want to check $(u-k)^-\in L^2(\xO;W_0^{1,2}(D))$ for each $k\in\Z_+$.
Notice that $(u_m-k)^-\rve_{\partial D}=0$ for $m\ges k$, and use $(u_m-k)^-$ to test the equation of $u_m$.
We obtain
\begin{align}
\notag
\E\int_D\big\lve\nabla(u_m-k)^-\big\rve^2
&=\E\int_D\big(a^+u_m+\lve u_m\rve^{p-1}u_m-a^-u_{m-1}-\xs_n\xi_n\big)(u_m-k)^-\\
\notag
&\les\E\int_D\big(a^+k+k^p-a^-u_0-\xs_n\xi_n\big)(u_m-k)^-\\
\label{pf:i-boundary-9}
&\les\E\int_D\bigg(\frac{\xl_1}{2}\big((u_m-k)^-\big)^2+\frac{1}{2\xl_1}\big(a^+k+k^p-a^-u_0-\xs_n\xi_n\big)^2\bigg),
\end{align}
where the last line is from Young's inequality.
According to Poincar\'e's inequality, we have
\[
\xl_1\int_D\big((u_m-k)^-\big)^2\les\int_D\big\lve\nabla(u_m-k)^-\big\rve^2,
\]
and this yields
\[
\sup_{m\in\Z_+}\E\int_D\big\lve\nabla(u_m-k)^-\big\rve^2<\i.
\]
So $(u_m-k)^-$ is bounded in $L^2(\xO;W_0^{1,2}(D))$, and hence, it has a weakly convergent subsequence.
The weak limit must be $(u-k)^-$, and now we know $(u-k)^-$ belongs to $L^2(\xO;W_0^{1,2}(D))$.
This verifies $u$ is a weak large solution for SPDE \eqref{eq:i-boundary}.
\end{proof}

\section{Weak coupling limit}
\label{sec:weak-coupling-limit}

In the weak noise regime, the linear field tends to zero in negative Sobolev norms. Its variance still contributes to the equation for the remainder. In this section we compute the surviving term for the Dirichlet eigenfunctions on $D=(0,\pi)^4$.
Now we set the regularized noise as
\[
\xi_n=\sum_{\bk\in\Z_+^4,\lve\bk\rve\les n}\eta_{\bk}e_{\bk},
\]
where $e_{\bk}$, $\bk\in\Z_+^4$, are Dirichlet-Laplacian eigenfunctions on $D$ that form an $L^2$-orthonormal basis:
\[
\left\{
\begin{aligned}
&-\xD e_{\bk}=\lve\bk\rve^2e_{\bk}&&\text{in }D,\\
&e_{\bk}=0&&\text{on }\partial D,
\end{aligned}
\right.\qquad
e_{\bk}(\bx)=\left(\frac{2}{\pi}\right)^{2}\prod_{i=1}^4\sin(k_ix_i).
\]
And $\eta_{\bk}$, $\bk\in\Z_+^4$, are independent $\NN(0,1)$-random variables, or explicitly, $\eta_{\bk}=\xi(e_{\bk})$.

For our purpose, decompose the equation into two parts:
\begin{equation}\label{eq:weak-linear-part}
\left\{
\begin{aligned}
&-\xD z_n=\xs_n\xi_n&&\text{in }D,\\
&z_n=0&&\text{on }\partial D;
\end{aligned}
\right.
\end{equation}
\begin{equation}\label{eq:weak-nonlinear-part}
\left\{
\begin{aligned}
&-\xD v_n+a(z_n+v_n)+(z_n+v_n)^3=0&&\text{in }D,\\
&v_n=\i&&\text{on }\partial D.
\end{aligned}
\right.
\end{equation}
Then $u_n=z_n+v_n$, where $z_n$ and $v_n$, defined by \eqref{eq:weak-linear-part} and \eqref{eq:weak-nonlinear-part}, are the linear and non-linear components, respectively.
Driven by mollified white noise, $z_n$ is eventually singular when $n$ goes to infinity.
By contrast, $v_n$ is less singular inside the domain but has boundary blow-up.
Particularly, we have the expression of $z_n$:
\begin{equation}
\label{eq:weak-linear-explicit}
z_n=\xs_n\sum_{\bk\in\Z_+^4,\lve\bk\rve\les n}\lve\bk\rve^{-2}\eta_{\bk}e_{\bk}.
\end{equation}

We begin with an estimate of a lattice sum, which reveals the logarithmic divergence of the variance of the linear part.
The following lemma is analogous to Hairer-Ryser-Weber \cite[Lemma 3.2]{Hairer-Ryser-Weber-2012}.

\begin{lemma}\label{lem:error-bound}
For $n\in\Z_+$, $\theta\ges0$, there exists a constant $C>0$, independent of $n$ and $\theta$, such that
\[
\Bigg\lve\sum_{\bk\in\Z_+^4,\lve\bk\rve\les n}\frac{1}{(\theta+\lve\bk\rve^2)^2}-\frac{\pi^2}{16}\log\bigg(\frac{\theta+n^2}{\theta+1}\bigg)\Bigg\rve\les C\min\bigg\{1,\,\frac{n^2}{\theta+1}\bigg\}.
\]
\end{lemma}

\begin{proof}
By the positivity and monotonicity of the function $r\mapsto(\theta+r^2)^{-2}$, we have
\begin{equation}
\label{pf:error-bound-1}
\sum_{\bk\in\Z_+^4,\lve\bk\rve\les n}\frac{1}{(\theta+\lve\bk\rve^2)^2}
\les\frac{1}{(\theta+4)^2}+\frac{1}{16}\int_{\bx\in\R^4,1\les\lve\bx\rve\les n}\frac{\d\bx}{(\theta+\lve\bx\rve^2)^2},
\end{equation}
and
\begin{equation}
\label{pf:error-bound-2}
\sum_{\bk\in\Z_+^4,\lve\bk\rve\les n}\frac{1}{(\theta+\lve\bk\rve^2)^2}
\ges-4\sum_{\bk'\in\Z_+^3,\lve\bk'\rve\les n}\frac{1}{(\theta+\lve\bk'\rve^2)^2}+\frac{1}{16}\int_{\bx\in\R^4,2\les\lve\bx\rve\les n}\frac{\d\bx}{(\theta+\lve\bx\rve^2)^2}.
\end{equation}
In a similar fashion, we observe that
\begin{equation}
\label{pf:error-bound-3}
\sum_{\bk'\in\Z_+^3,\lve\bk'\rve\les n}\frac{1}{(\theta+\lve\bk'\rve^2)^2}
\les\frac{1}{(\theta+3)^2}+\frac{1}{8}\int_{\bx'\in\R^3,1\les\lve\bx'\rve\les n}\frac{\d\bx'}{(\theta+\lve\bx'\rve^2)^2}.
\end{equation}
Also, we can calculate the integrals by change of variables to polar coordinates,
\begin{equation}\label{pf:error-bound-4}
\begin{aligned}
\int_{\bx'\in\R^3,1\les\lve\bx'\rve\les n}\frac{\d\bx'}{(\theta+\lve\bx'\rve^2)^2}
&=\int_1^n\frac{r^2}{(\theta+r^2)^2}\d r\int_0^{\pi}\sin\phi_1\d\phi_1\int_0^{2\pi}\d\phi_2\\
&=2\pi\bigg(\frac{\arctan(n/\theta^{1/2})-\arctan(1/\theta^{1/2})}{\theta^{1/2}}-\frac{n}{\theta+n^2}+\frac{1}{\theta+1}\bigg),
\end{aligned}
\end{equation}
and
\begin{equation}\label{pf:error-bound-5}
\begin{aligned}
\int_{\bx\in\R^4,m\les\lve\bx\rve\les n}\frac{\d\bx}{(\theta+\lve\bx\rve^2)^2}
&=\int_m^n\frac{r^3}{(\theta+r^2)^2}\d r\int_0^{\pi}\sin^2\phi_1\d\phi_1\int_0^{\pi}\sin\phi_2\d\phi_2\int_0^{2\pi}\d\phi_3\\
&=\pi^2\bigg(\log(\theta+n^2)-\log(\theta+m^2)-\frac{n^2}{\theta+n^2}+\frac{m^2}{\theta+m^2}\bigg).
\end{aligned}
\end{equation}
On the one side, combining \eqref{pf:error-bound-1}, \eqref{pf:error-bound-5} gives
\[
\sum_{\bk\in\Z_+^4,\lve\bk\rve\les n}\frac{1}{(\theta+\lve\bk\rve^2)^2}-\frac{\pi^2}{16}\log\bigg(\frac{\theta+n^2}{\theta+1}\bigg)
\les\frac{1}{(\theta+4)^2}-\frac{\pi^2n^2}{16(\theta+n^2)}+\frac{\pi^2}{16(\theta+1)}\les\frac{C}{\theta+1}.
\]
On the other side, putting together \eqref{pf:error-bound-2}-\eqref{pf:error-bound-5} yields
\begin{align*}
&\no{=}
\frac{\pi^2}{16}\log\bigg(\frac{\theta+n^2}{\theta+1}\bigg)-\sum_{\bk\in\Z_+^4,\lve\bk\rve\les n}\frac{1}{(\theta+\lve\bk\rve^2)^2}\\
&\les\frac{4}{(\theta+3)^2}+\frac{\pi^2}{16}\bigg(\log\bigg(\frac{\theta+4}{\theta+1}\bigg)+\frac{n^2}{\theta+n^2}-\frac{4}{\theta+4}\bigg)\\
&\no{=}
+\pi\bigg(\frac{\arctan(n/\theta^{1/2})-\arctan(1/\theta^{1/2})}{\theta^{1/2}}-\frac{n}{\theta+n^2}+\frac{1}{\theta+1}\bigg)\\
&\les C\bigg(\frac{1}{\theta+1}+\frac{\arctan(n/\theta^{1/2})-\arctan(1/\theta^{1/2})}{\theta^{1/2}}+\frac{n^2}{\theta+n^2}\bigg)\\
&\les C\bigg(\frac{1}{\theta+1}+\min\bigg\{1,\frac{n}{\theta+1}\bigg\}+\min\bigg\{1,\frac{n^2}{\theta+1}\bigg\}\bigg).
\end{align*}
The desired bound is now obtained.
\end{proof}

Although the pointwise variance of $z_n$ may not vanish in the weak noise regime, its Wick powers are expected to vanish in Sobolev spaces of negative order.
The lemma below provides a quantitative estimate of this decay.

\begin{lemma}
\label{lem:weak-renormalization}
Let $z_n$ solve the SPDE \eqref{eq:weak-linear-part}.
Then for each $p\in\Z_+$, and any $s<0$, there is a constant $C>0$, independent of $n$, such that
\[
\E\big[\lVe\col z_n^p\col\rVe_{H^{s,2}(D)}^2\big]\les C\xs_n^{2p}.
\]
\end{lemma}

\begin{proof}
By the property of Wiener chaos decomposition, for each $\bj\in\Z^4$, we have
\[
\begin{aligned}
\E\left[
\left|
\int_D
\col z_n^p\col(\bx)\e^{-2\iu\bj\cdot\bx}\d\bx
\right|^2
\right]
&=
p!\xs_n^{2p}
\sum_{\substack{
\bk^{(1)},\ldots,\bk^{(p)}\in\Z_+^4\\
|\bk^{(1)}|,\ldots,|\bk^{(p)}|\les n
}}
\prod_{r=1}^p|\bk^{(r)}|^{-4}
\left|
\int_D
\prod_{r=1}^p e_{\bk^{(r)}}(\bx)
\e^{-2\iu\bj\cdot\bx}\d\bx
\right|^2.
\end{aligned}
\]
For $\xa_1,\ldots,\xa_p\in\Z_+$ and $\xb\in\Z$, define
\[
    F_p(\xa_1,\ldots,\xa_p,\xb)
    :=
    \int_0^\pi
    \prod_{r=1}^p\sin(\xa_{r} t)\e^{-2\iu\xb t}\d t.
\]
From the tensor-product structure of the eigenfunctions, it follows that
\[
    \E\left[
        \left|
            \int_D
            \col z_n^p\col(\bx)\e^{-2\iu\bj\cdot\bx}\d\bx
        \right|^2
    \right]
    \les
    C\xs_n^{2p}
    \sum_{\bk^{(1)},\ldots,\bk^{(p)}\in\Z_+^4}
    \prod_{r=1}^p|\bk^{(r)}|^{-4}
    \prod_{i=1}^4
    \left|
        F_p(k_i^{(1)},\ldots,k_i^{(p)},j_i)
    \right|^2.
\]
The definition of Bessel potential spaces gives
\[
    \begin{aligned}
    \E\big[
        \lVe\col z_n^p\col\rVe_{H^{s,2}(D)}^2
    \big]
    &\les
    C\xs_n^{2p}
    \sum_{\bj\in\Z^4}
    \sum_{\bk^{(1)},\ldots,\bk^{(p)}\in\Z_+^4}
    (1+4|\bj|^2)^s
    \prod_{r=1}^p|\bk^{(r)}|^{-4}
    \prod_{i=1}^4
    \left|
        F_p(k_i^{(1)},\ldots,k_i^{(p)},j_i)
    \right|^2.
    \end{aligned}
\]
According to the AM--GM inequality, for any $\bk\in\Z_+^4$, there holds $|\bk|^2\ges4(k_1k_2k_3k_4)^{1/2}$, and consequently, $|\bk|^{-4}\les(16k_1k_2k_3k_4)^{-1}$.
Meanwhile, since $s<0$, we have
\[
    (1+4|\bj|^2)^s
    \les
    \prod_{i=1}^4(1+j_i^2)^{s/4}.
\]
Combining the above inequalities, we obtain
\begin{align*}
    \E\big[
        \lVe\col z_n^p\col\rVe_{H^{s,2}(D)}^2
    \big]
    &\les
    C\xs_n^{2p}
    \sum_{\bj\in\Z^4}
    \sum_{\bk^{(1)},\ldots,\bk^{(p)}\in\Z_+^4}
    \prod_{i=1}^4
    \frac{
        (1+j_i^2)^{s/4}
        \left|
            F_p(k_i^{(1)},\ldots,k_i^{(p)},j_i)
        \right|^2
    }{
        k_i^{(1)}\cdots k_i^{(p)}
    }
    \\
    &=
    C\xs_n^{2p}
    \left(
        \sum_{\xb\in\Z}
        \sum_{\xa_1,\ldots,\xa_p\in\Z_+}
        (1+\xb^2)^{s/4}
        \frac{|F_p(\xa_1,\ldots,\xa_p,\xb)|^2}
        {\xa_1\cdots \xa_p}
    \right)^4.
\end{align*}

Therefore, it remains to prove the convergence of
the following series
\[
    T_p(s)
    :=
    \sum_{\xb\in\Z}
    \sum_{\xa_1,\ldots,\xa_p\in\Z_+}
    (1+\xb^2)^{s/4}
    \frac{|F_p(\xa_1,\ldots,\xa_p,\xb)|^2}
    {\xa_1\cdots \xa_p}.
\]
Using the exponential representation of the sine
function,
\begin{align*}
    F_p(\xa_1,\ldots,\xa_p,\xb)
    =
    \frac{1}{(2\iu)^p}
    \sum_{\bxd\in\{-1,1\}^p}
    \left(\prod_{r=1}^p\xd_{r}\right)
    \int_0^\pi
    \e^{\iu(\xd_1\xa_1+\cdots+
        \xd_p\xa_p-2\xb)t}\d t.
\end{align*}
By the Cauchy inequality,
\[
    |F_p(\xa_1,\ldots,\xa_p,\xb)|^2
    \les
    \sum_{\bxd\in\{-1,1\}^p}
    \left|
        \int_0^\pi
        \e^{\iu(\xd_1\xa_1+\cdots+
            \xd_p\xa_p-2\xb)t}\d t
    \right|^2.
\]
Notice that, for any $m\in\Z$,
\[
    \int_0^\pi \e^{\iu mt}\d t
    =
    \begin{cases}
        \pi, & m=0,\\
        0, & m\neq0,\ m\text{ even},\\
        \dfrac{2\iu}{m}, & m\text{ odd}.
    \end{cases}
\]
In particular, there holds
\[
    \left|
        \int_0^\pi \e^{\iu mt}\d t
    \right|^2
    \les
    C(1+|m|)^{-2}.
\]
Define two non-negative sequences $g$ and $h$ on $\Z$ by
\[
    g(k):=\frac{1}{1+|k|},
    \qquad
    h(k):=\frac{1}{(1+|k|)^2}.
\]
It is clear that $g\in\ell^r(\Z)$ for all $r>1$, and $h\in\ell^1(\Z)$.
According to the above estimation of
$F_p(\xa_1,\ldots,\xa_p,\xb)$, it follows that
\begin{align*}
    T_p(s)
    &\les
    C\sum_{\xb\in\Z}
    \sum_{\bxd\in\{-1,1\}^p}
    \sum_{\xa_1,\ldots,\xa_p\in\Z_+}
    (1+\xb^2)^{s/4}
    \frac{
        h(\xd_1\xa_1+\cdots+
        \xd_p\xa_p-2\xb)
    }{\xa_1\cdots \xa_p}
    \\
    &=
    C\sum_{\xb\in\Z}
    \sum_{\xa_1,\ldots,\xa_p\in\Z\setminus\{0\}}
    (1+\xb^2)^{s/4}
    \frac{h(\xa_1+\cdots+\xa_p-2\xb)}
    {|\xa_1|\cdots|\xa_p|}.
\end{align*}
Since $|k|^{-1}\les 2g(k)$ for $k\neq0$, and since $h$ is an even sequence, we have
\begin{align*}
    T_p(s)
    &\les
    C\sum_{\xb\in\Z}
    (1+\xb^2)^{s/4}
    \sum_{\xa_1,\ldots,\xa_p\in\Z}
    h(2\xb-\xa_1-\cdots-\xa_p)
    \prod_{r=1}^p g(\xa_r)
    \\
    &=
    C\sum_{\xb\in\Z}
    (1+\xb^2)^{s/4}
    (g^{*p}*h)(2\xb),
\end{align*}
where $g^{*p}$ denotes the $p$-fold discrete convolution of $g$ with itself.

To estimate the last series, choose $q\in(1,\infty)$
sufficiently close to $1$ such that $sq'<-2$, where $\frac{1}{q}+\frac{1}{q'}=1$.
Set $r:=\frac{pq}{(p-1)q+1}$, so that $r>1$ and $\frac{p}{r}=p-1+\frac{1}{q}$.
It follows from Young's convolution inequality that
\[
    \lVe g^{*p}*h\rVe_{\ell^q(\Z)}
    \les
    \lVe g^{*p}\rVe_{\ell^q(\Z)}
    \lVe h\rVe_{\ell^1(\Z)}
    \les
    \lVe g\rVe_{\ell^r(\Z)}^p
    \lVe h\rVe_{\ell^1(\Z)}.
\]
Consequently, applying H\"older's inequality yields
\begin{align*}
    T_p(s)
    &\les
    C\left(
        \sum_{\xb\in\Z}
        (1+\xb^2)^{sq'/4}
    \right)^{1/q'}
    \left(
        \sum_{\xb\in\Z}
        |(g^{*p}*h)(2\xb)|^q
    \right)^{1/q}
    \\
    &\les
    C\left(
        \sum_{\xb\in\Z}
        (1+\xb^2)^{sq'/4}
    \right)^{1/q'}
    \lVe g^{*p}*h\rVe_{\ell^q(\Z)}
    \\
    &\les
    \left(
        \sum_{\xb\in\Z}
        (1+\xb^2)^{sq'/4}
    \right)^{1/q'}
    \lVe g\rVe_{\ell^r(\Z)}^p
    \lVe h\rVe_{\ell^1(\Z)}
    <\infty,
\end{align*}
where the convergence of the last series follows
from the choice of $q$.
This now implies that $\E\big[\lVe\col z_n^p\col\rVe_{H^{s,2}(D)}^2\big]\les C\xs_n^{2p}T_p(s)^4\les C\xs_n^{2p}$.
The proof is completed.
\end{proof}

Unlike in the periodic setting, the variance $\E[z_n^2]$ is spatially inhomogeneous due to the Dirichlet boundary condition.
To identify the effective mass in the limiting equation, we need to characterize the asymptotic behavior of this variance and its powers.

\begin{lemma}
\label{lem:weak-variance}
Let $z_n$ be the solution for SPDE \eqref{eq:weak-linear-part}.
Then for each $q\in\Z_+$, there is a constant $C>0$, independent of $n$, such that
\[
\Bigg\lVe\left(\E[z_n^2]\right)^q-\left(\frac{\xs_n^{2}\log n}{8\pi^{2}}\right)^q\Bigg\rVe_{L^2(D)}\les C\xs_n^{2q}\big(1+\log n\big)^{q-1}.
\]
\end{lemma}

\begin{proof}
By the mutual independence of $\eta_{\bk}$ and the identity $2\sin^2t=1-\cos(2t)$, we have
\[
    \E[z_n^2(\bx)]
    =
    \xs_n^2
    \sum_{\substack{\bk\in\Z_+^4\\|\bk|\les n}}
    |\bk|^{-4}e_{\bk}^2(\bx)
    =
    \frac{\xs_n^2}{\pi^4}
    \sum_{\substack{\bk\in\Z_+^4\\|\bk|\les n}}
    |\bk|^{-4}
    \prod_{i=1}^4(1-\cos(2k_ix_i)).
\]
Set
\[
    S_n:=
    \frac{1}{\pi^4}
    \sum_{\substack{\bk\in\Z_+^4\\|\bk|\les n}}
    |\bk|^{-4}.
\]
Expanding the product in the above expression gives $\E[z_n^2]=\xs_n^2(S_n+R_n)$, where
\[
    R_n(\bx):=
    \frac{1}{\pi^4}
    \sum_{\emptyset\neq I\subseteq\{1,2,3,4\}}
    (-1)^{|I|}
    \sum_{\substack{\bk\in\Z_+^4\\|\bk|\les n}}
    |\bk|^{-4}
    \prod_{i\in I}\cos(2k_ix_i).
\]
We first claim that $R_n$ is uniformly bounded in
$L^2(D)$.
For each non-empty index subset $I\subseteq\{1,2,3,4\}$,
set $r:=|I|$ and define
\[
    R_{I,n}(\bx):=
    \sum_{\substack{\bk\in\Z_+^4\\|\bk|\les n}}
    |\bk|^{-4}
    \prod_{i\in I}\cos(2k_ix_i).
\]
Rearranging the summation according to the indices belonging to $I$ and its complement, we obtain
\[
    R_{I,n}(\bx)
    =
    \sum_{(k_i)_{i\in I}\in\Z_+^r}
    c_{I,n}\big((k_i)_{i\in I}\big)
    \prod_{i\in I}\cos(2k_ix_i),
\]
where
\[
    c_{I,n}\big((k_i)_{i\in I}\big)
    :=
    \sum_{\substack{
        (k_j)_{j\notin I}\in\Z_+^{4-r}\\
        \sum_{i\in I}k_i^2+
        \sum_{j\notin I}k_j^2\les n^2
    }}
    \left(
        \sum_{i\in I}k_i^2+
        \sum_{j\notin I}k_j^2
    \right)^{-2}
\]
for $r<4$, and $c_{I,n}(\bk):=\mathbf{1}_{\{|\bk|\les n\}}|\bk|^{-4}$ for $r=4$.

For convenience, denote
$\bxa:=(k_i)_{i\in I}\in\Z_+^r$ and $\bxb:=(k_j)_{j\notin I}\in\Z_+^{4-r}$.
If $r<4$, by the monotonicity of the summand in each
coordinate and a comparison with an integral, we have
\begin{align*}
    c_{I,n}(\boldsymbol{\xa})
    &\les
    \sum_{\boldsymbol{\xb}\in\Z_+^{4-r}}
    \left(
        |\boldsymbol{\xa}|^2+
        |\boldsymbol{\xb}|^2
    \right)^{-2}
    \\
    &\les
    \int_{[0,\infty)^{4-r}}
    \left(
        |\boldsymbol{\xa}|^2+|\by|^2
    \right)^{-2}\d\by
    \\
    &=
    |\boldsymbol{\xa}|^{-r}
    \int_{[0,\infty)^{4-r}}
    (1+|\by|^2)^{-2}\d\by
    \les C|\boldsymbol{\xa}|^{-r},
\end{align*}
where the finiteness of the last integral follows from $4-r<4$.
For $r=4$, the same estimate follows immediately from the definition of $c_{I,n}$.
Consequently, for each non-empty $I\subseteq\{1,2,3,4\}$, there holds
\[
    c_{I,n}(\boldsymbol{\xa})
    \les C|\boldsymbol{\xa}|^{-|I|},
    \qquad
    \boldsymbol{\xa}\in\Z_+^{|I|}.
\]

Notice that, for any $\xa,\xb\in\Z_+$,
\[
    \int_0^\pi\cos(2\xa t)\d t=0,
    \qquad
    \int_0^\pi
    \cos(2\xa t)\cos(2\xb t)\d t
    =
    \frac{\pi}{2}\mathbf{1}_{\{\xa=\xb\}}.
\]
From the above orthogonality relations, we know that
$R_{I,n}$ and $R_{J,n}$ are orthogonal in $L^2(D)$
whenever $I\neq J$.
Meanwhile, for each non-empty subset
$I\subseteq\{1,2,3,4\}$, it follows that
\[
    \lVe R_{I,n}\rVe_{L^2(D)}^2
    =
    \frac{\pi^4}{2^{|I|}}
    \sum_{\boldsymbol{\xa}\in\Z_+^{|I|}}
    |c_{I,n}(\boldsymbol{\xa})|^2.
\]
Therefore,
\begin{align*}
    \lVe R_n\rVe_{L^2(D)}^2
    &=
    \frac{1}{\pi^8}
    \sum_{\emptyset\neq I\subseteq\{1,2,3,4\}}
    \lVe R_{I,n}\rVe_{L^2(D)}^2
    \\
    &=
    \frac{1}{\pi^4}
    \sum_{\emptyset\neq I\subseteq\{1,2,3,4\}}
    2^{-|I|}
    \sum_{\boldsymbol{\xa}\in\Z_+^{|I|}}
    |c_{I,n}(\boldsymbol{\xa})|^2
    \\
    &\les
    C\sum_{r=1}^4
    \sum_{\boldsymbol{\xa}\in\Z_+^r}
    |\boldsymbol{\xa}|^{-2r}
    <\i,
\end{align*}
where the convergence of the last series follows from
$2r>r$ for each $r=1,2,3,4$.
This verifies our claim.

According to Lemma~\ref{lem:error-bound} with $\theta=0$, we have
\[
    \left|S_n-\frac{\log n}{8\pi^2}\right|
    \les C.
\]
Combining this estimate with the uniform boundedness
of $R_n$ in $L^2(D)$, we obtain
\[
    \left\lVe
        \E[z_n^2]-\frac{\xs_n^2\log n}{8\pi^2}
    \right\rVe_{L^2(D)}
    \les
    \xs_n^2\lVe R_n\rVe_{L^2(D)}
    +
    \xs_n^2|D|^{1/2}
    \left|S_n-\frac{\log n}{8\pi^2}\right|
    \les C\xs_n^2.
\]
Meanwhile, since
\[
    \sum_{\substack{\bk\in\Z_+^4\\|\bk|\les n}}
    |\bk|^{-4}
    \les C(1+\log n),
\]
and since
$\lVe e_{\bk}\rVe_{L^\infty(D)}\les(2/\pi)^2$
for each $\bk\in\Z_+^4$, we have
\begin{equation}
\label{pf:weak-variance-1}
    \left\lVe\E[z_n^2]\right\rVe_{L^\infty(D)}
    \les C\xs_n^2(1+\log n).
\end{equation}
Now consider any $q\in\Z_+$.
According to the elementary inequality
\[
    |\xa^q-\xb^q|
    \les q|\xa-\xb|\max\{\xa,\xb\}^{q-1},
    \qquad \xa,\xb\ges0,
\]
where the zero power is understood as $1$ when $q=1$, there holds
\begin{align*}
    &\left\lVe
        \big(\E[z_n^2]\big)^q
        -
        \left(\frac{\xs_n^2\log n}{8\pi^2}\right)^q
    \right\rVe_{L^2(D)}
    \\
    &\quad\les
    q\left\lVe
        \E[z_n^2]-\frac{\xs_n^2\log n}{8\pi^2}
    \right\rVe_{L^2(D)}
    \max\left\{
        \left\lVe\E[z_n^2]\right\rVe_{L^\infty(D)},
        \frac{\xs_n^2\log n}{8\pi^2}
    \right\}^{q-1}
    \\
    &\quad\les
    C\xs_n^{2q}(1+\log n)^{q-1}.
\end{align*}
We finish the proof.
\end{proof}

When ordinary powers of $z_n$ are expressed in terms of its Wick powers, mixed products of Wick powers and powers of the variance naturally arise.
Without translational invariance of $\E[z_n^2]$, the estimate in Lemma~\ref{lem:weak-renormalization} does not directly apply to these products.
We therefore establish the following estimate.

\begin{lemma}
\label{lem:weak-mixed-product}
Let $z_n$ be the solution for SPDE \eqref{eq:weak-linear-part}.
Then for all $p,q\in\Z_+$, and all $s<0$, there is a constant $C>0$, independent of $n$, such that
\[
\E\bigg[\Big\lVe\big(\E[z_n^2]\big)^q\col z_n^p\col\Big\rVe_{H^{s,2}(D)}^2\bigg]\les C\xs_n^{4q+2p}(1+\log n)^{2q}.
\]
\end{lemma}

\begin{proof}
We first strengthen the estimate obtained in Lemma~\ref{lem:weak-renormalization} by showing that
\begin{equation}\label{eq:weak-shifted-renormalization}
    \sup_{\bl\in\Z^4}
    \E\big[
        \lVe
            \e^{2\iu\bl\cdot\bx}
            \col z_n^p\col
        \rVe_{H^{s,2}(D)}^2
    \big]
    \les C\xs_n^{2p}.
\end{equation}
Its proof is quite similar, once we observe that
\[
    \E\big[
        \lVe
            \e^{2\iu\bl\cdot\bx}
            \col z_n^p\col
        \rVe_{H^{s,2}(D)}^2
    \big]
    \les
    C\xs_n^{2p}
    \prod_{i=1}^4
    \left(
        \sum_{\xb\in\Z}
        \sum_{\xa_1,\ldots,\xa_p\in\Z_+}
        (1+\xb^2)^{s/4}
        \frac{
            |F_p(\xa_1,\ldots,\xa_p,\xb-l_i)|^2
        }{\xa_1\cdots\xa_p}
    \right),
\]
and Young's convolution inequality still applies.

We next estimate the Fourier coefficients of
$\big(\E[z_n^2]\big)^q$.
For convenience, denote $\xS_n:=\E[z_n^2]$.
Recall that
\[
    \xS_n(\bx)
    =
    \frac{\xs_n^2}{\pi^4}
    \sum_{\substack{\bk\in\Z_+^4\\|\bk|\les n}}
    |\bk|^{-4}
    \prod_{i=1}^4(1-\cos(2k_ix_i)).
\]
Since
\[
    1-\cos(2k_ix_i)
    =
    1-\frac{1}{2}\e^{2\iu k_ix_i}
    -\frac{1}{2}\e^{-2\iu k_ix_i},
\]
the sum of the absolute values of the Fourier coefficients of $1-\cos(2k_ix_i)$ is equal to $2$.
It thus follows from the tensor-product structure that
\[
    \sum_{\bl\in\Z^4}
    |\xSht_n(\bl)|
    \les
    \frac{16\xs_n^2}{\pi^4}
    \sum_{\substack{\bk\in\Z_+^4\\|\bk|\les n}}
    |\bk|^{-4}
    \les C\xs_n^2(1+\log n).
\]
Since multiplication of functions corresponds to
discrete convolution of their Fourier coefficients,
we have $\widehat{\xS_n^q}=(\xSht_n)^{*q}$.
By Young's convolution inequality,
\begin{align*}
    \sum_{\bl\in\Z^4}
    |\widehat{\xS_n^q}(\bl)|
    =
    \lVe
        (\xSht_n)^{*q}
    \rVe_{\ell^1(\Z^4)}
    \les
    \lVe\xSht_n\rVe_{\ell^1(\Z^4)}^q
    \les
    C\xs_n^{2q}(1+\log n)^q.
\end{align*}

In particular, writing
\[
    \xS_n^q(\bx)
    =
    \sum_{\bl\in\Z^4}
    \widehat{\xS_n^q}(\bl)
    \e^{2\iu\bl\cdot\bx},
\]
we obtain
\[
    \xS_n^q\col z_n^p\col
    =
    \sum_{\bl\in\Z^4}
    \widehat{\xS_n^q}(\bl)
    \e^{2\iu\bl\cdot\bx}
    \col z_n^p\col.
\]
Notice that the above summation has only finitely many non-zero terms for each $n$.
Using Minkowski's inequality in $L^2(\Omega;H^{s,2}(D))$ and \eqref{eq:weak-shifted-renormalization}, we have
\begin{align*}
    \left(
        \E\big[
            \lVe
                \xS_n^q\col z_n^p\col
            \rVe_{H^{s,2}(D)}^2
        \big]
    \right)^{1/2}
    &\les
    \sum_{\bl\in\Z^4}
    |\widehat{\xS_n^q}(\bl)|
    \left(
        \E\big[
            \lVe
                \e^{2\iu\bl\cdot\bx}
                \col z_n^p\col
            \rVe_{H^{s,2}(D)}^2
        \big]
    \right)^{1/2}
    \\
    &\les
    C|\xs_n|^p
    \sum_{\bl\in\Z^4}
    |\widehat{\xS_n^q}(\bl)|
    \\
    &\les
    C|\xs_n|^{2q+p}(1+\log n)^q.
\end{align*}
Therefore,
\[
    \E\bigg[
        \Big\lVe
            \big(\E[z_n^2]\big)^q\col z_n^p\col
        \Big\rVe_{H^{s,2}(D)}^2
    \bigg]
    \les
    C\xs_n^{4q+2p}(1+\log n)^{2q}.
\]
The proof is now finished.
\end{proof}

Having established the desired estimates for the linear part $z_n$, we now turn to the non-linear part $v_n$.
The bounds for $v_n$ and $v_n^2$ below give local Sobolev control of the factors paired with the Wick powers. The weights also control the part of the convergence estimate close to the boundary.

Throughout the following, let $\psi\in W^{1,\i}(D)$ satisfy $0<\psi\les1$ in $D$ and $\psi(\bx)\sim\dist(\bx,\partial D)$ near the boundary.

\begin{lemma}\label{lem:weak-nonlinear-part}
Let $D=(0,\pi)^4$, and $v_n$ be a solution to SPDE \eqref{eq:weak-nonlinear-part}.
Then for any $p\in\Z_+$ and any $\xg\ges2p+2$, there exists a constant $C>0$, independent of $n$, such that
\[
\int_D\psi^{\xg}\Big(\big\lve\nabla(v_n^{p})\big\rve^2+\lve v_n\rve^{2p+2}\Big)\d\bx\les C\bigg(1+\int_D\big(z_n^{2p}+z_n^{2p+2}\big)\d\bx\bigg).
\]
\end{lemma}

\begin{proof}
For each fixed $n$, since $z_n\in L^\i(D)$, the Kato inequality \eqref{eq:kato-inequality} gives
\[
    -\xD\lve v_n\rve
    \les-\sgn(v_n)
        \left(a(z_n+v_n)+(z_n+v_n)^3\right)
    \les C_n
\]
in the distributional sense, where $C_n>0$ may depend on $a$ and $\lVe z_n\rVe_{L^\i(D)}$.
Thus, the function $\lve v_n(\bx)\rve+C_n\lve\bx\rve^2/8$ is sub-harmonic in $D$, and the mean value inequality implies that $v_n\in L_{\loc}^\i(D)$.

For $\xd>0$, define $\psi_\xd:=(\psi-\xd)^+$, and notice that $\psi_\xd$ has compact support in $D$, with
\[
    0\les\psi_\xd\les1,\qquad
    \lVe\nabla\psi_\xd\rVe_{L^\i(D)}
    \les\lVe\nabla\psi\rVe_{L^\i(D)}.
\]
Since $v_n\in W_{\loc}^{1,2}(D)\cap L_{\loc}^\i(D)$, there must be some $D'\Subset D$ such that $\psi_\xd^\xg v_n^{2p-1}\in W_0^{1,2}(D')\cap L^\i(D')$.
Therefore, we may test equation \eqref{eq:weak-nonlinear-part} by $\psi_\xd^\xg v_n^{2p-1}$ with $\xg\ges2p+2$, and we have
\begin{align*}
    &\int_D\left(
        \frac{2p-1}{p^2}\psi_\xd^\xg
        \lve\nabla(v_n^p)\rve^2
        +\psi_\xd^\xg v_n^{2p+2}
    \right)\d\bx\\
    &\quad=\int_D\bigg(
        -\frac{\xg}{p}\psi_\xd^{\xg-1}v_n^p
            \nabla\psi_\xd\cdot\nabla(v_n^p)
        -a\psi_\xd^\xg z_nv_n^{2p-1}
        -a\psi_\xd^\xg v_n^{2p}\\
    &\no{\quad=\int_D\bigg(}
        -\psi_\xd^\xg z_n^3v_n^{2p-1}
        -3\psi_\xd^\xg z_n^2v_n^{2p}
        -3\psi_\xd^\xg z_nv_n^{2p+1}
    \bigg)\d\bx.
\end{align*}
Use Young's inequality to estimate the right-hand side term by term,
\begin{align*}
    -\frac{\xg}{p}\psi_\xd^{\xg-1}v_n^p
        \nabla\psi_\xd\cdot\nabla(v_n^p)
    &\les
        \frac{2p-1}{2p^2}\psi_\xd^\xg
            \lve\nabla(v_n^p)\rve^2
        +\frac{\xg^2}{2(2p-1)}
            \lVe\nabla\psi\rVe_{L^\i(D)}^2
            \psi_\xd^{\xg-2}v_n^{2p},\\
    -a\psi_\xd^\xg z_nv_n^{2p-1}
    &\les\frac{\lve a\rve}{2p}\psi_\xd^\xg z_n^{2p}
        +\frac{\lve a\rve(2p-1)}{2p}
            \psi_\xd^\xg v_n^{2p},\\
    -\psi_\xd^\xg z_n^3v_n^{2p-1}
    &\les\frac16\psi_\xd^\xg v_n^{2p+2}
        +\frac{3}{2p+2}
            \left(\frac{3(2p-1)}{p+1}\right)^{\frac{2p-1}{3}}
            \psi_\xd^\xg z_n^{2p+2},\\
    -3\psi_\xd^\xg z_n^2v_n^{2p}
    &\les\frac16\psi_\xd^\xg v_n^{2p+2}
        +\frac{3}{p+1}
            \left(\frac{18p}{p+1}\right)^p
            \psi_\xd^\xg z_n^{2p+2},\\
    -3\psi_\xd^\xg z_nv_n^{2p+1}
    &\les\frac16\psi_\xd^\xg v_n^{2p+2}
        +\frac{3}{2p+2}
            \left(\frac{9(2p+1)}{p+1}\right)^{2p+1}
            \psi_\xd^\xg z_n^{2p+2}.
\end{align*}
Since $\xg\ges2p+2$ and $0\les\psi_\xd\les1$, we have
\[
    \psi_\xd^\xg
    \les\psi_\xd^{\xg-2}
    \les\psi_\xd^{\frac{p\xg}{p+1}}.
\]
Then it follows
\[
    \int_D\left(
        \frac{2p-1}{2p^2}\psi_\xd^\xg
            \lve\nabla(v_n^p)\rve^2
        +\frac12\psi_\xd^\xg v_n^{2p+2}
    \right)\d\bx
    \les C\int_D\left(
        \psi_\xd^{\frac{p\xg}{p+1}}v_n^{2p}
        +z_n^{2p}+z_n^{2p+2}
    \right)\d\bx.
\]
Applying H\"older's inequality, we obtain
\[
    \begin{aligned}
    &\int_D\left(
        \frac{2p-1}{2p^2}\psi_\xd^\xg
            \lve\nabla(v_n^p)\rve^2
        +\frac12\psi_\xd^\xg v_n^{2p+2}
    \right)\d\bx
    \les C\left(
        \int_D\psi_\xd^\xg v_n^{2p+2}\d\bx
    \right)^{\frac{p}{p+1}}
    +C\int_D\left(z_n^{2p}+z_n^{2p+2}\right)\d\bx,
    \end{aligned}
\]
and Young's inequality gives
\[
    \int_D\left(
        \psi_\xd^\xg\lve\nabla(v_n^p)\rve^2
        +\psi_\xd^\xg v_n^{2p+2}
    \right)\d\bx
    \les C\left(
        1+\int_D(z_n^{2p}+z_n^{2p+2})\d\bx
    \right),
\]
where $C$ is independent of both $n$ and $\xd$.
Since $\psi_\xd\uparrow\psi$ as $\xd\downarrow0$, the monotone convergence theorem yields
\[
    \int_D\left(
        \psi^\xg\lve\nabla(v_n^p)\rve^2
        +\psi^\xg v_n^{2p+2}
    \right)\d\bx
    \les C\left(
        1+\int_D(z_n^{2p}+z_n^{2p+2})\d\bx
    \right).
\]
The proof is finished.
\end{proof}

With the preceding estimates for the linear and non-linear parts at hand, we are now in a position to prove Theorem~\ref{thm:weak-coupling-limit}.
The strategy is to establish compactness of $v_n$ in weighted Lebesgue spaces, identify every limit point as a large solution to \eqref{eq:weak-coupling-limit}, and then exploit
uniqueness to deduce convergence of the entire sequence.
To identify the limiting equation, we rewrite the equation for $v_n$ in terms of the Wick powers of $z_n$:
\begin{equation}
\label{eq:weak-nonlinear-part-repeated}
\left\{
\begin{aligned}
&-\xD v_n+az_n+av_n+\col z_n^3\col+3\col z_n^2\col v_n+3z_nv_n^2+v_n^3\\
&\no{-\xD v_n+az_n+av_n}
+3\E[z_n^2]z_n+3\E[z_n^2]v_n=0&&\text{in }D,\\
&v_n=\i&&\text{on }\partial D.
\end{aligned}
\right.
\end{equation}

\begin{proof}[Proof of Theorem~\ref{thm:weak-coupling-limit}]
(i) We first show the almost sure compactness of a
suitable subsequence of $v_n$ in local Sobolev spaces.
Since $\xs_n^2\log n\to b$ as $n\to\i$, we have $\xs_n\to0$, and it follows from Lemma~\ref{lem:weak-variance} that, for each $q\in\Z_+$,
\begin{equation}\label{eq:weak-coupling-variance-limit}
    \lim_{n\to\i}
    \left\lVe
        \left(\E[z_n^2]\right)^q-\left(\frac{b}{8\pi^2}\right)^q
    \right\rVe_{L^2(D)}
    =0.
\end{equation}
Also, the uniform estimate \eqref{pf:weak-variance-1} of $\E[z_n^2]$ gives $\sup_{n}\lVe\E[z_n^2]\rVe_{L^\i(D)}<\i$, so we use the Gaussian moment formula to derive, for every $p\in\Z_+$,
\begin{equation}\label{eq:weak-coupling-moment-bound}
    \sup_{n\in\Z_+}
    \E\left[\int_D z_n^{2p}\d\bx\right]
    =
    (2p-1)!!
    \sup_{n\in\Z_+}\int_D\left(\E[z_n^2]\right)^p\d\bx
    <\i.
\end{equation}
By Lemma~\ref{lem:weak-renormalization} and \ref{lem:weak-mixed-product}, we have for any $p,q\in\Z_+$ and $s<0$,
\begin{equation}
\label{eq:weak-coupling-wick-limit}
    \lim_{n\to\i}
    \E\big[
        \lVe\col z_n^p\col\rVe_{H^{s,2}(D)}^2
    \big]
    =0,\qquad
    \lim_{n\to\i}
    \E\left[
        \left\lVe\left(\E[z_n^2]\right)^q\col z_n^p\col\right\rVe_{H^{s,2}(D)}^2
    \right]
    =0.
\end{equation}
According to the relation \eqref{eq:monomial-hermite} between ordinary powers and Wick powers, for each $p\in\Z_+$, there holds
\[
    z_n^{2p}
    =
    (2p-1)!!\left(\E[z_n^2]\right)^p
    +
    \sum_{r=1}^p
    \frac{(2p)!}{2^{p-r}(p-r)!(2r)!}
    \left(\E[z_n^2]\right)^{p-r}\col z_n^{2r}\col.
\]
Notice that the constant function $1\in H^{1/4,2}(D)$.
Hence, we observe by the duality of Bessel potential spaces,
\[
    \begin{aligned}
    &\E\left[
        \left(
            \int_D z_n^{2p}\d\bx
            -(2p-1)!!\int_D \left(\E[z_n^2]\right)^p\d\bx
        \right)^2
    \right]
    \les
    C\sum_{r=1}^p
    \E\left[
        \left\lVe
            \left(\E[z_n^2]\right)^{p-r}\col z_n^{2r}\col
        \right\rVe_{H^{-1/4,2}(D)}^2
    \right].
    \end{aligned}
\]
The limits in \eqref{eq:weak-coupling-wick-limit} means that the right-hand side converges to zero as
$n\to\i$.
Combining this with \eqref{eq:weak-coupling-variance-limit}, we obtain
\begin{equation}\label{eq:weak-coupling-integrated-moment}
    \lim_{n\to\i}
    \E\left[
        \left(
            \int_D z_n^{2p}\d\bx
            -
            (2p-1)!!|D|
            \left(\frac{b}{8\pi^2}\right)^p
        \right)^2
    \right]
    =0.
\end{equation}
Starting from an arbitrary subsequence of $z_n$, by \eqref{eq:weak-coupling-wick-limit} and \eqref{eq:weak-coupling-integrated-moment}, we may choose a further subsequence $z_{n_k}$ such that
\begin{equation}\label{eq:weak-coupling-as-limit}
\begin{aligned}
    \sup_{k\in\Z_+}
    \int_D z_{n_k}^{2p}\d\bx
    &<\i
    &&\text{a.s.},\quad p=1,2,3,\\
    \lim_{k\to\i}
    \lVe\col z_{n_k}^p\col\rVe_{H^{-1,2}(D)}
    &=0
    &&\text{a.s.},\quad p=1,2,3,\\
    \lim_{k\to\i}
    \left\lVe \E[z_{n_k}^2]z_{n_k}\right\rVe_{H^{-1,2}(D)}
    &=0
    &&\text{a.s.}
\end{aligned}
\end{equation}

Now let $\Omega'\subseteq\Omega$ be a subset of full probability on which all the above assertions hold.
We apply Lemma~\ref{lem:weak-nonlinear-part} by taking $p=1$, $\gamma=4$, and $p=2$, $\gamma=6$,
respectively, and we have
\begin{align*}
    \int_D\psi^4
    \left(
        |\nabla v_n|^2+v_n^4
    \right)\d\bx
    &\les
    C\left(
        1+\int_D(z_n^2+z_n^4)\d\bx
    \right),\\
    \int_D\psi^6
    \left(
        |\nabla(v_n^2)|^2+v_n^6
    \right)\d\bx
    &\les
    C\left(
        1+\int_D(z_n^4+z_n^6)\d\bx
    \right).
\end{align*}
Then for each $\omega\in\Omega'$, it follows from \eqref{eq:weak-coupling-as-limit} that
\begin{equation}\label{eq:weak-coupling-weighted-bound}
\begin{aligned}
    \sup_{k\in\Z_+}
    \int_D\psi^4
    \left(
        |\nabla v_{n_k}|^2+v_{n_k}^4
    \right)\d\bx
    &<\i,\\
    \sup_{k\in\Z_+}
    \int_D\psi^6
    \left(
        |\nabla(v_{n_k}^2)|^2+v_{n_k}^6
    \right)\d\bx
    &<\i.
\end{aligned}
\end{equation}
Fix $\omega\in\Omega'$.
Since $\psi$ is strictly positive in $D$, the sequence $v_{n_k}$ is bounded in $W^{1,2}(D')\cap L^4(D')$ for $D'\Subset D$.
By Rellich's theorem and a diagonal argument, there exists a further subsequence, still denoted by $v_{n_k}$ for simplicity, and a function $v\in W_{\loc}^{1,2}(D)\cap L_{\loc}^4(D)$, such that for any $D'\Subset D$,
\begin{equation}\label{eq:weak-coupling-local-convergence}
\begin{aligned}
    v_{n_k}&\to v
    &&\text{weakly in }W^{1,2}(D'),\\
    v_{n_k}&\to v
    &&\text{in }L^2(D'),\\
    v_{n_k}&\to v
    &&\text{a.e. in }D.
\end{aligned}
\end{equation}
We note that the subsequence chosen in this step may depend on the sample point $\omega$.

(ii) We next show that the convergence obtained in Step (i) also holds in weighted Lebesgue spaces.
Since $0<\psi\les1$ in $D$, we know from \eqref{eq:weak-coupling-weighted-bound} that for all $\gamma\ges2$,
\[
    \sup_{k\in\Z_+}
    \int_D\psi^{2\gamma}v_{n_k}^4\d\bx
    \les
    \sup_{k\in\Z_+}
    \int_D\psi^4v_{n_k}^4\d\bx
    <\i.
\]
Together with the almost everywhere convergence of $v_{n_k}$ to $v$, the Vitali convergence theorem gives
\begin{equation}\label{eq:weak-coupling-weighted-convergence}
    \lim_{k\to\i}
    \int_D\psi^\gamma(v_{n_k}-v)^2\d\bx
    =0,
    \qquad \gamma\ges2.
\end{equation}
Moreover, for any $D'\Subset D$, another application of the Vitali convergence theorem yields
\begin{equation}\label{eq:weak-coupling-local-cubic}
    \lim_{k\to\i}\lVe v_{n_k}-v\rVe_{L^3(D')}=0.
\end{equation}

(iii) The third step is to show that the limit function $v$ is the large solution to PDE \eqref{eq:weak-coupling-limit}.
We still fix $\omega\in\Omega'$.
For any $\xf\in C_c^\infty(D)$, we test \eqref{eq:weak-nonlinear-part-repeated} with $\xf$ to obtain
\begin{align*}
    \int_D\big(
        \nabla v_{n_k}\cdot\nabla\xf
        &+az_{n_k}\xf+av_{n_k}\xf
        +\col z_{n_k}^3\col\xf
        +3\col z_{n_k}^2\col v_{n_k}\xf\\
        &+3z_{n_k}v_{n_k}^2\xf
        +v_{n_k}^3\xf
        +3\E[z_{n_k}^2]z_{n_k}\xf
        +3\E[z_{n_k}^2]v_{n_k}\xf
    \big)\d\bx=0.
\end{align*}
Due to \eqref{eq:weak-coupling-local-convergence}, there holds
\[
    \lim_{k\to\i}
    \int_D\nabla v_{n_k}\cdot\nabla\xf\d\bx
    =
    \int_D\nabla v\cdot\nabla\xf\d\bx,
\]
and
\[
    \lim_{k\to\i}
    \int_Dav_{n_k}\xf\d\bx
    =
    \int_Dav\xf\d\bx.
\]
For $p=1,2,3$, the duality of Bessel potential spaces gives
\begin{align*}
    \left|
        \int_D
        \col z_{n_k}^p\col
        v_{n_k}^{3-p}\xf\d\bx
    \right|
    &\les
    \lVe\col z_{n_k}^p\col\rVe_{H^{-1,2}(D)}
    \lVe
        v_{n_k}^{3-p}\xf
    \rVe_{H^{1,2}(D)}.
\end{align*}
According to \eqref{eq:weak-coupling-weighted-bound},
for $p=1,2,3$,
\[
    \sup_{k\in\Z_+}
    \lVe
        v_{n_k}^{3-p}\xf
    \rVe_{H^{1,2}(D)}
    <\i.
\]
Combining this with \eqref{eq:weak-coupling-as-limit}, we deduce
\[
    \lim_{k\to\i}
    \int_D
    \col z_{n_k}^p\col
    v_{n_k}^{3-p}\xf\d\bx
    =0,
    \qquad p=1,2,3.
\]
In a similar fashion, it follows from \eqref{eq:weak-coupling-as-limit} that
\[
    \lim_{k\to\i}
    \int_D az_{n_k}\xf\d\bx
    =
    \lim_{k\to\i}
    \int_D \E[z_{n_k}^2]z_{n_k}\xf\d\bx
    =0.
\]
Meanwhile, by \eqref{eq:weak-coupling-local-cubic}, we have
\[
    \lim_{k\to\i}
    \int_D v_{n_k}^3\xf\d\bx
    =
    \int_D v^3\xf\d\bx.
\]
For the remaining term involving the variance $\E[z_{n_k}^2]$, we observe that
\begin{align*}
    &\left|
        \int_D \E[z_{n_k}^2]v_{n_k}\xf\d\bx
        -
        \frac{b}{8\pi^2}\int_Dv\xf\d\bx
    \right|\\
    &\quad\les
    \left|
        \int_D
        \left(\E[z_{n_k}^2]-\frac{b}{8\pi^2}\right)
        v_{n_k}\xf\d\bx
    \right|
    +
    \frac{b}{8\pi^2}
    \left|
        \int_D(v_{n_k}-v)\xf\d\bx
    \right|
    \\
    &\quad\les
    \left\lVe \E[z_{n_k}^2]-\frac{b}{8\pi^2}\right\rVe_{L^2(D)}
    \lVe v_{n_k}\xf\rVe_{L^2(D)}
    +
    \frac{b}{8\pi^2}
    \lVe(v_{n_k}-v)\xf\rVe_{L^1(D)}.
\end{align*}
From \eqref{eq:weak-coupling-variance-limit} and \eqref{eq:weak-coupling-local-convergence}, we see the right-hand side converges to zero as $k\to\i$.
Therefore,
\[
    \lim_{k\to\i}
    \int_D \E[z_{n_k}^2]v_{n_k}\xf\d\bx
    =
    \frac{b}{8\pi^2}\int_Dv\xf\d\bx.
\]
Putting together the above limits gives
\[
    \int_D\left(
        \nabla v\cdot\nabla\xf
        +
        \left(a+\frac{3b}{8\pi^2}\right)v\xf
        +
        v^3\xf
    \right)\d\bx
    =0
\]
for all $\xf\in C_c^\infty(D)$.
This means that $v$ is a distributional solution to the PDE in \eqref{eq:weak-coupling-limit}.

At the same time, we need to show that $v$ attains infinity on the boundary $\partial D$.
For each $m\in\Z_+$, since $u_{n_k}$ is a weak large solution and $z_{n_k}$ is smooth with zero boundary value, we have $(v_{n_k}-m)^-\in W_0^{1,2}(D)$.
Apply Kato's inequality \eqref{eq:kato-inequality},
\[
    -\xD(v_{n_k}-m)^-
    \les
    \mathbf{1}_{\{v_{n_k}<m\}}
    \left(
        a(z_{n_k}+v_{n_k})
        +(z_{n_k}+v_{n_k})^3
    \right)
    \les C(1+|z_{n_k}|^3)
\]
in the distributional sense, where $C$ is independent of $k$ but may depend on $a$ and $m$.
Testing the above inequality with $(v_{n_k}-m)^-$, we obtain
\begin{align*}
    \int_D
    |\nabla(v_{n_k}-m)^-|^2\d\bx
    &\les
    C\int_D
    (1+|z_{n_k}|^3)(v_{n_k}-m)^-\d\bx
    \\
    &\les
    C\left(
        1+\lVe z_{n_k}\rVe_{L^6(D)}^3
    \right)
    \lVe(v_{n_k}-m)^-\rVe_{L^2(D)}.
\end{align*}
Using Poincar\'e's inequality and Young's inequality yields
\[
    \int_D
    |\nabla(v_{n_k}-m)^-|^2\d\bx
    \les
    C\left(
        1+\int_Dz_{n_k}^6\d\bx
    \right).
\]
It follows from \eqref{eq:weak-coupling-as-limit} that
\[
    \sup_{k\in\Z_+}
    \lVe(v_{n_k}-m)^-\rVe_{W_0^{1,2}(D)}
    <\i.
\]
Hence, by passing to a further subsequence, $(v_{n_k}-m)^-$ converges weakly in $W_0^{1,2}(D)$.
Since $v_{n_k}$ converges to $v$ almost everywhere in $D$, the weak limit must be $(v-m)^-$.
Consequently,
\[
    (v-m)^-\in W_0^{1,2}(D)
    \qquad\text{for each }m\in\Z_+.
\]
Since the effective mass $a+\frac{3b}{8\pi^2}$ is constant, Proposition~\ref{prop:weak-large-solution-classical} shows that $v$ is a positive classical large solution of \eqref{eq:weak-coupling-limit}, even when this mass is negative.

(iv) The final step is to show the convergence of the whole sequence $u_n$ in the prescribed space.
The cube $D$ is a bounded Lipschitz domain and satisfies the exterior cone condition. By Marcus and V\'eron \cite[Corollary~2.3]{Marcus-Veron-1997}, equation \eqref{eq:weak-coupling-limit} therefore has a unique positive large solution. Thus every limit obtained in Step (iii) is the same deterministic function $v$.
For each $\omega\in\Omega'$, if we start from any subsequence of $v_{n_k}$, by repeating the argument in the preceding steps, we may extract a further subsequence converging to $v$ in
$L^2(D,\psi^\gamma)$ for any $\gamma\ges2$.
Therefore, the entire subsequence $v_{n_k}$ satisfies
\[
    \lim_{k\to\i}
    \int_D\psi^\gamma(v_{n_k}-v)^2\d\bx
    =0
    \quad\text{a.s.},\qquad \gamma\ges2.
\]
On the other hand, according to Lemma~\ref{lem:weak-nonlinear-part} and \eqref{eq:weak-coupling-moment-bound}, we have
\[
    \sup_{n\in\Z_+}
    \E\left[
        \int_D\psi^4v_n^4\d\bx
    \right]
    <\i.
\]
By Fatou's lemma in the space variable, on any sample point with the bounds \eqref{eq:weak-coupling-weighted-bound} and the a.e. convergence \eqref{eq:weak-coupling-local-convergence}, we also know that
\[
    \int_D\psi^4v^4\d\bx<\i.
\]
Consequently, for any $\gamma\ges2$,
\begin{align*}
    \sup_{k\in\Z_+}
    \E\left[
        \left(
            \int_D
            \psi^\gamma(v_{n_k}-v)^2\d\bx
        \right)^2
    \right]
    &\les
    C\sup_{k\in\Z_+}
    \E\left[
        \int_D
        \psi^{2\gamma}(v_{n_k}-v)^4\d\bx
    \right]
    \\
    &\les
    C\sup_{k\in\Z_+}
    \E\left[
        \int_D\psi^4v_{n_k}^4\d\bx
    \right]
    +
    C\int_D\psi^4v^4\d\bx
    <\i.
\end{align*}
From the Vitali convergence theorem, it follows that
\[
    \lim_{k\to\i}
    \E\left[
        \int_D
        \psi^\gamma(v_{n_k}-v)^2\d\bx
    \right]
    =0
    \qquad\text{for any }\gamma\ges2.
\]
Recall that the initial subsequence chosen in Step (i) was arbitrary.
Therefore, the same convergence holds for the whole sequence $v_n$, that is,
\begin{equation}\label{eq:weak-coupling-remainder-convergence}
    \lim_{n\to\i}
    \E\left[
        \int_D\psi^\gamma(v_n-v)^2\d\bx
    \right]
    =0
    \qquad\text{for any }\gamma\ges2.
\end{equation}
Taking $\gamma=2$ in \eqref{eq:weak-coupling-remainder-convergence} gives
$\E\|\psi(v_n-v)\|_{L^2(D)}^2\to0$ for every weight in the theorem.

Fix $s<0$ and choose $0<t<\min\{1,-s\}$.
Multiplication by $\psi$ followed by periodic extension is bounded on $L^2(D)$ and maps $W^{1,2}(D)$ boundedly into the periodic space $H^{1,2}(D)$, since $\psi$ is Lipschitz and vanishes on $\partial D$.
Interpolation thus gives $\|(\psi\xf)_{\rm per}\|_{H^{t,2}(D)}\les C_\psi\|\xf\|_{W^{t,2}(D)}$.
By duality, the embedding $W^{-t,2}(D)\hookrightarrow W^{s,2}(D)$ and Lemma~\ref{lem:weak-renormalization} with $p=1$,
\[
    \E\|\psi z_n\|_{W^{s,2}(D)}^2
    \les C_\psi\E\|z_n\|_{H^{-t,2}(D)}^2
    \les C_\psi\xs_n^2\longrightarrow0.
\]
The conclusion follows from $u_n=z_n+v_n$ and $L^2(D)\hookrightarrow W^{s,2}(D)$.
\end{proof}

\begin{remark}
If we replace the cubic term in SPDE \eqref{eq:spde-regularized} by a higher-order non-linearity $u_n^{2q+1}$ with $q\in\Z_+$, the approach of above proof can be adapted as follows.
For the linear part, the estimates established in Lemma~\ref{lem:weak-renormalization}--\ref{lem:weak-mixed-product} remain valid, since they hold for Wick powers and powers of the variance of arbitrary order.
Inspired by the relation \eqref{eq:monomial-hermite} between ordinary powers and Wick powers, the corresponding limiting equation is expected to be
\begin{equation}
\label{eq:weak-higher-nonlinearity}
\begin{cases}
-\Delta v+av+
\displaystyle\sum_{k=0}^q
\frac{(2q+1)!}{2^k k!(2q+1-2k)!}
\left(\frac{b}{8\pi^2}\right)^k
v^{2q+1-2k}=0
&\text{in }D,\\
v=\i &\text{on }\partial D.
\end{cases}
\end{equation}

As for the non-linear part, by testing the equation for $v_n$ with $\psi^\xg v_n^{2p-1}$, we can adapt the argument in Lemma~\ref{lem:weak-nonlinear-part} to prove the weighted energy estimate
\[
\int_D\psi^\xg
\left(
\lve\nabla(v_n^p)\rve^2+v_n^{2p+2q}
\right)\d\bx
\les C\left(
1+\int_D
(z_n^{2p}+z_n^{2p+2q})\d\bx
\right)
\]
for any $p\in\Z_+$ and $\xg\ges(2p+2q)/q$.
In particular, by taking $p=1,\ldots,2q$, we obtain the local Sobolev estimates needed to handle the mixed products $\col z_n^l\col v_n^{2q+1-l}$, $l=1,\ldots,2q+1$, as well as those multiplied by powers of $\E[z_n^2]$, via the duality of Sobolev spaces.
The compactness argument and the identification of the limiting equation can thus be carried out in a similar manner.

Notice that the classical blow-up rate is $O\big(\dist(\bx,\partial D)^{-1/q}\big)$ near the boundary for the higher-order non-linearity, so the natural weight multiplier in this case is $\psi^{1/q}$ rather than $\psi$.
Provided the uniqueness of large solutions to the corresponding deterministic PDE, the same procedure based on the Vitali convergence theorem gives
\[
\lim_{n\to\i}
\E\big[
\lVe\psi^{1/q}(u_n-v)\rVe_{W^{s,2}(D)}^2
\big]=0,\qquad s<0.
\]
\end{remark}

\section{Triviality}
\label{sec:triviality}

For bounded $\xs_n$ with $\xs_n^2\log n\to\i$, the variance found in the previous section no longer has a finite limit. We put a mass $\theta_n$ into the equation for the linear field and subtract the same term in the equation for the remainder.
\begin{equation}\label{eq:strong-linear-part}
\left\{
\begin{aligned}
&-\xD z_n+\theta_nz_n=\xs_n\xi_n&&\text{in }D,\\
&z_n=0&&\text{on }\partial D;
\end{aligned}
\right.
\end{equation}
\begin{equation}\label{eq:strong-nonlinear-part}
\left\{
\begin{aligned}
&-\xD v_n-\theta_nz_n+a(z_n+v_n)+(z_n+v_n)^3=0&&\text{in }D,\\
&v_n=\i&&\text{on }\partial D.
\end{aligned}
\right.
\end{equation}
We choose $\theta_1=0$, and for $n\ges2$, choose $\theta_n>0$ to satisfy
\begin{equation}\label{eq:strong-renormalization-constant}
\theta_n=\frac{3\xs_n^2}{\pi^4}\sum_{\bk\in\Z_+^4,\lve\bk\rve\les n}\big(\lve\bk\rve^2+\theta_n\big)^{-2},
\end{equation}
and in this case, $z_n$ has a different expression:
\begin{equation}
\label{eq:strong-linear-explicit}
z_n=\xs_n\sum_{\bk\in\Z_+^4,\lve\bk\rve\les n}\big(\lve\bk\rve^2+\theta_n\big)^{-1}\eta_{\bk}e_{\bk}.
\end{equation}

It is remarkable that the choice of $\theta_n$ in \eqref{eq:strong-renormalization-constant}
amounts to taking three times the spatial average of $\E[z_n^2]$ over $D$.
In contrast to the finite damping coefficient arising in the weak coupling limit, this quantity is expected to diverge in the strong noise regime.
We first characterize the asymptotic behaviour of $\theta_n$ by means of the lattice sum encountered before.

\begin{lemma}\label{lem:strong-renormalization-constant}
Let $\theta_n>0$ be the constant determined by \eqref{eq:strong-renormalization-constant}.
If $\xs_n$ is uniformly bounded and $\xs_n^2\log n\to\i$ as $n\to\i$, then
\[
\theta_n\sim\frac{3\xs_n^2}{8\pi^2}\log n.
\]
\end{lemma}

\begin{proof}
Using the lower bound $\theta_n>0$, we apply Lemma~\ref{lem:error-bound} to obtain
\[
\theta_n
=\frac{3\xs_n^2}{\pi^4}\sum_{\bk\in\Z_+^4,\lve\bk\rve\les n}\big(\lve\bk\rve^2+\theta_n\big)^{-2}\\
\les\frac{3\xs_n^2}{8\pi^2}\log n+O(\xs_n^2).
\]
Since $\sup_n\xs_n^2<\i$, it follows that
\[
\log\bigg(\frac{\theta_n+n^2}{\theta_n+1}\bigg)
=\log(\theta_n+n^2)-\log(\theta_n+1)
=2\log n+O(\log\log n).
\]
Then from above, Lemma~\ref{lem:error-bound} gives
\[
\theta_n
=\frac{3\xs_n^2}{16\pi^2}\log\bigg(\frac{\theta_n+n^2}{\theta_n+1}\bigg)+O(\xs_n^2)
=\frac{3\xs_n^2}{8\pi^2}\log n+O(\xs_n^2\log\log n).
\]
This finishes the proof.
\end{proof}

The divergence of $\theta_n$ will play a crucial role in the estimates for both the linear and
non-linear parts.
Unlike in the weak noise case, the pointwise moments of $z_n$ are no longer uniformly bounded.
To overcome this difficulty, we shall establish stronger Sobolev estimates for the Wick powers of $z_n$ in the spaces $W^{s,\i}(D)$, $s<0$, rather than in the Bessel potential spaces $H^{s,2}(D)$ used in the previous section.
For this purpose, we first recall a version of the Hausdorff--Young inequality for uniformly bounded orthonormal systems.

\begin{lemma}
\label{lem:hausdorff-young}
Let $(e_{\bk})_{\bk\in\Z_+^d}$ be an orthonormal system in $L^2(D)$ satisfying
\[
\sup_{\bk}\lVe e_{\bk}\rVe_{L^\i(D)}<\i.
\]
Then for any $p\in[1,2]$, with $p'$ being its conjugate exponent,
there exists a constant $C>0$ such that
\[
\left(
\sum_{\bk\in\Z_+^d}
\big|\lan f, e_{\bk}\ran
\big|^{p'}
\right)^{1/p'}
\les C\lVe f\rVe_{L^p(D)},
\qquad f\in L^p(D),
\]
and
\[
\left\lVe
\sum_{\bk\in\Z_+^d}c_{\bk}e_{\bk}
\right\rVe_{L^{p'}(D)}
\les
C\left(
\sum_{\bk\in\Z_+^d}|c_{\bk}|^p
\right)^{1/p},
\qquad (c_{\bk})_{\bk\in\Z_+^d}\in\ell^p(\Z_+^d),
\]
where the usual modification is made when $p'=\i$.
\end{lemma}

\begin{proof}
Denote $M:=\sup_{\bk}\lVe e_{\bk}\rVe_{L^\i(D)}$.
Consider the linear operator $T$ defined by
\[
Tf:=
\big(
\lan f, e_{\bk}\ran
\big)_{\bk\in\Z_+^d}.
\]
Applying H\"older's inequality, we observe
\[
\lVe Tf\rVe_{\ell^\i(\Z_+^d)}
\les M\lVe f\rVe_{L^1(D)}.
\]
Meanwhile, by Bessel's inequality, it follows that
\[
\lVe Tf\rVe_{\ell^2(\Z_+^d)}
\les \lVe f\rVe_{L^2(D)}.
\]
According to the Riesz--Thorin interpolation theorem (see e.g., \cite[Theorem 1.3.4]{Grafakos-2014}), for any $p\in[1,2]$, there holds
\[
\lVe Tf\rVe_{\ell^{p'}(\Z_+^d)}
\les M^{2/p-1}\lVe f\rVe_{L^p(D)},
\]
which yields the first inequality.

To prove the second inequality, we first consider a finitely supported sequence $c=(c_{\bk})_{\bk\in\Z_+^d}$.
By the duality of $L^p$ spaces, H\"older's inequality for sequences and the first inequality, we obtain
\[
\begin{aligned}
\left\lVe
\sum_{\bk\in\Z_+^d}c_{\bk}e_{\bk}
\right\rVe_{L^{p'}(D)}
&=
\sup_{\lVe f\rVe_{L^p(D)}\les1}
\left|
\sum_{\bk\in\Z_+^d}c_{\bk}(Tf)_{\bk}
\right|\\
&\les
\lVe c\rVe_{\ell^p(\Z_+^d)}
\sup_{\lVe f\rVe_{L^p(D)}\les1}
\lVe Tf\rVe_{\ell^{p'}(\Z_+^d)}\\
&\les
M^{2/p-1}\lVe c\rVe_{\ell^p(\Z_+^d)}.
\end{aligned}
\]
The general case follows from the density of finitely supported sequences in $\ell^p(\Z_+^d)$.
The proof is now complete.
\end{proof}

With the preceding inequality, we are able to estimate the covariance function of $z_n$ in
Lebesgue spaces.
Together with the Littlewood--Paley decomposition, this produces the desired negative-order Sobolev estimates for Wick powers.
As in the weak noise case, the spatial inhomogeneity of $\E[z_n^2]$ caused by the Dirichlet boundary condition needs to be taken into account.
The next lemma collects these estimates, with their explicit dependence on $\theta_n$.

\begin{lemma}
\label{lem:strong-renormalization}
Let $z_n$ solve the SPDE \eqref{eq:strong-linear-part}, with $\theta_n$ determined by \eqref{eq:strong-renormalization-constant}.
Then the following statements are true:
\begin{enumerate}[label=\textnormal{(\roman*)}]
\item For any $p\in\Z_+$, $r\ges1$, $s<0$ and $0<\xd<\min\{-s,1\}$, there exists a constant $C>0$, independent of $n$, such that
\[
\E\big[\lVe\col z_n^p\col\rVe_{W^{s,\i}(D)}^r\big]\les C|\xs_n|^{pr}\theta_n^{-\xd r/2}.
\]
\item There exists a constant $C>0$, independent of $n$, such that
\[
\left\lVe3\E[z_n^2]-\theta_n\right\rVe_{L^{2}(D)}\les C\xs_n^2\theta_n^{-1/4},\qquad
\lVe\E[z_n^2]\rVe_{L^{\i}(D)}\les C\theta_n.
\]
\item For any $p,q\in\Z_+$, $r\ges1$, $s<0$, and $0<\xd<\min\{-s,1\}$, there exists a constant $C>0$, independent of $n$, such that
\[
\E\left[\left\lVe\left(\E[z_n^2]\right)^q\col z_n^p\col\right\rVe_{W^{s,\i}(D)}^r\right]\les C|\xs_n|^{pr}\theta_n^{qr-\xd r/2}.
\]
\end{enumerate}
\end{lemma}

\begin{proof}
(i) In view of (iii), we shall show that, for any deterministic function $f\in L^\i(D)$,
\begin{equation}
\label{eq:strong-wick-multiplier-bound}
\E\big[\lVe f\col z_n^p\col\rVe_{W^{s,\i}(D)}^r\big]
\les C\lve\xs_n\rve^{pr}\theta_n^{-\xd r/2}\lVe f\rVe_{L^\i(D)}^r.
\end{equation}
Set $X_n:=f\col z_n^p\col$, and denote its zero extension to $\R^4$ by $\Xtd_n$.
Let $s'=(\xd+\min\{-s,1\})/2$, and choose a sufficiently large $M\in\Z_+$ such that
\[
M\ges\max\{2,r\},\qquad s'+4/M<\min\{-s,1\}.
\]
Let $M':=M/(M-1)$ be the conjugate exponent of $M$.
By the choice of $s'$ and $M$, we have $s'<1-\frac{1}{M}=\frac{1}{M'}$.
According to Grisvard \cite[Corollary~1.4.4.5]{Grisvard-1985}, the zero extension operator is bounded from $W^{s',M'}(D)$ to $W^{s',M'}(\R^4)$.
For any $\xf\in C_c^\i(D)$, denoting its zero extension by $\xftd$, we have
\[
    \lVe\xftd\rVe_{W^{s',M'}(\R^4)}
    \les C\lVe\xf\rVe_{W^{s',M'}(D)}
    \les C\lVe\xf\rVe_{W^{-s,1}(D)},
\]
where the last inequality follows from the Sobolev embedding $W^{-s,1}(D)\hookrightarrow W^{s',M'}(D)$.
Recalling the equivalence $F_{M,M}^{-s'}=W^{-s',M}$, we obtain
\[
    \lve\lan X_n,\xf\ran\rve
    =\lve\lan\Xtd_n,\xftd\ran\rve\les C
    \lVe\Xtd_n\rVe_{F_{M,M}^{-s'}(\R^4)}
    \lVe\xftd\rVe_{W^{s',M'}(\R^4)}\les C
    \lVe\Xtd_n\rVe_{F_{M,M}^{-s'}(\R^4)}
    \lVe\xf\rVe_{W^{-s,1}(D)}.
\]
Then by duality, the definition of Triebel--Lizorkin spaces and Nelson's hypercontractivity \eqref{eq:nelson-hypercontractivity},
\begin{equation}
\label{eq:strong-TL-hypercontractivity}
\Big(\E\left[\lVe X_n\rVe_{W^{s,\i}(D)}^r\right]\Big)^{M/r}
\les C\E\Big[\lVe\Xtd_n\rVe_{F_{M,M}^{-s'}(\R^4)}^M\Big]
\les C\sum_{j=0}^\i 2^{-js' M}
\Big\lVe\E\big[\lve\xD_j\Xtd_n\rve^2\big]\Big\rVe_{L^{M/2}(\R^4)}^{M/2},
\end{equation}
where $(\xD_j)_{j\ges0}$ is an inhomogeneous Littlewood--Paley decomposition on $\R^4$, and $\xD_j\Xtd_n(\bx)$ belongs to the $p$-th homogeneous Wiener chaos for each $\bx\in\R^4$.

Denote the covariance function of $z_n$ by
\[
K_n(\bx,\by):=\E[z_n(\bx)z_n(\by)]
=\xs_n^2\sum_{\bk\in\Z_+^4,\lve\bk\rve\les n}
(\theta_n+\lve\bk\rve^2)^{-2}e_{\bk}(\bx)e_{\bk}(\by).
\]
Since the eigenfunctions $e_{\bk}$ are uniformly bounded and orthonormal in $L^2(D)$, it follows from Lemma~\ref{lem:hausdorff-young} that
\begin{equation}
\label{eq:strong-covariance-bound}
\sup_{\bx\in D}\lVe K_n(\bx,\cdot)^p\rVe_{L^{2/\xd}(D)}
\les C\lve\xs_n\rve^{2p}
\bigg(\sum_{\bk\in\Z_+^4}(\theta_n+\lve\bk\rve^2)^{-\frac{4p}{2p-\xd}}\bigg)^{\frac{2p-\xd}{2}}
\les C\xs_n^{2p}\theta_n^{-\xd}.
\end{equation}
Denote by $\KK_j$ the convolution kernel associated with $\xD_j$.
By the property of Wiener chaos decomposition, $\E[X_n(\by)X_n(\by')]=p!f(\by)f(\by')K_n(\by,\by')^p$.
Thus, by H\"older's inequality and \eqref{eq:strong-covariance-bound},
\begin{align*}
\E\big[\lve\xD_j\Xtd_n(\bx)\rve^2\big]
&\les C\lVe f\rVe_{L^\i(D)}^2\int_D\int_D
\lve\KK_j(\bx-\by)\KK_j(\bx-\by')\rve\lve K_n(\by,\by')\rve^p\d\by'\d\by\\
&\les C\xs_n^{2p}\theta_n^{-\xd}\lVe f\rVe_{L^\i(D)}^2
\lVe\KK_j\rVe_{L^{2/(2-\xd)}(\R^4)}(\lve\KK_j\rve*\one_D)(\bx).
\end{align*}
Since $M\ges2$, applying Young's convolution inequality yields
\begin{align*}
\Big\lVe\E\big[\lve\xD_j\Xtd_n\rve^2\big]\Big\rVe_{L^{M/2}(\R^4)}
&\les C\xs_n^{2p}\theta_n^{-\xd}\lVe f\rVe_{L^\i(D)}^2
\lVe\KK_j\rVe_{L^{2/(2-\xd)}(\R^4)}\lVe\KK_j\rVe_{L^1(\R^4)}\lVe\one_D\rVe_{L^{M/2}(\R^4)}\\
&\les C\xs_n^{2p}\theta_n^{-\xd}2^{2j\xd}\lVe f\rVe_{L^\i(D)}^2,
\end{align*}
where the last inequality comes from the standard estimates for Littlewood--Paley kernels.
Substituting this estimate into \eqref{eq:strong-TL-hypercontractivity}, we obtain
\[
\Big(\E\big[\lVe X_n\rVe_{W^{s,\i}(D)}^r\big]\Big)^{M/r}
\les C\lve\xs_n\rve^{pM}\theta_n^{-\xd M/2}\lVe f\rVe_{L^\i(D)}^M
\sum_{j=0}^\i 2^{-j(s'-\xd)M}.
\]
Since $s'>\xd$, the series converges, and this proves \eqref{eq:strong-wick-multiplier-bound}.
In particular, taking $f\equiv1$ gives (i).

(ii) As in the proof of Lemma~\ref{lem:weak-variance}, by the identity $2\sin^2 t=1-\cos(2t)$ and \eqref{eq:strong-renormalization-constant}, we have
\begin{align*}
\E[z_n^2(\bx)]&=\frac{\xs_n^2}{\pi^4}\sum_{\bk\in\Z_+^4,\lve\bk\rve\les n}
\big(\theta_n+\lve\bk\rve^2\big)^{-2}\prod_{i=1}^4(1-\cos(2k_ix_i)),\\
3\E[z_n^2(\bx)]-\theta_n&=\frac{3\xs_n^2}{\pi^4}\sum_{\varnothing\neq I\subseteq\{1,2,3,4\}}(-1)^{\lve I\rve}
\sum_{\bk_I\in\Z_+^{\lve I\rve}}c_{I,n}(\bk_I)\prod_{i\in I}\cos(2k_ix_i),
\end{align*}
where $\bk_I:=(k_i)_{i\in I}$, and, writing $m:=\lve I\rve$,
\[
c_{I,n}(\bk_I):=\sum_{\substack{\bk_{I^c}\in\Z_+^{4-m}\\\lve\bk_I\rve^2+\lve\bk_{I^c}\rve^2\les n^2}}
(\theta_n+\lve\bk_I\rve^2+\lve\bk_{I^c}\rve^2)^{-2}
\]
for $m<4$, and $c_{I,n}(\bk_I):=\one_{\{\lve\bk_I\rve\les n\}}(\theta_n+\lve\bk_I\rve^2)^{-2}$ for $m=4$.
Through comparisons of integrals, there holds
\[
c_{I,n}(\bk_I)\les C(\theta_n+\lve\bk_I\rve^2)^{-m/2}.
\]
Consequently, by the orthogonality of cosine functions,
\begin{align*}
\lVe3\E[z_n^2]-\theta_n\rVe_{L^2(D)}^2
&=\frac{9\xs_n^4}{\pi^4}\sum_{\varnothing\neq I\subseteq\{1,2,3,4\}}2^{-\lve I\rve}
\sum_{\bk_I\in\Z_+^{\lve I\rve}}\lve c_{I,n}(\bk_I)\rve^2\\
&\les C\xs_n^4\sum_{m=1}^4\sum_{\bk\in\Z_+^m}(\theta_n+\lve\bk\rve^2)^{-m}
\les C\xs_n^4\theta_n^{-1/2}.
\end{align*}
At the same time, from the above expression of $\E[z_n^2]$ and \eqref{eq:strong-renormalization-constant}, we see
\[
\lVe\E[z_n^2]\rVe_{L^\i(D)}\les\frac{16\xs_n^2}{\pi^4}\sum_{\bk\in\Z_+^4,\lve\bk\rve\les n}(\theta_n+\lve\bk\rve^2)^{-2}=\frac{16}{3}\theta_n.
\]
This proves (ii).

(iii) Applying \eqref{eq:strong-wick-multiplier-bound} with $f=(\E[z_n^2])^q$ and using (ii), we obtain
\[
\E\big[\lVe(\E[z_n^2])^q\col z_n^p\col\rVe_{W^{s,\i}(D)}^r\big]
\les C\lve\xs_n\rve^{pr}\theta_n^{-\xd r/2}\lVe\E[z_n^2]\rVe_{L^\i(D)}^{qr}
\les C\lve\xs_n\rve^{pr}\theta_n^{qr-\xd r/2}.
\]
This completes the proof.
\end{proof}

Having the desired estimates for the linear part $z_n$, we now turn to the non-linear part $v_n$.
Testing the equation as in the weak noise case would put divergent moments of $z_n$ on the right. The monotonicity of the cubic allows us to keep a multiple of $\theta_n v_n^2$ on the left. Lemma~\ref{lem:strong-renormalization} controls the error from replacing the spatially varying variance by its average.

\begin{lemma}
\label{lem:strong-nonlinear-part}
Let $D=(0,\pi)^4$, and let $v_n$ be a solution of SPDE \eqref{eq:strong-nonlinear-part}.
Suppose $\xs_n$ is uniformly bounded and $\theta_n\to\i$ as $n\to\i$.
If $\psi\in W^{1,\infty}(D)$ satisfies $0<\psi\les1$ in $D$ and $\psi(\bx)\sim\dist(\bx,\partial D)$, then for any $\xg\ges4$, there exists a constant $C>0$, independent of $n$, such that
\[
\E\left[
\int_D\psi^{\xg}
\left(
\lve\nabla v_n\rve^2
+\theta_nv_n^2+v_n^4
\right)\d\bx
\right]\les C.
\]
\end{lemma}

\begin{proof}
For simplicity, denote $Z_n:=3\E[z_n^2]-\theta_n$.
Then equation \eqref{eq:strong-nonlinear-part} can be rewritten as
\[
    -\xD v_n+av_n+(z_n+v_n)^3-z_n^3
    =-az_n-\col z_n^3\col-Z_nz_n.
\]
Notice that for any $\xa,\xb\in\R$, there holds
\[
    \left((\xa+\xb)^3-\xa^3\right)\xb
    =3\xa^2\xb^2+3\xa\xb^3+\xb^4
    \ges\frac18(\xa^2\xb^2+\xb^4),
\]
and this means
\[
    \left((z_n+v_n)^3-z_n^3\right)v_n
    \ges\frac18z_n^2v_n^2+\frac18v_n^4
    =\frac{\theta_n}{24}v_n^2+\frac18v_n^4
    +\frac18\col z_n^2\col v_n^2
    +\frac1{24}Z_nv_n^2.
\]

For $\xd>0$, define $\psi_\xd:=(\psi-\xd)^+$.
Notice that $\psi_\xd$ has compact support in $D$, and that
\[
    0\les\psi_\xd\les1,\qquad
    \lVe\nabla\psi_\xd\rVe_{L^\i(D)}
    \les\lVe\nabla\psi\rVe_{L^\i(D)}.
\]
Since $v_n\in W_{\loc}^{1,2}(D)\cap L_{\loc}^4(D)$, we have $\psi_\xd^\xg v_n\in W_0^{1,2}(D')\cap L^4(D')$ for some $D'\Subset D$.
Thus, we may use $\psi_\xd^\xg v_n$ as a test function in \eqref{eq:strong-nonlinear-part}.
It follows from the inequalities above that
\begin{align}
    \int_D\left(
        \psi_\xd^\xg\lve\nabla v_n\rve^2
        +\frac{\theta_n}{24}\psi_\xd^\xg v_n^2
        +\frac18\psi_\xd^\xg v_n^4
    \right)\d\bx
    &\les
        \xg\int_D\psi_\xd^{\xg-1}
        \lve v_n\rve\lve\nabla\psi_\xd\rve
        \lve\nabla v_n\rve\d\bx
        +\lve a\rve\int_D\psi_\xd^\xg v_n^2\d\bx
    \nonumber\\
    &+
        \left\lvert
            \int_D\psi_\xd^\xg
            (az_n+\col z_n^3\col)v_n\d\bx
        \right\rvert
        +\frac18
        \left\lvert
            \int_D\psi_\xd^\xg
            \col z_n^2\col v_n^2\d\bx
        \right\rvert
    \nonumber\\
    &+
        \frac1{24}
        \left\lvert
            \int_D\psi_\xd^\xg Z_nv_n^2\d\bx
        \right\rvert
        +
        \left\lvert
            \int_D\psi_\xd^\xg Z_nz_nv_n\d\bx
        \right\rvert.
    \label{pf:strong-nonlinear-part-1}
\end{align}

We next estimate the terms on the right-hand side of \eqref{pf:strong-nonlinear-part-1}.
Since $\xg\ges4$ and $0\les\psi_\xd\les1$, we have $\xg-2\ges\xg/2$, and hence, by the Cauchy--Schwarz and H\"older's inequalities,
\begin{align*}
    \int_D\psi_\xd^{\xg-1}
        \lve v_n\rve\lve\nabla\psi_\xd\rve
        \lve\nabla v_n\rve\d\bx
        &\les C
        \left(
            \int_D\psi_\xd^\xg
            \lve\nabla v_n\rve^2\d\bx
        \right)^{1/2}
        \left(
            \int_D\psi_\xd^{\xg-2}v_n^2\d\bx
        \right)^{1/2}\\
    &\les C
        \left(
            \int_D\psi_\xd^\xg
            \lve\nabla v_n\rve^2\d\bx
        \right)^{1/2}
        \left(
            \int_D\psi_\xd^\xg v_n^4\d\bx
        \right)^{1/4},
\end{align*}
where we have used the uniform upper bound of $\lVe\nabla\psi_\xd\rVe_{L^\i(D)}$.
It is obvious to see that
\[
    \lve a\rve\int_D\psi_\xd^\xg v_n^2\d\bx
    \les C
    \left(
        \int_D\psi_\xd^\xg v_n^4\d\bx
    \right)^{1/2}.
\]
The product rule gives the following:
\begin{align*}
    \left\lVert
        \psi_\xd^\xg v_n^2
    \right\rVert_{W^{1,1}(D)}
    &\les C\int_D\psi_\xd^{\xg-1}v_n^2\d\bx
        +C\int_D\psi_\xd^\xg
        \lve v_n\rve\lve\nabla v_n\rve\d\bx\\
    &\les C
        \left(
            \int_D\psi_\xd^\xg v_n^4\d\bx
        \right)^{1/2}
    +C
        \left(
            \int_D\psi_\xd^\xg
            \lve\nabla v_n\rve^2\d\bx
        \right)^{1/2}
        \left(
            \int_D\psi_\xd^\xg v_n^4\d\bx
        \right)^{1/4},
\end{align*}
and
\begin{align*}
    \left\lVert
        \psi_\xd^\xg v_n
    \right\rVert_{W^{1,1}(D)}
    &\les C\int_D\psi_\xd^{\xg-1}
        \lve v_n\rve\d\bx
        +C\int_D\psi_\xd^\xg
        \lve\nabla v_n\rve\d\bx\\
    &\les C
        \left(
            \int_D\psi_\xd^\xg v_n^2\d\bx
        \right)^{1/2}
        +C
        \left(
            \int_D\psi_\xd^\xg
            \lve\nabla v_n\rve^2\d\bx
        \right)^{1/2}.
\end{align*}
Notice that $\psi_\xd^\xg v_n^l\in W_0^{1,1}(D)$ for $l=1,2$, since these functions have compact support in $D$.
Due to the duality of Sobolev spaces and the above estimates, we obtain
\begin{align*}
    \bigg\lvert
        \int_D\psi_\xd^\xg
        \col z_n^2\col v_n^2\d\bx
    \bigg\rvert
    &\les
        \lVe\col z_n^2\col\rVe_{W^{-1,\i}(D)}
        \lVe\psi_\xd^\xg v_n^2\rVe_{W^{1,1}(D)}\\
    &\les C
        \lVe\col z_n^2\col\rVe_{W^{-1,\i}(D)}
        \Bigg[
            \left(
                \int_D\psi_\xd^\xg v_n^4\d\bx
            \right)^{1/2}\\
    &\no{\les C
        \lVe\col z_n^2\col\rVe_{W^{-1,\i}(D)}
        \Bigg[}
            +
            \left(
                \int_D\psi_\xd^\xg
                \lve\nabla v_n\rve^2\d\bx
            \right)^{1/2}
            \left(
                \int_D\psi_\xd^\xg v_n^4\d\bx
            \right)^{1/4}
        \Bigg],
\end{align*}
and
\begin{align*}
    \left\lvert
        \int_D\psi_\xd^\xg
        (az_n+\col z_n^3\col)v_n\d\bx
    \right\rvert
    &\les
        \lVe az_n+\col z_n^3\col\rVe_{W^{-1,\i}(D)}
        \lVe\psi_\xd^\xg v_n\rVe_{W^{1,1}(D)}\\
    &\les C
        \left(
            \lVe z_n\rVe_{W^{-1,\i}(D)}
            +\lVe\col z_n^3\col\rVe_{W^{-1,\i}(D)}
        \right)\\
    &\qquad\times
        \left[
            \left(
                \int_D\psi_\xd^\xg v_n^2\d\bx
            \right)^{1/2}
            +
            \left(
                \int_D\psi_\xd^\xg
                \lve\nabla v_n\rve^2\d\bx
            \right)^{1/2}
        \right].
\end{align*}
On the other hand, by the Cauchy--Schwarz inequality, we have
\begin{align*}
    \left\lvert
        \int_D\psi_\xd^\xg Z_nv_n^2\d\bx
    \right\rvert
    &\les
        \lVe Z_n\rVe_{L^2(D)}
        \left(
            \int_D\psi_\xd^\xg v_n^4\d\bx
        \right)^{1/2},\\
    \left\lvert
        \int_D\psi_\xd^\xg Z_nz_nv_n\d\bx
    \right\rvert
    &\les
        \lVe Z_nz_n\rVe_{L^2(D)}
        \left(
            \int_D\psi_\xd^\xg v_n^2\d\bx
        \right)^{1/2}.
\end{align*}
Substituting these estimates into \eqref{pf:strong-nonlinear-part-1} and applying Young's inequality, there holds
\begin{align*}
    \int_D\psi_\xd^\xg
        \left(
            \lve\nabla v_n\rve^2
            +\theta_n v_n^2+v_n^4
        \right)\d\bx
        \les C
        \left(
            1+\sum_{p=1}^3
            \lVe\col z_n^p\col\rVe_{W^{-1,\i}(D)}^4
            +\lVe Z_n\rVe_{L^2(D)}^2
            +\frac1{\theta_n}
                \lVe Z_nz_n\rVe_{L^2(D)}^2
        \right),
\end{align*}
where $C$ is independent of both $n$ and $\xd$.

Meanwhile, it follows from Lemma~\ref{lem:strong-renormalization} (ii) that
\[
    \frac1{\theta_n}
    \E\left[
        \lVe Z_nz_n\rVe_{L^2(D)}^2
    \right]
    =\frac1{\theta_n}
        \int_D Z_n^2\E[z_n^2]\d\bx
    \les C\lVe Z_n\rVe_{L^2(D)}^2.
\]
Since $\xs_n$ is uniformly bounded and $\theta_n\to\i$, Lemma~\ref{lem:strong-renormalization} tells us that
\[
    \E\left[
        \int_D\psi_\xd^\xg
        \left(
            \lve\nabla v_n\rve^2
            +\theta_n v_n^2+v_n^4
        \right)\d\bx
    \right]\les C,
\]
where $C$ is independent of both $n$ and $\xd$.
Since $\psi_\xd\uparrow\psi$ as $\xd\downarrow0$, the monotone convergence theorem yields
\[
    \E\left[
        \int_D\psi^\xg
        \left(
            \lve\nabla v_n\rve^2
            +\theta_n v_n^2+v_n^4
        \right)\d\bx
    \right]\les C,
\]
which completes the proof.
\end{proof}

With the preceding estimates for the linear and non-linear parts at hand, we are now in a position to prove Theorem~\ref{thm:triviality}.
The divergent damping term in Lemma~\ref{lem:strong-nonlinear-part} forces $v_n$ to vanish in a weighted Lebesgue space.
To recover the weight compatible with the boundary blow-up rate, we shall make use of the uniform weighted fourth moment estimate.
Unlike the proof of the first theorem, the argument below requires neither a compactness argument nor the identification of a limiting equation.

\begin{proof}[Proof of Theorem~\ref{thm:triviality}]
We first estimate the remainder for $0<\psi\les1$ in $D$.
Since $\xs_n^2\log n\to\i$ as $n\to\i$, the asymptotic behaviour of $\theta_n$ shown in Lemma~\ref{lem:strong-renormalization-constant} implies that $\theta_n\to\i$.
According to Lemma~\ref{lem:strong-nonlinear-part}
with $\xg=4$, there holds
\[
\lim_{n\to\i}
\E\left[\int_D\psi^4v_n^2\d\bx\right]=0,
\qquad
\sup_n\E\left[\int_D\psi^4v_n^4\d\bx\right]<\i.
\]
For any $\xd\in(0,1)$, by H\"older's inequality,
we have
\[
\begin{aligned}
\E\left[\int_D\psi^2v_n^2\d\bx\right]
&=
\E\left[\int_{\{\psi\ges\xd\}}\psi^2v_n^2\d\bx\right]
+
\E\left[\int_{\{\psi<\xd\}}\psi^2v_n^2\d\bx\right]\\
&\les
\frac1{\xd^2}
\E\left[\int_D\psi^4v_n^2\d\bx\right]
+
\lve\{\psi<\xd\}\rve^{1/2}
\left(
\E\left[\int_D\psi^4v_n^4\d\bx\right]
\right)^{1/2}.
\end{aligned}
\]
Letting $n\to\i$ yields
\[
\limsup_{n\to\i}
\E\left[\int_D\psi^2v_n^2\d\bx\right]
\les C\lve\{\psi<\xd\}\rve^{1/2}.
\]
Since $\psi>0$ in $D$, let $\xd\downarrow0$, and we obtain
\[
\lim_{n\to\i}
\E\left[\lVe\psi v_n\rVe_{L^2(D)}^2\right]=0.
\]

For $s<0$, choose $0<\xd<\eta<t<\min\{1,-s\}$.
Since $\psi$ is Lipschitz, $\psi\in W^{t,2}(D)$.
Using $W^{-t,2}(D)\hookrightarrow W^{s,2}(D)$, \eqref{eq:sobolev-negative-multiplication} and Lemma~\ref{lem:strong-renormalization} \textup{(i)} with $p=1$, $r=2$ and order $-\eta$, we obtain
\[
    \E\|\psi z_n\|_{W^{s,2}(D)}^2
    \les C\|\psi\|_{W^{t,2}(D)}^2\,\E\|z_n\|_{W^{-\eta,\i}(D)}^2
    \les C_\psi|\xs_n|^2\theta_n^{-\xd}\longrightarrow0,
\]
because $(\xs_n)$ is bounded and $\theta_n\to\i$.
Combining the two limits with $u_n=v_n+z_n$ and $L^2(D)\hookrightarrow W^{s,2}(D)$ proves the result.
\end{proof}

\begin{remark}
If the cubic term in SPDE \eqref{eq:spde-regularized} is replaced by a higher-order non-linearity $u_n^{2q+1}$ with $q\in\Z_+$, the following estimates suggest a possible extension of the triviality result.
According to the relation \eqref{eq:monomial-hermite} between ordinary powers and Wick powers, we modify the choice of $\theta_n$ in \eqref{eq:strong-renormalization-constant} as
\[
\theta_n=(2q+1)!!
\bigg(
\frac{\xs_n^2}{\pi^5}\cdot\pi
\sum_{\bk\in\Z_+^4, |\bk|\les n}
(|\bk|^2+\theta_n)^{-2}
\bigg)^q.
\]
As in the proof of Lemma~\ref{lem:strong-renormalization-constant}, we can deduce
\[
\theta_n\sim(2q+1)!!
\left(\frac{\xs_n^2\log n}{8\pi^2}\right)^q.
\]
Denote $S_n:=\big(\frac{\theta_n}{(2q+1)!!}\big)^{1/q}$.
The estimates for Wick powers in Lemma~\ref{lem:strong-renormalization} remain applicable, with the variance estimates adjusted to the scale $S_n$.

As for the non-linear part, notice that for any $\xa,\xb\in\R$, there exists a constant $c_q>0$
such that
\[
[(\xa+\xb)^{2q+1}-\xa^{2q+1}]\xb
\ges c_q(\xa^{2q}\xb^2+\xb^{2q+2}).
\]
Also, by the convexity of the function $t\mapsto t^q$ on $[0,\i)$, we have
\[
z_n^{2q}
\ges S_n^q+qS_n^{q-1}(z_n^2-S_n).
\]
These inequalities allow us to retain a divergent damping term in the weighted energy estimate, as in Lemma~\ref{lem:strong-nonlinear-part}.
Accordingly, the natural energy estimate takes the form
\[
\E\left[
\int_D\psi^\xg
\left(
\lve\nabla v_n\rve^2+\theta_nv_n^2
+\lve v_n\rve^{2q+2}
\right)\d\bx
\right]\les CS_n^{q-1},
\]
for any $\xg\ges 2+2/q$.

We recall that the classical boundary blow-up rate for the higher-order non-linearity is $O\big(\dist(\bx,\partial D)^{-1/q}\big)$.
This suggests using the multiplier $\psi^{1/q}$ in a higher-power analogue of Theorem~\ref{thm:triviality}. For $q>1$ the preceding moment bound grows with $S_n$, so the argument for $q=1$ leaves the boundary layer to be controlled. The expected conclusion is
\[
\lim_{n\to\i}
\E\big[
\lVe\psi^{1/q}u_n\rVe_{W^{s,2}(D)}^2
\big]=0,\qquad s<0.
\]
This is also consistent with the limiting behaviour of the large solution to PDE \eqref{eq:weak-higher-nonlinearity} as $b\to\i$.
\end{remark}

\section{Existence of renormalized solution}\label{sec:renormalized-solution}

We now fix unit noise intensity and use Wick renormalization. We construct the linear field with the inverse Dirichlet Laplacian and estimate the remainder directly for every $a\in\R$. This avoids inverting $-\xD+a$ and requires no prescribed boundary profile for the remainder.
We first separate a linear part $z_n$ of the equation:
\begin{equation}
\label{eq:renormalized-linear-part}
z_n=\sum_{\bk\in\Z_+^4,\lve\bk\rve\les n}\lve\bk\rve^{-2}\eta_{\bk}e_{\bk}.
\end{equation}
Then the regularized equation \eqref{eq:renormalized-regularized} is equivalent to the following:
\[
\left\{
\begin{aligned}
&-\xD u_n+au_n-3\E[z_n^2]u_n+u_n^3=\xi_n&&\text{in }D,\\
&u_n=\i&&\text{on }\partial D.
\end{aligned}
\right.
\]
Let $u_{m,n}$ solve the finitely valued boundary problems below:
\begin{align*}
&\left\{
\begin{aligned}
&-\xD u_{0,n}+au_{0,n}-3\E[z_n^2]u_{0,n}+u_{0,n}^3=\xi_n &&\text{in }D,\\
&u_{0,n}=0 &&\text{on }\partial D,
\end{aligned}
\right.\\
&\left\{
\begin{aligned}
&-\xD u_{m,n}+a^+u_{m,n}+u_{m,n}^3=a^-u_{m-1,n}+3\E[z_n^2]u_{m-1,n}+\xi_n &&\text{in }D,\\
&u_{m,n}=m &&\text{on }\partial D.
\end{aligned}
\right.
\end{align*}
For each $n$, we fix the following measurable choice of the regularized solutions.
We take $u_{0,n}$ to be the solution produced by the monotone iteration in the proof of Lemma~\ref{lem:m-boundary}, starting from the explicit super-solution used there.
Every iterate is a measurable function of the finite Gaussian vector $(\eta_{\bk})_{\lve\bk\rve\les n}$.
Once $u_{m-1,n}$ is fixed, the operator on the left-hand side of the equation for $u_{m,n}$ is strictly monotone, so $u_{m,n}$ is uniquely determined and depends measurably on $u_{m-1,n}$ and $\xi_n$.
Consequently, the limits $u_n$ and $v_n:=u_n-z_n$ below are $\sigma(\xi)$-measurable as random variables with values in $L^2_{\loc}(D)$.
Then in the spirit of Proposition~\ref{prop:i-boundary}, we know $u_{m,n}$ increases as $m\to\i$ to some weak large solution $u_n$ of equation \eqref{eq:renormalized-regularized}.

It is obvious that the remaining non-linear part $v_n=u_n-z_n$ satisfies
\begin{equation}
\label{eq:renormalized-nonlinear-part}
\left\{
\begin{aligned}
&-\xD v_n+a(z_n+v_n)+\col z_n^3\col+3\col z_n^2\col v_n+3z_nv_n^2+v_n^3=0&&\text{in }D,\\
&v_n=\i&&\text{on }\partial D.
\end{aligned}
\right.
\end{equation}
As in the preceding section, we shall investigate the linear and non-linear parts separately. In contrast to the strong noise case, the Wick powers of $z_n$ are no longer expected to vanish, but to converge to non-trivial random distributions.
We first prove their convergence in negative-order Sobolev spaces as below.

\begin{lemma}
\label{lem:renormalization-cauchy}
Let $D=(0,\pi)^4$, and let $z_n$ be the Gaussian field defined in \eqref{eq:renormalized-linear-part}.
Then for each $l\in\Z_+$, any $s<0$, any $p\ges1$, and any $0<\xd<\min\{-s,1\}$, there exists a constant $C>0$, independent of $m<n$, such that
\[
    \E\Big[
        \big\lVe
            \col z_n^l\col-\col z_m^l\col
        \big\rVe_{W^{s,\i}(D)}^p
    \Big]
    \les C m^{-\xd p/l}.
\]
In particular, the sequence $\col z_n^l\col$ is Cauchy in $L^p(\xO;W^{s,\i}(D))$, and there exists some $\col z^l\col\in L^p(\xO;W^{s,\i}(D))$ satisfying
\[
    \lim_{n\to\i}
    \E\Big[
        \big\lVe
            \col z_n^l\col-\col z^l\col
        \big\rVe_{W^{s,\i}(D)}^p
    \Big]
    =0.
\]
\end{lemma}

\begin{proof}
We borrow the idea in the proof of Lemma~\ref{lem:strong-renormalization} to estimate the difference of Wick powers.
For $m<n$, set $Y_{m,n}:=\col z_n^l\col-\col z_m^l\col$, and denote the covariance function of $z_n$ by
\[
K_n(\bx,\by):=\E[z_n(\bx)z_n(\by)]
=\sum_{\bk\in\Z_+^4,\lve\bk\rve\les n}
\lve\bk\rve^{-4}e_{\bk}(\bx)e_{\bk}(\by).
\]
Since the Gaussian random variables $\eta_{\bk}$ are mutually independent, we have $\E[z_n(\bx)z_m(\by)]=K_m(\bx,\by)$.
It follows from the property of Wiener chaos decomposition that
\[
\E[Y_{m,n}(\bx)Y_{m,n}(\by)]
=l!\big(K_n(\bx,\by)^l-K_m(\bx,\by)^l\big).
\]
Fix $0<\xd<\min\{-s,1\}$, and set conjugate exponents $q:=2l/\xd$, $q':=2l/(2l-\xd)$.
By the uniform boundedness of the eigenfunctions
$e_{\bk}$ and Lemma~\ref{lem:hausdorff-young}, we have
\[
\sup_{\bx\in D}\lVe K_n(\bx,\cdot)\rVe_{L^q(D)}
\les C\bigg(
\sum_{\bk\in\Z_+^4}\lve\bk\rve^{-4q'}
\bigg)^{1/q'}
\les C,
\]
where the last series converges because $q'>1$.
In the same manner, there holds
\[
\sup_{\bx\in D}
\lVe K_n(\bx,\cdot)-K_m(\bx,\cdot)\rVe_{L^q(D)}
\les C\bigg(
\sum_{\bk\in\Z_+^4,m<\lve\bk\rve\les n}
\lve\bk\rve^{-4q'}
\bigg)^{1/q'}
\les C m^{-2\xd/l}.
\]
Therefore, by H\"older's inequality,
\begin{align*}
&\sup_{\bx\in D}
\lVe K_n(\bx,\cdot)^l-K_m(\bx,\cdot)^l
\rVe_{L^{2/\xd}(D)}
\\
&\quad\les C\sup_{\bx\in D}
\lVe K_n(\bx,\cdot)-K_m(\bx,\cdot)
\rVe_{L^q(D)}
\times
\sup_{\bx\in D}
\Big(
\lVe K_n(\bx,\cdot)\rVe_{L^q(D)}
+\lVe K_m(\bx,\cdot)\rVe_{L^q(D)}
\Big)^{l-1}
\\
&\quad\les C m^{-2\xd/l}.
\end{align*}
Now, denote the zero extension of $Y_{m,n}$ to $\R^4$ by $\Ytd_{m,n}$.
As in the proof of Lemma~\ref{lem:strong-renormalization} (i), let $s'=(\xd+\min\{-s,1\})/2$,
and choose a sufficiently large $M\in\Z_+$ such that
\[
M\ges\max\{2,p\},\qquad
s'+4/M<\min\{-s,1\}.
\]
Since $\xD_j\Ytd_{m,n}(\bx)$ belongs to the
$l$-th homogeneous Wiener chaos, the same argument
leading to \eqref{eq:strong-TL-hypercontractivity} yields
\[
\Big(\E\big[
\lVe Y_{m,n}\rVe_{W^{s,\i}(D)}^p
\big]\Big)^{M/p}
\les C\sum_{j=0}^{\i}2^{-js'M}
\Big\lVe\E\big[
\lve\xD_j\Ytd_{m,n}\rve^2
\big]\Big\rVe_{L^{M/2}(\R^4)}^{M/2}.
\]
Also, repeat the estimates for Littlewood--Paley kernels in the proof of Lemma~\ref{lem:strong-renormalization} (i), and we obtain
\[
\Big\lVe\E\big[
\lve\xD_j\Ytd_{m,n}\rve^2
\big]\Big\rVe_{L^{M/2}(\R^4)}
\les C 2^{2j\xd}
\sup_{\bx\in D}
\lVe K_n(\bx,\cdot)^l-K_m(\bx,\cdot)^l
\rVe_{L^{2/\xd}(D)}
\les C m^{-2\xd/l}2^{2j\xd}.
\]
Combining the above two estimates, we have
\[
\Big(\E\big[
\lVe Y_{m,n}\rVe_{W^{s,\i}(D)}^p
\big]\Big)^{M/p}
\les C m^{-\xd M/l}
\sum_{j=0}^{\i}2^{-j(s'-\xd)M}.
\]
Since $s'>\xd$, the series converges, and hence,
\[
\E\Big[
\big\lVe\col z_n^l\col-\col z_m^l\col
\big\rVe_{W^{s,\i}(D)}^p
\Big]
\les C m^{-\xd p/l}.
\]
Thus, $\col z_n^l\col$ is a Cauchy sequence in $L^p(\xO;W^{s,\i}(D))$, and the existence of its limit follows from the completeness of this space.
\end{proof}

For the subsequent analysis of the non-linear part, we prefer to work path-wise.
The quantitative estimate in Lemma~\ref{lem:renormalization-cauchy} allows us to strengthen the convergence to almost-sure convergence along the whole sequence, on a common event for all orders of Wick powers and all negative smoothness.

\begin{corollary}
\label{cor:renormalization-as-convergence}
There exists a measurable event $\xO_0$ with $\P(\xO_0)=1$ such that, simultaneously for all
$l\in\Z_+$ and $s<0$,
\[
\lim_{n\to\i}
\big\lVe\col z_n^l\col-\col z^l\col\big\rVe_{W^{s,\i}(D)}
=0
\qquad\text{on }\xO_0.
\]
\end{corollary}

\begin{proof}
Fix $l\in\Z_+$ and $s<0$.
Choose $0<\xd<\min\{-s,1\}$ and $p>l/\xd$.
From Lemma~\ref{lem:renormalization-cauchy}, we know that
\[
\E\Big[
\big\lVe\col z_n^l\col-\col z^l\col
\big\rVe_{W^{s,\i}(D)}^p
\Big]
\les Cn^{-\xd p/l}.
\]
Since $\xd p/l>1$, there holds
\[
\sum_{n=1}^{\i}
\E\Big[
\big\lVe\col z_n^l\col-\col z^l\col
\big\rVe_{W^{s,\i}(D)}^p
\Big]<\i.
\]
It follows from Tonelli's theorem that
\[
\lim_{n\to\i}
\big\lVe\col z_n^l\col-\col z^l\col
\big\rVe_{W^{s,\i}(D)}=0
\qquad\text{a.s.}
\]
To obtain a common event of probability one, set $s_k=-1/k$ for $k\in\Z_+$, and define
\[
\xO_0:=
\bigcap_{l,k\in\Z_+}
\bigg\{
\lim_{n\to\i}
\big\lVe\col z_n^l\col-\col z^l\col
\big\rVe_{W^{s_k,\i}(D)}=0
\bigg\}.
\]
Since the intersection is countable, we have $\P(\xO_0)=1$.
For any $s<0$, choose $k\in\Z_+$ sufficiently large such that $s<s_k$.
By the continuous embedding $W^{s_k,\i}(D)\hookrightarrow W^{s,\i}(D)$, the asserted convergence holds on $\xO_0$ for all $l\in\Z_+$ and $s<0$.
This finishes the proof. 
\end{proof}

We now focus on the non-linear part $v_n$.
At an arbitrary mass the limiting equation may have several weak large solutions. Path-wise compactness therefore has to be combined with a measurable choice of a cluster point.
To ensure the measurability of the renormalized solution, we need the following standard measurable-selection result.

\begin{lemma}
\label{lem:measurable-cluster-selection}
Let $(E,d)$ be a Polish space and let $X_j:\xO\to E$ be measurable.
Suppose that $\{X_j(\omega):j\in\Z_+\}$ is relatively compact in $E$ for almost every $\omega$.
Then there exists an $E$-valued measurable random variable $X$ such that $X(\omega)$ is a cluster point of $(X_j(\omega))_{j\in\Z_+}$ for almost every $\omega$.
\end{lemma}

\begin{proof}
On the event of relative compactness, define
\[
K(\omega):=\bigcap_{N=1}^{\i}\overline{\{X_j(\omega):j\ges N\}}^{\,E},
\]
and put $K(\omega):=\{x_0\}$ on its null complement, for a fixed $x_0\in E$.
The multifunction $K$ is measurable and has non-empty compact values. Indeed, relative compactness can be tested by finite covers of radii $1/m$ with centres in a fixed countable dense set, using a complete metric. On this event $\dist(x,K)=\liminf_jd(x,X_j)$ for every such centre $x$, which gives measurability.
The Kuratowski--Ryll-Nardzewski selection theorem therefore provides a measurable selector $X(\omega)\in K(\omega)$ (see \cite[Theorem 18.13]{Aliprantis-Border-2006} or \cite{Kuratowski-Ryll-Nardzewski-1965}).
\end{proof}

The almost-sure convergence of the Wick powers of $z_n$ provides the main stochastic input for the analysis of equation \eqref{eq:renormalized-nonlinear-part}.
For the weighted estimate we test against a multiple of $v_n$ that vanishes at the boundary. The weight allows $v_n$ to grow there, and is bounded away from zero on each compact subdomain. Rellich's theorem then gives local compactness.

\begin{lemma}
\label{lem:renormalized-measurable-compactness}
There exists a $\sigma(\xi)$-measurable $L^2_{\loc}(D)$-valued random variable $v$ such that, almost surely, $v$ is a cluster point of $(v_n)_{n\in\Z_+}$ in $L^2_{\loc}(D)$.
Moreover, for every $\xg\ges4$,
\[
v\in W^{1,2}(D,\psi^{\xg})\cap L^4(D,\psi^{\xg})\qquad\text{a.s.}
\]
\end{lemma}

\begin{proof}
Recall that $\psi\in W^{1,\i}(D)$ satisfies $0<\psi\les1$
in $D$ and $\psi(\bx)\sim\dist(\bx,\partial D)$ near
$\partial D$.
Fix $\xe\in(0,1)$, and let $\xO_0$ be given by
Corollary~\ref{cor:renormalization-as-convergence}.
By taking a smaller event of probability one if necessary,
we may assume that, on $\xO_0$, for every $n\in\Z_+$,
$v_n\in W_{\loc}^{1,2}(D)\cap L_{\loc}^4(D)$ and
equation \eqref{eq:renormalized-nonlinear-part} holds
in the distributional sense.

For $\xd>0$, define $\psi_\xd:=(\psi-\xd)^+$.
Notice that $\psi_\xd$ has compact support in $D$,
and that
\[
    0\les\psi_\xd\les1,\qquad
    \lVe\nabla\psi_\xd\rVe_{L^\i(D)}
    \les\lVe\nabla\psi\rVe_{L^\i(D)}.
\]
Since $v_n\in W_{\loc}^{1,2}(D)\cap L_{\loc}^4(D)$,
we have
$\psi_\xd^\xg v_n\in W_0^{1,2}(D')\cap L^4(D')$
for some $D'\Subset D$ whenever $\xg\ges4$.
Thus, by approximation, we may use $\psi_\xd^\xg v_n$
as a test function in
\eqref{eq:renormalized-nonlinear-part}.
We obtain
\begin{equation}\label{pf:renormalized-solution-1}
\begin{aligned}
\int_D\big(
    \psi_\xd^\xg\lve\nabla v_n\rve^2
    +\psi_\xd^\xg v_n^4
\big)
&=\int_D\big(
    -\xg\psi_\xd^{\xg-1}v_n
    \nabla\psi_\xd\cdot\nabla v_n
    -a\psi_\xd^\xg v_n^2
    -az_n\psi_\xd^\xg v_n\\
&\no{=\int_D\big(}
    -\col z_n^3\col\psi_\xd^\xg v_n
    -3\col z_n^2\col\psi_\xd^\xg v_n^2
    -3z_n\psi_\xd^\xg v_n^3
\big).
\end{aligned}
\end{equation}
Since $\xg\ges4$ and $0\les\psi_\xd\les1$, we have
$\psi_\xd^{\xg-2}\les\psi_\xd^{\xg/2}$.
For the first two integrals on the right side,
we apply H\"older's inequality,
\begin{align}
\notag
\bigg\lve
    \int_D\xg\psi_\xd^{\xg-1}v_n
    \nabla\psi_\xd\cdot\nabla v_n
\bigg\rve
&\les
\bigg(
    \int_D\psi_\xd^\xg\lve\nabla v_n\rve^2
\bigg)^{1/2}
\bigg(
    \int_D\xg^2\psi_\xd^{\xg-2}
    \lve\nabla\psi_\xd\rve^2v_n^2
\bigg)^{1/2}\\
\label{pf:renormalized-solution-2}
&\les C
\bigg(
    \int_D\psi_\xd^\xg\lve\nabla v_n\rve^2
\bigg)^{1/2}
\bigg(
    \int_D\psi_\xd^\xg v_n^4
\bigg)^{1/4},\\
\label{pf:renormalized-solution-3}
\bigg\lve
    \int_Da\psi_\xd^\xg v_n^2
\bigg\rve
&\les C
\bigg(
    \int_D\psi_\xd^\xg v_n^4
\bigg)^{1/2},
\end{align}
where we have used the uniform upper bound of
$\lVe\nabla\psi_\xd\rVe_{L^\i(D)}$.
For $l=1,2,3$, it follows from the local regularity
of $v_n$ and the product rule that
$\psi_\xd^\xg v_n^l\in W^{1,1}(D)$.
Since $\psi_\xd^\xg v_n^l$ has compact support in $D$,
we have
\[
    \psi_\xd^\xg v_n^l
    \in W_0^{1,1}(D)
    \hookrightarrow W_0^{\xe,1}(D).
\]
Using the duality and the interpolation inequality
of Sobolev norms \eqref{eq:sobolev-interpolation}
entails
\begin{align}
\label{pf:renormalized-solution-4}
\bigg\lve
    \int_Daz_n\psi_\xd^\xg v_n
\bigg\rve
&\les C
    \lVe z_n\rVe_{W^{-\xe,\i}(D)}
    \lVe\psi_\xd^\xg v_n\rVe_{W^{\xe,1}(D)}
\les C
    \lVe z_n\rVe_{W^{-\xe,\i}(D)}
    \lVe\psi_\xd^\xg v_n\rVe_{W^{1,1}(D)},\\
\notag
\bigg\lve
    \int_D\col z_n^{4-l}\col\psi_\xd^\xg v_n^l
\bigg\rve
&\les
    \lVe\col z_n^{4-l}\col\rVe_{W^{-\xe,\i}(D)}
    \lVe\psi_\xd^\xg v_n^l\rVe_{W^{\xe,1}(D)}\\
\label{pf:renormalized-solution-5}
&\les C
    \lVe\col z_n^{4-l}\col\rVe_{W^{-\xe,\i}(D)}
    \lVe\psi_\xd^\xg v_n^l\rVe_{W^{1,1}(D)}^\xe
    \lVe\psi_\xd^\xg v_n^l\rVe_{L^1(D)}^{1-\xe},
    \quad l=1,2,3.
\end{align}
Then we observe that for $l=1,2,3$,
\begin{align}
\notag
\lVe\psi_\xd^\xg v_n^l\rVe_{W^{1,1}(D)}
&=\int_D
    \big\lve\nabla(\psi_\xd^\xg v_n^l)\big\rve
    +\big\lve\psi_\xd^\xg v_n^l\big\rve\\
\notag
&\les\int_D
    l\psi_\xd^\xg\lve\nabla v_n\rve
    \lve v_n\rve^{l-1}
    +\xg\psi_\xd^{\xg-1}
    \lve\nabla\psi_\xd\rve\lve v_n\rve^l
    +\psi_\xd^\xg\lve v_n\rve^l\\
\notag
&\les C
\bigg(
    \int_D\psi_\xd^\xg\lve\nabla v_n\rve^2
\bigg)^{1/2}
\bigg(
    \int_D\psi_\xd^\xg v_n^{2(l-1)}
\bigg)^{1/2}
+C\bigg(
    \int_D\psi_\xd^{4(\xg-1)/l}v_n^4
\bigg)^{l/4}\\
\label{pf:renormalized-solution-6}
&\les C
\bigg(
    \int_D\psi_\xd^\xg\lve\nabla v_n\rve^2
\bigg)^{1/2}
\bigg(
    \int_D\psi_\xd^\xg v_n^4
\bigg)^{(l-1)/4}
+C\bigg(
    \int_D\psi_\xd^\xg v_n^4
\bigg)^{l/4},
\end{align}
where the last inequality follows from
$2(l-1)\les4$ and $4(\xg-1)/l\ges\xg$
for $\xg\ges4$ and $l=1,2,3$.
Meanwhile, H\"older's inequality gives
\[
    \lVe\psi_\xd^\xg v_n^l\rVe_{L^1(D)}
    \les C\bigg(
        \int_D\psi_\xd^\xg v_n^4
    \bigg)^{l/4},
    \qquad l=1,2,3.
\]
Note that all the constants in the above estimates
are independent of $n$ and $\xd$.
Putting \eqref{pf:renormalized-solution-1}-
\eqref{pf:renormalized-solution-6} together gives
\begin{align*}
\int_D\big(
    \psi_\xd^\xg\lve\nabla v_n\rve^2
    +\psi_\xd^\xg v_n^4
\big)
&\les C
\bigg(
    \int_D\psi_\xd^\xg\lve\nabla v_n\rve^2
\bigg)^{1/2}
\bigg(
    \int_D\psi_\xd^\xg v_n^4
\bigg)^{1/4}
+C\bigg(
    \int_D\psi_\xd^\xg v_n^4
\bigg)^{1/2}\\
&\no{=}+C
    \lVe z_n\rVe_{W^{-\xe,\i}(D)}
\bigg(
    \int_D\psi_\xd^\xg\lve\nabla v_n\rve^2
\bigg)^{1/2}
+C
    \lVe z_n\rVe_{W^{-\xe,\i}(D)}
\bigg(
    \int_D\psi_\xd^\xg v_n^4
\bigg)^{1/4}\\
&\no{=}+C\sum_{l=1}^3
    \lVe\col z_n^{4-l}\col\rVe_{W^{-\xe,\i}(D)}
\bigg(
    \int_D\psi_\xd^\xg v_n^4
\bigg)^{l/4}\\
&\no{=}+C\bigg(
    \int_D\psi_\xd^\xg\lve\nabla v_n\rve^2
\bigg)^{\xe/2}
\sum_{l=1}^3
    \lVe\col z_n^{4-l}\col\rVe_{W^{-\xe,\i}(D)}
\bigg(
    \int_D\psi_\xd^\xg v_n^4
\bigg)^{(l-\xe)/4}.
\end{align*}
Since $\xe\in(0,1)$, we have
\[
    \frac{\xe}{2}+\frac{l-\xe}{4}
    \les\frac{3+\xe}{4}<1,
    \qquad l=1,2,3,
\]
and hence, Young's inequality applies,
\[
    \int_D\big(
        \psi_\xd^\xg\lve\nabla v_n\rve^2
        +\psi_\xd^\xg v_n^4
    \big)
    \les C\bigg(
        1+\sum_{l=1}^3
        \lVe\col z_n^l\col\rVe_{W^{-\xe,\i}(D)}
        ^{4/(1-\xe)}
    \bigg),
\]
where $C$ is independent of $n$ and $\xd$. Its dependence on $a$ in \eqref{pf:renormalized-solution-1}--\eqref{pf:renormalized-solution-6} is through an upper bound on $|a|$.
Since $\psi_\xd\uparrow\psi$ as $\xd\downarrow0$,
the monotone convergence theorem yields
\[
    \int_D\big(
        \psi^\xg\lve\nabla v_n\rve^2
        +\psi^\xg v_n^4
    \big)
    \les C\bigg(
        1+\sum_{l=1}^3
        \lVe\col z_n^l\col\rVe_{W^{-\xe,\i}(D)}
        ^{4/(1-\xe)}
    \bigg).
\]
According to Corollary~\ref{cor:renormalization-as-convergence},
we obtain
\begin{equation}
\label{pf:renormalized-solution-7}
\sup_{n\in\Z_+}
\int_D\big(
    \psi^\xg\lve\nabla v_n\rve^2+\psi^\xg v_n^4
\big)
\les C\bigg(
    1+\sum_{l=1}^3\sup_{n\in\Z_+}
    \lVe\col z_n^l\col\rVe_{W^{-\xe,\i}(D)}
    ^{4/(1-\xe)}
\bigg)<\i
\quad\text{a.s.}
\end{equation}

Take $\xg=4$ in the preceding estimate.
On each $D'\Subset D$, the function $\psi$ is bounded
away from zero, and hence $(v_n)$ is bounded in
$W^{1,2}(D')$.
By the Rellich compactness theorem and a diagonal argument,
$(v_n)$ is relatively compact in the Polish space
$E:=L^2_{\loc}(D)$.
The random variables $v_n$ are $\sigma(\xi)$-measurable
by our fixed construction above.
Therefore, Lemma~\ref{lem:measurable-cluster-selection}
yields a $\sigma(\xi)$-measurable $E$-valued random
variable $v$ which is almost surely a cluster point
of $(v_n)$.
For almost every $\omega$, choose a subsequence converging
to this already measurably selected $v(\omega)$
in $L^2_{\loc}(D)$.
The weighted bound \eqref{pf:renormalized-solution-7}
and weak compactness show that
$v\in W^{1,2}(D,\psi^4)\cap L^4(D,\psi^4)$.
Since $0<\psi\les1$, the inequality $\psi^\xg\les\psi^4$
gives $v\in W^{1,2}(D,\psi^\xg)\cap L^4(D,\psi^\xg)$
for $\xg\ges4$.
\end{proof}

It remains to identify the equation and the boundary condition of the cluster point. Interpolation gives the local convergence needed for the products with Wick powers. At the boundary we use a different estimate. For every fixed $k$ we bound $(v_n-k)^-$ in $W_0^{1,2}(D)$ without a weight. Its weak limit has zero trace, and so, inherits boundary explosion.

\begin{lemma}
\label{lem:renormalized-identification}
Let $v$ be the measurable cluster point obtained in Lemma~\ref{lem:renormalized-measurable-compactness}.
Then, almost surely, $v$ satisfies equation \eqref{eq:renormalized-limit} in the distributional sense and $(v-k)^-\in W_0^{1,2}(D)$ for every $k\in\Z_+$.
\end{lemma}

\begin{proof}
Fix a sample point in the probability-one event on which the conclusions of Corollary~\ref{cor:renormalization-as-convergence} and Lemma~\ref{lem:renormalized-measurable-compactness} hold.
By the definition of a cluster point, there exists a subsequence, again denoted by $(v_n)$, such that
\[
v_n\longrightarrow v\quad\text{in }L^2_{\loc}(D)\quad\text{and a.e. on }D.
\]
Along the same subsequence, $\col z_n^l\col\to\col z^l\col$ in $W^{-\xe,\i}(D)$ for $l=1,2,3$.

Let $D'\Subset D$.
The local $W^{1,2}$ and $L^4$ bounds give the gradient estimate by the product rule and strong convergence by uniform integrability of $|v_n|^l$ for $l<4$. Thus for $l=1,2,3$,
\[
\sup_n\lVe v_n^l\rVe_{W^{1,1}(D')}<\i,
\qquad
v_n^l\longrightarrow v^l\quad\text{in }L^1(D').
\]
The interpolation inequality \eqref{eq:sobolev-interpolation} therefore gives
\begin{equation}
\label{pf:renormalized-identification-1}
v_n^l\longrightarrow v^l\quad\text{in }W^{\xe,1}(D'),
\qquad l=1,2,3.
\end{equation}
For $\xf\in C_c^{\i}(D')$, the regularized equation \eqref{eq:renormalized-nonlinear-part} gives
\[
\int_D\big(\nabla v_n\cdot\nabla\xf+az_n\xf+av_n\xf+\col z_n^3\col\xf+3\col z_n^2\col v_n\xf+3z_nv_n^2\xf+v_n^3\xf\big)=0.
\]
For example,
\begin{align*}
\big\lve\langle\col z_n^2\col,v_n\xf\rangle-\langle\col z^2\col,v\xf\rangle\big\rve
&\les\big\lVe\col z_n^2\col-\col z^2\col\big\rVe_{W^{-\xe,\i}(D)}\lVe v_n\xf\rVe_{W^{\xe,1}(D)}\\
&\quad+\big\lVe\col z^2\col\big\rVe_{W^{-\xe,\i}(D)}\lVe(v_n-v)\xf\rVe_{W^{\xe,1}(D)},
\end{align*}
which tends to zero by \eqref{pf:renormalized-identification-1}. Multiplication by $\xf$, followed by zero extension from a neighbourhood of its support, gives the indicated convergence on $D$. The term containing $z_nv_n^2$ is treated in the same way.
All other terms pass to the limit directly, using local weak convergence of the gradients and strong $L^1$ convergence of the cubes. 
We obtain
\[
\int_D\big(\nabla v\cdot\nabla\xf+az\xf+av\xf+\col z^3\col\xf+3\col z^2\col v\xf+3zv^2\xf+v^3\xf\big)=0.
\]

It remains to verify the large boundary condition.
Since $u_n$ is a weak large solution and $z_n\in W_0^{1,2}(D)\cap L^{\i}(D)$, the truncation property is stable under the translation $v_n=u_n-z_n$.
Indeed, if $M_n:=\lVe z_n\rVe_{L^{\i}(D)}$, then
\[
0\les(v_n-k)^-\les\big(u_n-(k+M_n)\big)^-.
\]
The function on the right belongs to $W_0^{1,2}(D)$.
In fact, the truncation property of $u_n$ extends from positive integers to positive real numbers since $(u_n-t)^-=\big((u_n-m)^--(m-t)\big)^+$ for any integer $m\ges t>0$.
On the set where $(v_n-k)^->0$, we have $u_n<k+M_n$ and
\[
\nabla(v_n-k)^-
=\nabla z_n+\nabla\big(u_n-(k+M_n)\big)^-.
\]
This means $(v_n-k)^-\in W_0^{1,2}(D)$.
Moreover, by the Sobolev embedding in dimension four, we have $(v_n-k)^-\in L^4(D)$.

Write $H=(v_n-k)^-$ and choose $\eta_j\in C_c^\i(D)$ tending to $H$ in $W_0^{1,2}(D)$. Then $H_j:=H\wedge\eta_j^+$ has compact support, $0\les H_j\les H$, and $H_j\to H$ in $W_0^{1,2}(D)$ and in $L^4(D)$. We may test the equation by $-H_j$. Indeed, on each compact subdomain multiplication by $v_n^l$, $l=0,1,2$, maps compactly supported $W^{1,2}$ tests continuously into $W_0^{1,1}(D)$ by the product rule and $W^{1,2}\hookrightarrow L^4$. Thus density justifies the test even for coefficients in $W^{-\xe,\i}(D)$.

On $\{H>0\}$ we have $v_n=k-H$ and $\nabla v_n=-\nabla H$. Both $H_j$ and its gradient vanish a.e. on $\{H=0\}$. For $l=0,1,2$ the products $v_n^lH_j=(k-H)^lH_j$ converge to $(k-H)^lH$ in $W_0^{1,1}(D)$, since $H\in W_0^{1,2}(D)\cap L^4(D)$. The cubic term converges in $L^1$ by H\"older's inequality. Passing to the limit therefore gives
\[
\int_D\lve\nabla(v_n-k)^-\rve^2
\mathrel{=}\int_D(v_n-k)^-
\big[
    az_n+av_n+\col z_n^3\col
    +3\col z_n^2\col v_n+3z_nv_n^2+v_n^3
\big].
\]
Integrals involving a distribution here and below denote its duality pairing with the indicated product.
It follows from H\"older's inequality that
\begin{equation}
\label{pf:renormalized-identification-2}
\begin{aligned}
\bigg\lve\int_D(v_n-k)^-v_n\bigg\rve
&\les\int_D\big((v_n-k)^-\big)^2+k\int_D(v_n-k)^-\\
&\les C\bigg(\int_D\big((v_n-k)^-\big)^4\bigg)^{1/2}+C\bigg(\int_D\big((v_n-k)^-\big)^4\bigg)^{1/4},\\
\int_D(v_n-k)^-v_n^3
&=\int_D\sum_{j=0}^3(-1)^{j+1}\begin{pmatrix}3\\j\end{pmatrix}k^{j}\big((v_n-k)^-\big)^{4-j}\\
&\les-\int_D\big((v_n-k)^-\big)^4+C\sum_{j=1}^3\bigg(\int_D\big((v_n-k)^-\big)^4\bigg)^{j/4}.
\end{aligned}
\end{equation}
Since $(v_n-k)^-\in W_0^{1,2}(D)\cap L^4(D)$, it follows from the product rule and H\"older's inequality that, for $j=1,2,3$,
\[
\big((v_n-k)^-\big)^j\in W^{1,1}(D).
\]
Moreover, by approximating $(v_n-k)^-$ with $C_c^{\i}$-functions in $W^{1,2}(D)$, and hence in $L^4(D)$, we see that
\[
\big((v_n-k)^-\big)^j
\in W_0^{1,1}(D)
\hookrightarrow W_0^{\xe,1}(D),
\qquad j=1,2,3.
\]
Again, applying the duality of Sobolev spaces and the interpolation inequality \eqref{eq:sobolev-interpolation}, we obtain
\begin{equation}
\label{pf:renormalized-identification-3}
\begin{aligned}
\bigg\lve\int_D(v_n-k)^-z_n\bigg\rve
&\les\lVe z_n\rVe_{W^{-\xe,\i}(D)}\lVe(v_n-k)^-\rVe_{W^{\xe,1}(D)}\\
&\les C\lVe z_n\rVe_{W^{-\xe,\i}(D)}\lVe(v_n-k)^-\rVe_{W^{1,1}(D)},
\end{aligned}
\end{equation}
and for $l=0,1,2$, expanding before taking absolute values gives
\[
Hv_n^l=H(k-H)^l
=\sum_{j=1}^{l+1}(-1)^{j-1}\binom{l}{j-1}k^{l+1-j}H^j.
\]
Consequently, with constants depending on $k$,
\begin{equation}
\label{pf:renormalized-identification-4}
\begin{aligned}
\bigg\lve\int_D(v_n-k)^-\col z_n^{3-l}\col v_n^{l}\bigg\rve
&\les C\sum_{j=1}^{l+1}\bigg\lve\int_D\col z_n^{3-l}\col\big((v_n-k)^-\big)^j\bigg\rve\\
&\les C\lVe\col z_n^{3-l}\col\rVe_{W^{-\xe,\i}(D)}\sum_{j=1}^{l+1}\big\lVe\big((v_n-k)^-\big)^j\big\rVe_{W^{\xe,1}(D)}\\
&\les C\lVe\col z_n^{3-l}\col\rVe_{W^{-\xe,\i}(D)}\sum_{j=1}^{l+1}\big\lVe\big((v_n-k)^-\big)^j\big\rVe_{W^{1,1}(D)}^{\xe}\big\lVe\big((v_n-k)^-\big)^j\big\rVe_{L^1(D)}^{1-\xe}.
\end{aligned}
\end{equation}
Copying the idea from \eqref{pf:renormalized-solution-6}, and applying the Poincar\'e inequality in $W_0^{1,1}(D)$, we have
\begin{align}
\notag
\big\lVe\big((v_n-k)^-\big)^j
\big\rVe_{W^{1,1}(D)}
&\les C\int_D
    \big\lve\nabla\big((v_n-k)^-\big)^j\big\rve\\
\notag
&\les C\int_D
    \big((v_n-k)^-\big)^{j-1}
    \lve\nabla(v_n-k)^-\rve\\
\label{pf:renormalized-identification-5}
&\les C
\bigg(
    \int_D\lve\nabla(v_n-k)^-\rve^2
\bigg)^{1/2}
\bigg(
    \int_D\big((v_n-k)^-\big)^4
\bigg)^{(j-1)/4},
\end{align}
where $j=1,2,3$.
Now combining all of estimates \eqref{pf:renormalized-identification-2}-\eqref{pf:renormalized-identification-5}, we can use Young's inequality to conclude that
\[
\sup_{n\in\Z_+}\int_D\Big(\lve\nabla(v_n-k)^-\rve^2+\big((v_n-k)^-\big)^4\Big)
\les C\bigg(1+\sum_{l=1}^3\sup_{n\in\Z_+}\lVe\col z_n^l\col\rVe_{W^{-\xe,\i}(D)}^{4/(1-\xe)}\bigg)<\i.
\]
Indeed, the total degree of mixed terms $\lVe H\rVe_{W^{1,2}}^{\xe}\lVe H\rVe_{L^4}^{j-\xe}$ in the two energies is $\xe/2+(j-\xe)/4=(j+\xe)/4<1$ for $1\les j\les3$.
Thus $(v_n-k)^-$ has a subsequence converging weakly in $W_0^{1,2}(D)$.
On the other hand, the Lipschitz continuity of $r\mapsto(r-k)^-$ and the local $L^2$-convergence of $v_n$ imply
\[
(v_n-k)^-\longrightarrow(v-k)^-\qquad\text{in }L^2_{\loc}(D).
\]
The weak limit is therefore $(v-k)^-$.
Since $W_0^{1,2}(D)$ is weakly closed, $(v-k)^-\in W_0^{1,2}(D)$.
As $k\in\Z_+$ is arbitrary, the proof is complete.
\end{proof}

Combining the construction of the limiting Wick powers with the preceding analysis of the non-linear part, we are prepared to prove Theorem~\ref{thm:renormalized-solution}.

\begin{proof}[Proof of Theorem~\ref{thm:renormalized-solution}]
By Lemma~\ref{lem:renormalization-cauchy}, the random distributions, $z,\col z^2\col,\col z^3\col$, are well-defined and are $\sigma(\xi)$-measurable.
By Lemma~\ref{lem:renormalized-measurable-compactness}, there exists a $\sigma(\xi)$-measurable cluster point $v$ with the asserted weighted regularity.
By Lemma~\ref{lem:renormalized-identification}, this $v$ satisfies equation \eqref{eq:renormalized-limit} in the distributional sense and $(v-k)^-\in W_0^{1,2}(D)$ for every $k\in\Z_+$.
Consequently, $u:=z+v$ is a $\sigma(\xi)$-measurable renormalized weak large solution of \eqref{eq:renormalized-spde}.
\end{proof}

\begin{remark}
\label{rem:renormalized-solution}
The existence result in Theorem~\ref{thm:renormalized-solution} can be extended to higher odd-order non-linearities, say $\col u^{2q+1}\col$ with $q\in\Z_+$.
The convergence of Wick powers of arbitrary order has already been established in Lemma~\ref{lem:renormalization-cauchy} and Corollary~\ref{cor:renormalization-as-convergence}.
Set $P=2q+2$ and $\xg\ges 2P/(P-2)$.
The main modification lies in the weighted energy estimates in Lemma~\ref{lem:renormalized-measurable-compactness}.
More precisely, for $j=1,\ldots,P-1$ and $0<\xe<\xd<2/(P-2)$, there holds
\[
\lVe\psi^\xg v^j\rVe_{W^{\xe,1}(D)}
\les C\bigg(\int_D\psi^\xg\lve v\rve^P\bigg)^{j/P}
+C\bigg(\int_D\psi^\xg\lve\nabla v\rve^2
\bigg)^{\xd/2}
\bigg(\int_D\psi^\xg\lve v\rve^P
\bigg)^{(j-\xd)/P}.
\]
Indeed, this follows from the definition of fractional Sobolev norms, the elementary inequality
\[
\lve\xa^j-\xb^j\rve
\les C\lve\xa-\xb\rve^\xd
(\lve\xa\rve+\lve\xb\rve)^{j-\xd}.
\]
Since $\frac{\xd}{2}+\frac{j-\xd}{P}<1$, Young's inequality allows us to absorb all mixed
terms involving Wick powers into the weighted energy estimate.
The remaining compactness and limit identification arguments, as well as the verification of the truncated boundary traces, can be adapted accordingly, yielding a renormalized weak large solution $u=z+v$ with
\[
v\in W^{1,2}(D,\psi^\xg)
\cap L^{2q+2}(D,\psi^\xg)
\qquad\text{a.s.}
\]
for every $\xg\ges 2+2/q$.
\end{remark}

\section{Regularity and boundary behaviour}
\label{sec:regularity-renormalized-solution}

In this section, we improve the local regularity of the non-linear component $v$ and investigate its pointwise behaviour near the boundary.
Write $\rho(\bx)=\dist(\bx,\partial D)$. The scaling $rv(\bx+r\,\cdot)$ with $r=\rho(\bx)$ keeps the cubic term in the equation. At this scale every distributional coefficient carries a positive power of $r$ which dominates the loss in its negative Sobolev norm.
To justify this observation, we first establish scale-invariant local energy and H\"older estimates, which ensure the local compactness of the rescaled solutions.
We also derive uniform estimates for the rescaled truncations to ensure that the explosive boundary condition is passed to the limit.
The boundary lower bound is then obtained by comparing the resulting PDE on an unbounded domain with an ODE large solution.

From now on, we restrict $\varepsilon\in(0,\frac14)$.
Let us begin with local energy estimates and weighted $L^\infty$-bounds for $v$.
The weight is chosen in accordance with the classical boundary blow-up rate $O\big(\dist(x,\partial D)^{-1}\big)$, which also determines the natural rescaling near the boundary.

\begin{lemma}\label{lem:l-infinity-bound}
Let $v$ be a renormalized solution of SPDE \eqref{eq:renormalized-limit}.
For $\bx\in D$, denote $r=\frac{\dist(\bx,\partial D)}{4}$.
Then there exists a $\xs(\xi)$-measurable random variable $\xG>0$, depending only on $D$, $a$, the fixed exponent $\xe$ and the enhanced noise, such that for all $\bx\in D$,
\[
\lVe v\rVe_{W^{1,2}(Q_r(\bx))}+\lVe v\rVe_{L^4(Q_r(\bx))}+r\lVe v\rVe_{L^\i(Q_r(\bx))}\les\xG.
\]
\end{lemma}

\begin{proof}
(i) First, we need to show $\lVe v\rVe_{W^{1,2}(Q_{2r}(\bx))}$ and $\lVe v\rVe_{L^4(Q_{2r}(\bx))}$ have upper bounds that are independent of $\bx$.
Let $\xf$ be a smooth function supported in $Q_{3r}(\bx)$ with $0\les\xf\les1$, $\xf=1$ on $Q_{2r}(\bx)$ and $\lve\nabla\xf\rve\les2r^{-1}$.
Since $\xf^4v\in W_0^{1,2}(Q_{3r}(\bx))$, we may test equation \eqref{eq:renormalized-limit} with $\xf^4v$, and it follows
\begin{align}
\notag
\int_D\big(\xf^4\lve\nabla v\rve^2+\xf^4v^4\big)
&=\int_D\big(-4\xf^3v\nabla\xf\cdot\nabla v-az\xf^4v-a\xf^4v^2\\
\label{pf:l-infinity-bound-1}
&\no{=\int_D\big(}
-\col z^3\col\xf^4v-3\col z^2\col\xf^4v^2-3z\xf^4v^3\big).
\end{align}
Apply H\"older's and Young's inequalities to the first integral on the right side,
\begin{align}
\notag
\int_D-4\xf^3v\nabla\xf\cdot\nabla v
&\les4\bigg(\int_D\xf^4\lve\nabla v\rve^2\bigg)^{\frac{1}{2}}\bigg(\int_D\xf^4v^4\bigg)^{\frac{1}{4}}\bigg(\int_{Q_{3r}(\bx)}\lve\nabla\xf\rve^4\bigg)^{\frac{1}{4}}\\
\notag
&\les4\bigg(\int_D\xf^4\lve\nabla v\rve^2\bigg)^{\frac{1}{2}}\bigg(\int_D\xf^4v^4\bigg)^{\frac{1}{4}}\times(2r^{-1}\cdot6r)\\
\label{pf:l-infinity-bound-2}
&\les\frac{1}{10}\int_D\xf^4\lve\nabla v\rve^2+C\bigg(\int_D\xf^4v^4\bigg)^{\frac{1}{2}}.
\end{align}
For other integrals, repeat the process in proof of Lemma~\ref{lem:renormalized-measurable-compactness}. Notice that $\xf^4v^l\in W_0^{1,1}(D)$ for $l=1,2,3$, and that $\lVe\nabla\xf\rVe_{L^4(D)}\les12$. Using H\"older's inequality to control $\int_D\xf^3\lve\nabla\xf\rve\lve v\rve^l$ by $12|D|^{(3-l)/4}(\int_D\xf^4v^4)^{l/4}$, the same argument as in \eqref{pf:renormalized-solution-6} gives
\[
\lVe\xf^4v^l\rVe_{W^{1,1}(D)}\les C\bigg(\int_D\xf^4\lve\nabla v\rve^2\bigg)^{1/2}\bigg(\int_D\xf^4v^4\bigg)^{(l-1)/4}+C\bigg(\int_D\xf^4v^4\bigg)^{l/4},
\]
with $C$ independent of $\bx$. Since $\lVe\xf^4v^l\rVe_{L^1(D)}\les C(\int_D\xf^4v^4)^{l/4}$, by duality, interpolation and Young's inequality we have
\begin{align}
\notag
\int_D-\col z^{4-l}\col\xf^4v^l
&\les\frac{1}{100}\int_D\xf^4\lve\nabla v\rve^2+C\lVe\col z^{4-l}\col\rVe_{W^{-\xe,\i}(D)}^{\frac{2}{2-\xe}}\bigg(\int_D\xf^4v^4\bigg)^{\frac{l-\xe}{4-2\xe}}\\
\label{pf:l-infinity-bound-3}
&\no{=}
+C\lVe\col z^{4-l}\col\rVe_{W^{-\xe,\i}(D)}\bigg(\int_D\xf^4v^4\bigg)^{\frac{l}{4}},\qquad l=1,2,3.
\end{align}
The term involving $az$ is estimated in the same way with $l=1$ and $az$ in place of $\col z^3\col$, while $\int_D-a\xf^4v^2\les C(\int_D\xf^4v^4)^{1/2}$.
Since $(l-\xe)/(4-2\xe)<1$ and $l/4<1$, putting \eqref{pf:l-infinity-bound-1}--\eqref{pf:l-infinity-bound-3} together and applying Young's inequality gives $\lVe v\rVe_{W^{1,2}(Q_{2r}(\bx))}^2+\lVe v\rVe_{L^4(Q_{2r}(\bx))}^4\les\xG$, where the value of $\xG$ only depends on $a$ and the norms $\lVe\col z^{l}\col\rVe_{W^{-\xe,\i}(D)}$, $l=1,2,3$.

(ii) Fix $\bx\in D$, $r<s<t\les2r$, and let $p\ges4$ be an even integer.
Suppose $v\in L^p(Q_t(\bx))$.
We next want to show $\lVe v\rVe_{L^{2p}(Q_s(\bx))}$ is bounded by
$\lVe v\rVe_{L^p(Q_t(\bx))}$.
Take a cut-off function $\xf\in C_c^\i(Q_t(\bx))$ with $0\les\xf\les1$,
$\xf=1$ on $Q_s(\bx)$ and $\lve\nabla\xf\rve\les\frac{2}{t-s}$.
For $M\ges1$, set $v_M:=\lve v\rve\wedge M$.
Since $y\mapsto y(\lve y\rve\wedge M)^q$ is Lipschitz for fixed $M$ and $q\ges1$, by the chain rule we have $\xf^2vv_M^{p-2},\xf vv_M^{p/2-1}\in W_0^{1,2}(Q_t(\bx))$, and
\[
\nabla v\cdot\nabla(vv_M^{p-2})\ges
\frac{4(p-1)}{p^2}\big\lve\nabla(vv_M^{\frac p2-1})\big\rve^2,
\qquad
\nabla v\cdot\nabla(vv_M^{p-2})\ges v_M^{p-2}\lve\nabla v\rve^2.
\]
Use the test function $\xf^2vv_M^{p-2}$ in equation
\eqref{eq:renormalized-limit}, and we obtain
\begin{align}
\notag
&\int_D\big(\xf^2\nabla v\cdot\nabla(vv_M^{p-2})+\xf^2v^4v_M^{p-2}\big)\\
\notag
&\quad=\int_D\big(-2\xf vv_M^{p-2}\nabla v\cdot\nabla\xf
-az\xf^2vv_M^{p-2}-a\xf^2v^2v_M^{p-2}\\
\label{pf:l-infinity-bound-4}
&\no{\quad=\int_D\big(}
-\col z^3\col\xf^2vv_M^{p-2}-3\col z^2\col\xf^2v^2v_M^{p-2}
-3z\xf^2v^3v_M^{p-2}\big).
\end{align}
Then we estimate the integrals on the right-hand side.
It follows from Cauchy's and Young's inequalities that
\begin{align}
\notag
\int_D-2\xf vv_M^{p-2}\nabla v\cdot\nabla\xf
&\les2\bigg(\int_D\xf^2v_M^{p-2}\lve\nabla v\rve^2\bigg)^{\frac12}
\bigg(\int_D\lve\nabla\xf\rve^2v^2v_M^{p-2}\bigg)^{\frac12}\\
\label{pf:l-infinity-bound-5}
&\les\frac14\int_D\xf^2\nabla v\cdot\nabla(vv_M^{p-2})
+C\lVe\nabla\xf\rVe_{L^\i(D)}^2\lVe v\rVe_{L^p(Q_t(\bx))}^p,
\end{align}
where we have used $v^2v_M^{p-2}\les\lve v\rve^p$.

By Sobolev's duality and the interpolation inequality
\eqref{eq:sobolev-interpolation}, we have
\begin{align}
\notag
\int_D-az\xf^2vv_M^{p-2}
&\les C\lVe z\rVe_{W^{-\xe,\i}(D)}
\lVe\xf^2vv_M^{p-2}\rVe_{L^1(D)}^{1-\xe}
\lVe\xf^2vv_M^{p-2}\rVe_{W^{1,1}(D)}^\xe\\
\label{pf:l-infinity-bound-6}
&\les C\lVe z\rVe_{W^{-\xe,\i}(D)}
\lVe v\rVe_{L^p(Q_t(\bx))}^{(p-1)(1-\xe)}
\lVe\xf^2vv_M^{p-2}\rVe_{W^{1,1}(D)}^\xe.
\end{align}
Now look at the $W^{1,1}$-norm. By the chain rule,
\[
\big\lve\nabla(vv_M^{p-2})\big\rve
\les2v_M^{\frac p2-1}\big\lve\nabla(vv_M^{\frac p2-1})\big\rve.
\]
Consequently, by Poincar\'e's and H\"older's inequalities,
\begin{align}
\notag
\lVe\xf^2vv_M^{p-2}\rVe_{W^{1,1}(D)}
&\les C\bigg(\int_D\xf^2\big\lve\nabla(vv_M^{\frac p2-1})\big\rve^2\bigg)^{\frac12}
\bigg(\int_{Q_t(\bx)}v^p\bigg)^{\frac{p-2}{2p}}\\
\label{pf:l-infinity-bound-7}
&\quad+C\lVe\nabla\xf\rVe_{L^\i(D)}
\bigg(\int_{Q_t(\bx)}v^p\bigg)^{\frac{p-1}{p}}.
\end{align}
Plugging \eqref{pf:l-infinity-bound-7} into \eqref{pf:l-infinity-bound-6} yields
\begin{align}
\notag
\int_D-az\xf^2vv_M^{p-2}
&\les\frac{1}{5p}\big\lVe\xf\nabla(vv_M^{\frac p2-1})\big\rVe_{L^2(D)}^2\\
\label{pf:l-infinity-bound-8}
&\quad+C\Big(1+\lVe z\rVe_{W^{-\xe,\i}(D)}^{\frac{2}{1-\xe}}\Big)
\Big(p+\lVe\nabla\xf\rVe_{L^\i(D)}^2\Big)
\Big(1+\lVe v\rVe_{L^p(Q_t(\bx))}^p\Big),
\end{align}
where we have applied Young's inequality and used $p^{\xe/(2-\xe)}\les p$.
Calculate in a similar way, and we can obtain the following
\begin{align}
\notag
\int_D-\col z^3\col\xf^2vv_M^{p-2}
&\les\frac{1}{5p}\big\lVe\xf\nabla(vv_M^{\frac p2-1})\big\rVe_{L^2(D)}^2\\
\label{pf:l-infinity-bound-9}
&\quad+C\Big(1+\lVe\col z^3\col\rVe_{W^{-\xe,\i}(D)}^{\frac{2}{1-\xe}}\Big)
\Big(p+\lVe\nabla\xf\rVe_{L^\i(D)}^2\Big)
\Big(1+\lVe v\rVe_{L^p(Q_t(\bx))}^p\Big),\\
\notag
\int_D-3\col z^2\col\xf^2v^2v_M^{p-2}
&\les\frac{1}{5p}\big\lVe\xf\nabla(vv_M^{\frac p2-1})\big\rVe_{L^2(D)}^2\\
\label{pf:l-infinity-bound-10}
&\quad+C\Big(1+\lVe\col z^2\col\rVe_{W^{-\xe,\i}(D)}^{\frac{2}{1-\xe}}\Big)
\Big(p+\lVe\nabla\xf\rVe_{L^\i(D)}^2\Big)
\lVe v\rVe_{L^p(Q_t(\bx))}^p.
\end{align}
Here, the latter estimate follows in the same way from $v^2v_M^{p-2}\les\lve v\rve^p$ and
$\nabla(v^2v_M^{p-2})=2vv_M^{\frac p2-1}\nabla(vv_M^{\frac p2-1})$.

The estimation of the last integral is different, because its integrand contains a higher power of $v$.
By Sobolev's duality, interpolation and H\"older's inequality, there holds
\begin{equation}
\label{pf:l-infinity-bound-11}
\int_D-3z\xf^2v^3v_M^{p-2}
\les C\lVe z\rVe_{W^{-\xe,\i}(D)}
\big\lVe\xf v^2v_M^{\frac p2-1}\big\rVe_{L^2(D)}^{1-\xe}\\
\lVe v\rVe_{L^p(Q_t(\bx))}^{\frac{p(1-\xe)}2}
\lVe\xf^2v^3v_M^{p-2}\rVe_{W^{1,1}(D)}^\xe.
\end{equation}
By the chain rule, we observe that
\[
\big\lve\nabla(v^3v_M^{p-2})\big\rve
\les3v^2v_M^{\frac p2-1}\big\lve\nabla(vv_M^{\frac p2-1})\big\rve.
\]
Therefore, by Poincar\'e's and H\"older's inequalities,
\begin{align}
\notag
\lVe\xf^2v^3v_M^{p-2}\rVe_{W^{1,1}(D)}
&\les C\big\lVe\xf\nabla(vv_M^{\frac p2-1})\big\rVe_{L^2(D)}
\big\lVe\xf v^2v_M^{\frac p2-1}\big\rVe_{L^2(D)}\\
\label{pf:l-infinity-bound-12}
&\quad+C\lVe\nabla\xf\rVe_{L^\i(D)}
\big\lVe\xf v^2v_M^{\frac p2-1}\big\rVe_{L^2(D)}
\lVe v\rVe_{L^p(Q_t(\bx))}^{p/2}.
\end{align}
Combining \eqref{pf:l-infinity-bound-11} and \eqref{pf:l-infinity-bound-12}, and applying Young's inequality twice with $p^{\xe/(1-\xe)}\les p$, gives
\begin{align}
\notag
\int_D-3z\xf^2v^3v_M^{p-2}
&\les\frac{1}{5p}\big\lVe\xf\nabla(vv_M^{\frac p2-1})\big\rVe_{L^2(D)}^2
+\frac12\int_D\xf^2v^4v_M^{p-2}\\
\label{pf:l-infinity-bound-13}
&\quad+C\Big(1+\lVe z\rVe_{W^{-\xe,\i}(D)}^{\frac{2}{1-\xe}}\Big)
\Big(p+\lVe\nabla\xf\rVe_{L^\i(D)}^2\Big)\lVe v\rVe_{L^p(Q_t(\bx))}^p.
\end{align}
Notice that $4(p-1)/p^2\ges2/p$, and
$\int_D-a\xf^2v^2v_M^{p-2}\les\lve a\rve\lVe v\rVe_{L^p(Q_t(\bx))}^p$.
From \eqref{pf:l-infinity-bound-4}, \eqref{pf:l-infinity-bound-5},
\eqref{pf:l-infinity-bound-8}--\eqref{pf:l-infinity-bound-10} and
\eqref{pf:l-infinity-bound-13}, we obtain
\[
\int_D\xf^2\big\lve\nabla(vv_M^{\frac p2-1})\big\rve^2
\les C\bigg(1+\sum_{l=1}^3\lVe\col z^l\col\rVe_{W^{-\xe,\i}(D)}^{\frac{2}{1-\xe}}\bigg)\\
\Big(p^2+p\lVe\nabla\xf\rVe_{L^\i(D)}^2\Big)
\Big(1+\lVe v\rVe_{L^p(Q_t(\bx))}^p\Big).
\]
The Sobolev embedding $W^{1,2}\hookrightarrow L^4$ and $v^2v_M^{p-2}\les\lve v\rve^p$ imply
\[
\begin{aligned}
\bigg(\int_{Q_s(\bx)}v^4v_M^{2p-4}\bigg)^{1/2}&\les C\big\lVe\xf vv_M^{\frac p2-1}\big\rVe_{W^{1,2}(D)}^2\\
&\les\xG\Big(p^2+p\lVe\nabla\xf\rVe_{L^\i(D)}^2\Big)\max\Big\{1,\lVe v\rVe_{L^p(Q_t(\bx))}^p\Big\},
\end{aligned}
\]
where the constants in the above estimates are independent of $M,p,\bx$. Letting $M\to\i$, the monotone convergence theorem gives
\begin{equation}
\label{pf:l-infinity-bound-14}
\lVe v\rVe_{L^{2p}(Q_s(\bx))}^p
\les\xG\Big(p^2+p\lVe\nabla\xf\rVe_{L^\i(D)}^2\Big)
\max\Big\{1,\lVe v\rVe_{L^p(Q_t(\bx))}^p\Big\}.
\end{equation}

(iii) The remaining part is to pass the limit $p\to\i$.
Now take $p_j=2^{j+2}$ and $t_j=(1+2^{-j})r$.
Choose $\xf_j\in C_c^{\i}(Q_{t_j}(\bx))$ with $0\les\xf_j\les1$, $\xf_j=1$ on $Q_{t_{j+1}}(\bx)$, and $\lve\nabla\xf_j\rve\les2^{j+2}r^{-1}$.
Starting from $v\in L^4(Q_{2r}(\bx))$ in step (i), we apply \eqref{pf:l-infinity-bound-14} successively. Since $r<1$, after enlarging $\xG\ges1$ by a deterministic factor if necessary, it follows from the estimate \eqref{pf:l-infinity-bound-14} that
\begin{equation}
\label{pf:l-infinity-bound-15}
\lVe v\rVe_{L^{p_{j+1}}(Q_{t_{j+1}}(\bx))}
\les\xG^{2^{-(j+2)}}\big(2^{4j+8}r^{-2}\big)^{2^{-(j+2)}}\max\Big\{1,\lVe v\rVe_{L^{p_j}(Q_{t_j}(\bx))}\Big\}
\end{equation}
Set $\xL_j:=\big(2^{4j+8}r^{-2}\xG\big)^{2^{-(j+2)}}\ges1$, and we observe the series $\sum_j\log\xL_j$ converges by
\[
\sum_{j=0}^{\i}\log\xL_j
=\sum_{j=0}^{\i}\bigg(\frac{(j+2)\log2}{2^j}-\frac{\log r}{2^{j+1}}+\frac{\log\xG}{2^{j+2}}\bigg).
\]
In particular, $\prod_{j=0}^{\i}\xL_j=2^6r^{-1}\xG^{1/2}$. Hence, iterates over \eqref{pf:l-infinity-bound-15} imply, by taking $p_j\to\i$,
\[
\lVe v\rVe_{L^{\i}(Q_r(\bx))}\les r^{-1}\xG\cdot\max\Big\{1,\lVe v\rVe_{L^4(Q_{2r}(\bx))}\Big\},
\]
after enlarging $\xG$. Together with step (i), this completes the proof, since $\xG$ can be chosen as a measurable function of $\lVe\col z^l\col\rVe_{W^{-\xe,\i}(D)}$, $l=1,2,3$.
\end{proof}

These estimates enable us to rescale $v$ near the boundary without losing local boundedness.
To obtain compactness of the rescaled solutions, we step further to a weighted H\"older estimate by lifting the regularity in the rescaled equation.

\begin{lemma}
\label{lem:holder-bound}
Let $v$ be a renormalized solution of SPDE \eqref{eq:renormalized-limit}.
For $\bx\in D$, denote $r=\frac{\dist(\bx,\partial D)}{4}$.
Then there exists a $\xs(\xi)$-measurable random variable $\xG>0$, depending only on $D$, $a$, $\xe$ and the enhanced noise, such that for all $\bx\in D$,
\[
r^{3/2}\lVe v\rVe_{C^{1/2}(Q_r(\bx))}\les\xG.
\]
\end{lemma}

\begin{proof}
Set $V(\by):=rv(\bx+r\by)$, and then it solves the following equation.
\begin{equation}
\label{eq:renormalized-limit-rescaled}
    -\xD V+ar^3Z+ar^2V+r^3\col Z^3\col+3r^2\col Z^2\col V+3rZV^2+V^3=0,
\end{equation}
where $Z(\by):=z(\bx+r\by)$ and, similarly,
$\col Z^l\col(\by):=(\col z^l\col)(\bx+r\by)$
for $l=2,3$, with the change of variable understood in
the distributional sense.

Notice that $\dist(\bx+r\by,\partial D)\ges r$ for all $\by\in Q_3(\zero)$.
By Lemma~\ref{lem:l-infinity-bound} and a finite covering of $Q_{3r}(\bx)$ by boxes of radius $r/4$ located in $Q_{3r}(\bx)$, we know there is an upper bound $\xG>0$, independent of $\bx$, satisfying
\[
    \lVe v\rVe_{W^{1,2}(Q_{3r}(\bx))}
    +\lVe v\rVe_{L^4(Q_{3r}(\bx))}
    +r\lVe v\rVe_{L^\i(Q_{3r}(\bx))}
    \les\xG.
\]
Since the dimension is four, a change of variable gives
\[
    \lVe\nabla V\rVe_{L^2(Q_3(\zero))}
    =\lVe\nabla v\rVe_{L^2(Q_{3r}(\bx))},
\]
and it follows from H\"older's inequality that
\[
    \lVe V\rVe_{L^2(Q_3(\zero))}
    =r^{-1}\lVe v\rVe_{L^2(Q_{3r}(\bx))}
    \les C\lVe v\rVe_{L^4(Q_{3r}(\bx))}.
\]
Together with the identity $\lVe V\rVe_{L^\i(Q_3(\zero))}
=r\lVe v\rVe_{L^\i(Q_{3r}(\bx))}$, these estimates imply
\[
    \lVe V\rVe_{W^{1,2}(Q_3(\zero))}
    +\lVe V\rVe_{L^\i(Q_3(\zero))}
    \les\xG.
\]

We next estimate the terms involving Wick powers in equation \eqref{eq:renormalized-limit-rescaled}.
For any $\xf\in C_c^\i(Q_j(\zero))$ with $j=2,3$, denote by $\xftd$ its zero extension to $\R^4$.
Then, for $l=1,2,3$, we have
\[
    \lan\col Z^l\col,\xf\ran
    =r^{-4}\lan\col z^l\col,
        \xftd((\cdot-\bx)/r)\ran.
\]
By a change of variable in the fractional Sobolev norm,
and since $0<r<1$, it follows that
\[
    \lVe\xftd((\cdot-\bx)/r)
        \rVe_{W^{\xe/2,1}(D)}
    \les r^{4-\xe/2}
        \lVe\xftd\rVe_{W^{\xe/2,1}(\R^4)}
    \les Cr^{4-\xe/2}
        \lVe\xf\rVe_{W^{\xe/2,1}(Q_j(\zero))},
\]
where the last inequality follows from the boundedness of the zero-extension operator in $W^{\xe/2,1}$.
Thus, by the duality of Sobolev spaces, there holds
\[
    \lVe\col Z^l\col
        \rVe_{W^{-\xe/2,\i}(Q_j(\zero))}
    \les Cr^{-\xe/2}
        \lVe\col z^l\col\rVe_{W^{-\xe/2,\i}(D)},
    \qquad l=1,2,3.
\]

For $p\in(1,\i)$, it follows from the multiplier estimate in negative-order Sobolev spaces \eqref{eq:sobolev-negative-multiplication} that
\begin{align}
    \notag
    \lVe\col Z^{3-l}\col V^l
        \rVe_{W^{-\xe,p}(Q_j(\zero))}
    &\les C
        \lVe\col Z^{3-l}\col
        \rVe_{W^{-\xe/2,\i}(Q_j(\zero))}
        \lVe V^l\rVe_{W^{\xe,p}(Q_j(\zero))}\\
    \label{pf:holder-bound-1}
    &\les Cr^{-\xe/2}
        \lVe\col z^{3-l}\col
        \rVe_{W^{-\xe/2,\i}(D)}
        \lVe V^l\rVe_{W^{\xe,p}(Q_j(\zero))}
\end{align}
for $l=0,1,2$ and $j=2,3$.
Moreover, by the continuous embedding $W^{1,p}\hookrightarrow W^{\xe,p}$ and the product rule, we observe that, for $l=1,2$,
\begin{equation}
\label{pf:holder-bound-2}
    \lVe V^l\rVe_{W^{\xe,p}(Q_j(\zero))}
    \les C\lVe V^l\rVe_{W^{1,p}(Q_j(\zero))}
    \les C
        \lVe V\rVe_{L^\i(Q_j(\zero))}^{l-1}
        \lVe V\rVe_{W^{1,p}(Q_j(\zero))}.
\end{equation}
Taking $p=2$ and $j=3$ in the above estimates, and recalling the bounds of $V$ in $W^{1,2}(Q_3(\zero))$ and $L^\i(Q_3(\zero))$,
we obtain
\[
    \lVe\col Z^{3-l}\col V^l
        \rVe_{W^{-\xe,2}(Q_3(\zero))}
    \les \xG r^{-\xe/2},
    \qquad l=0,1,2.
\]
Notice that the powers of $r$ in front of these terms in equation \eqref{eq:renormalized-limit-rescaled} are sufficient to compensate for the factor $r^{-\xe/2}$.
It then follows from \eqref{eq:renormalized-limit-rescaled} that
\[
    \lVe\xD V\rVe_{W^{-\xe,2}(Q_3(\zero))}
    \les\xG.
\]
According to the interior regularity theory of elliptic PDEs, by localizing $V$ with a smooth cut-off function supported in $Q_3(\zero)$ and equal to $1$ on a neighbourhood of $\overline{Q_2(\zero)}$, we have
\[
    \lVe V\rVe_{W^{2-\xe,2}(Q_2(\zero))}
    \les C\left(
        \lVe\xD V\rVe_{W^{-\xe,2}(Q_3(\zero))}
        +\lVe V\rVe_{W^{1,2}(Q_3(\zero))}
    \right)
    \les\xG.
\]

Apply the Sobolev embedding $W^{2-\xe,2}\hookrightarrow W^{1,\frac{4}{1+\xe}}$, and there holds
\[
    \lVe V\rVe_{W^{1,\frac{4}{1+\xe}}(Q_2(\zero))}
    \les C\lVe V\rVe_{W^{2-\xe,2}(Q_2(\zero))}
    \les\xG.
\]
Now we take $p=\frac{4}{1+\xe}$ and $j=2$ in the estimates \eqref{pf:holder-bound-1}--\eqref{pf:holder-bound-2}, and obtain
\[
    \lVe\col Z^{3-l}\col V^l
        \rVe_{W^{-\xe,\frac{4}{1+\xe}}(Q_2(\zero))}
    \les\xG r^{-\xe/2},
    \qquad l=0,1,2.
\]
So, equation \eqref{eq:renormalized-limit-rescaled} gives
\[
    \lVe\xD V
        \rVe_{W^{-\xe,\frac{4}{1+\xe}}(Q_2(\zero))}
    \les\xG.
\]
Another application of the interior regularity theory yields
\[
    \lVe V\rVe_{W^{2-\xe,\frac{4}{1+\xe}}(Q_1(\zero))}
    \les C\left(
        \lVe\xD V
            \rVe_{W^{-\xe,\frac{4}{1+\xe}}(Q_2(\zero))}
        +\lVe V
            \rVe_{W^{1,\frac{4}{1+\xe}}(Q_2(\zero))}
    \right)
    \les\xG.
\]

Since $\xe\in(0,1/4)$, we note that
\[
    2-\xe-\frac{4}{4/(1+\xe)}
    =1-2\xe>\frac12.
\]
Thus, the Sobolev embedding
$W^{2-\xe,\frac{4}{1+\xe}}\hookrightarrow C^{1/2}$
gives the upper bound of $1/2$-H\"older norm of $V$
on $Q_1(\zero)$, namely,
\[
    \lVe V\rVe_{C^{1/2}(Q_1(\zero))}\les\xG.
\]
Finally, by a change of variable, we have
\[
    r^{3/2}\lVe v\rVe_{C^{1/2}(Q_r(\bx))}
    =r^{1/2}\lVe V\rVe_{L^\i(Q_1(\zero))}
        +\sup_{\substack{\by,\bz\in Q_1(\zero)\\
                         \by\ne\bz}}
        \frac{\lve V(\by)-V(\bz)\rve}
             {\lve\by-\bz\rve^{1/2}}
    \les\lVe V\rVe_{C^{1/2}(Q_1(\zero))}
    \les\xG,
\]
which recovers the asserted result.
\end{proof}

The above H\"older estimate provides local compactness of the rescaled solutions in the interior of the limiting domain.
However, local convergence alone does not ensure that the limit fulfils the explosive boundary condition.
To this end, we prove uniform estimates for the rescaled truncations, including on patches meeting the boundary.

\begin{lemma}
\label{lem:truncated-bound}
Suppose $v$ solves the renormalized SPDE \eqref{eq:renormalized-limit}.
For $\bx\in D$, set
\[
    r:=\dist(\bx,\partial D),\qquad
    D_{\bx,r}:=(D-\bx)/r,\qquad
    V(\by):=rv(\bx+r\by).
\]
For $k\in\Z_+$, let $H_{\bx}$ be the zero extension of $(k-V)^+$ from $D_{\bx,r}$ to $\R^4$.
Then there exists a $\xs(\xi)$-measurable random variable $\xG>0$, depending only on $D$, $a$, $k$, the fixed exponent and the enhanced noise, such that for all $\bx\in D$ and $\by_0\in\R^4$,
\[
    \lVe H_{\bx}\rVe_{W^{1,2}(Q_1(\by_0))}
    +\lVe H_{\bx}\rVe_{L^4(Q_1(\by_0))}
    \les\xG.
\]
\end{lemma}

\begin{proof}
Define $\col Z^l\col(\by):=(\col z^l\col)(\bx+r\by)$ for $l=1,2,3$.
Then the equation of $V$ is given by
\begin{align*}
    -\xD V
    &+r^3\col Z^3\col
    +3r^2k\col Z^2\col
    +(ar^3+3rk^2)Z+ar^2k+k^3\\
    &+(ar^2+3r^2\col Z^2\col+6rkZ+3k^2)(V-k)\\
    &+(3rZ+3k)(V-k)^2+(V-k)^3=0
    \qquad\text{in }D_{\bx,r}.
\end{align*}
Fix $\by_0\in\R^4$, and let $\xf\in C_c^\i(Q_2(\by_0))$ be a bump function with $0\les\xf\les1$, $\xf=1$ on $Q_1(\by_0)$, and $\lve\nabla\xf\rve\les C$, where $C$ is independent of $\by_0$.

(i) Firstly, we justify the use of $\xf^4(k-V)^+$ as a test function.
By the truncated boundary condition of $v$, we know that
\[
    (k-V)^+\in W_0^{1,2}(D_{\bx,r}).
\]
In fact, take an integer $m\ges k/r$, and observe that
\[
    (k/r-v)^+
    =\left((m-v)^+-(m-k/r)\right)^+
    \in W_0^{1,2}(D).
\]
Hence, its rescaling belongs to $W_0^{1,2}(D_{\bx,r})$.
In particular, the zero extension $H_{\bx}$ belongs to
$W^{1,2}(\R^4)\cap L^4(\R^4)$.
Take a sequence $(\rho_j)_{j\in\Z_+}$ in $C_c^\i(D_{\bx,r})$
converging to $H_{\bx}$ in $W^{1,2}(D_{\bx,r})$,
and set
\[
    H_{\bx,j}:=H_{\bx}\wedge\rho_j^+.
\]
By the continuity of the positive part in $W^{1,2}$,
we have $H_{\bx,j}\longrightarrow H_{\bx}$ in
$W_0^{1,2}(D_{\bx,r})$, and hence in $L^4(D_{\bx,r})$.
Notice that $0\les H_{\bx,j}\les H_{\bx}$ and that
$H_{\bx,j}$ has compact support in $D_{\bx,r}$.
By the same density argument as in the proof of
Lemma~\ref{lem:l-infinity-bound}, we may first use
$\xf^4H_{\bx,j}$ as a test function in the equation for $V$.

On $\{H_{\bx}>0\}$, we have $V-k=-H_{\bx}$ and
$\nabla V=-\nabla H_{\bx}$, while on $\{H_{\bx}=0\}$,
both $H_{\bx,j}$ and its weak gradient vanish almost everywhere.
Consequently, the gradient term satisfies
\begin{align*}
    -\int_{D_{\bx,r}}\nabla V\cdot\nabla(\xf^4H_{\bx,j})\d\by
    &=\int_{D_{\bx,r}}\nabla H_{\bx}\cdot\nabla(\xf^4H_{\bx,j})\d\by\\
    &\longrightarrow\int_{D_{\bx,r}}
        \nabla H_{\bx}\cdot\nabla(\xf^4H_{\bx})\d\by.
\end{align*}
Meanwhile, for $l=1,2,3$, the Sobolev embedding,
the product rule and H\"older's inequality give
\[
    \xf^4H_{\bx}^{l-1}H_{\bx,j}
    \longrightarrow\xf^4H_{\bx}^l
    \quad\text{in }W^{1,1}(\R^4),
\]
where the functions are extended by zero outside $D_{\bx,r}$.
Indeed, multiplication by $\xf^4H_{\bx}^{l-1}$
is continuous from $W^{1,2}(\R^4)$ to $W^{1,1}(\R^4)$
for $l=1,2,3$ by the Sobolev embedding into $L^4(\R^4)$
and the bounded support of $\xf$.
In particular, since the approximating products have compact
support in $D_{\bx,r}$, we have
$\xf^4H_{\bx}^l\in W_0^{1,1}(D_{\bx,r})$.
Thus, the convergence also holds in $W_0^{\xe,1}(D_{\bx,r})$,
and by the duality of Sobolev spaces, the terms involving Wick
powers converge to the corresponding pairings with $\xf^4H_{\bx}^l$.
All the remaining terms converge by H\"older's inequality and
the convergence of $H_{\bx,j}$ in $L^4(D_{\bx,r})$.
This justifies passing to the limit as $j\to\i$
in the weak formulation.

(ii) Next, we derive the desired energy estimate.
Notice that on $\{H_{\bx}>0\}$, we have $V-k=-H_{\bx}$
and $\nabla V=-\nabla H_{\bx}$.
According to Step (i), testing the equation for $V$
with $-\xf^4H_{\bx}$ gives
\begin{align*}
    \int_{\R^4}
        \left(\xf^4\lve\nabla H_{\bx}\rve^2+\xf^4H_{\bx}^4\right)\d\by
    &=-4\int_{\R^4}
        \xf^3H_{\bx}\nabla H_{\bx}\cdot\nabla\xf\d\by\\
    &\quad+\int_{\R^4}\xf^4
        \left((ar^2k+k^3)H_{\bx}-(ar^2+3k^2)H_{\bx}^2
        +3kH_{\bx}^3\right)\d\by\\
    &\quad+\lan r^3\col Z^3\col
        +3r^2k\col Z^2\col
        +(ar^3+3rk^2)Z,\xf^4H_{\bx}\ran\\
    &\quad-\lan 3r^2\col Z^2\col+6rkZ,\xf^4H_{\bx}^2\ran\\
    &\quad+3r\lan Z,\xf^4H_{\bx}^3\ran,
\end{align*}
where the pairings on the right-hand side
are understood on $D_{\bx,r}$.

For the first integral on the right-hand side,
H\"older's inequality yields
\begin{align*}
    \bigg\lve4\int_{\R^4}
        \xf^3H_{\bx}\nabla H_{\bx}\cdot\nabla\xf\d\by\bigg\rve
    &\les4
        \left(\int_{\R^4}\xf^4
            \lve\nabla H_{\bx}\rve^2\d\by\right)^{1/2}
        \left(\int_{\R^4}\xf^4H_{\bx}^4\d\by\right)^{1/4}
        \lVe\nabla\xf\rVe_{L^4(\R^4)}\\
    &\les C
        \left(\int_{\R^4}\xf^4
            \lve\nabla H_{\bx}\rve^2\d\by\right)^{1/2}
        \left(\int_{\R^4}\xf^4H_{\bx}^4\d\by\right)^{1/4}.
\end{align*}
Since $r=\dist(\bx,\partial D)$ is bounded,
it is also easy to see that
\[
    \bigg\lve\int_{\R^4}\xf^4
        \left((ar^2k+k^3)H_{\bx}-(ar^2+3k^2)H_{\bx}^2
        +3kH_{\bx}^3\right)\d\by\bigg\rve
    \les C\sum_{l=1}^3
        \left(\int_{\R^4}\xf^4H_{\bx}^4\d\by\right)^{l/4}.
\]

We now estimate the remaining terms involving Wick powers.
As in the proof of Lemma~\ref{lem:holder-bound}, a change of variable
in the dual representation of negative-order Sobolev norms
gives
\[
    \lve\lan\col Z^j\col,h\ran\rve
    \les Cr^{-\xe}
        \lVe\col z^j\col\rVe_{W^{-\xe,\i}(D)}
        \lVe h\rVe_{W^{\xe,1}(\R^4)},
    \qquad j=1,2,3,
\]
for $h\in W_0^{1,1}(D_{\bx,r})$,
identified with its zero extension to $\R^4$,
where $\col Z\col:=Z$ and $\col z\col:=z$.
Notice that the factors $r$, $r^2$, and $r^3$
in front of the Wick powers compensate for
the factor $r^{-\xe}$.
To estimate the Sobolev norms of $\xf^4H_{\bx}^l$,
$l=1,2,3$, it follows from H\"older's inequality that
\[
    \lVe\xf^4H_{\bx}^l\rVe_{L^1(\R^4)}
    \les C\left(\int_{\R^4}\xf^4H_{\bx}^4\d\by\right)^{l/4}.
\]
Meanwhile, by the product rule,
\begin{align*}
    \int_{\R^4}\lve\nabla(\xf^4H_{\bx}^l)\rve\d\by
    &\les l\int_{\R^4}
        \xf^4H_{\bx}^{l-1}\lve\nabla H_{\bx}\rve\d\by
        +4\int_{\R^4}
        \xf^3H_{\bx}^l\lve\nabla\xf\rve\d\by\\
    &\les C
        \left(\int_{\R^4}
            \xf^4\lve\nabla H_{\bx}\rve^2\d\by\right)^{1/2}
        \left(\int_{\R^4}
            \xf^4H_{\bx}^4\d\by\right)^{(l-1)/4}
        +C
        \left(\int_{\R^4}\xf^4H_{\bx}^4\d\by\right)^{l/4}.
\end{align*}
Here, we have used $0\les\xf\les1$, $l\les3$,
and the boundedness of the support of $\xf$.
Combining the above estimates of the $L^1$-norm and
the gradient, the interpolation inequality \eqref{eq:sobolev-interpolation} implies
\begin{align*}
    \lVe\xf^4H_{\bx}^l\rVe_{W^{\xe,1}(\R^4)}
    &\les C
        \lVe\xf^4H_{\bx}^l\rVe_{L^1(\R^4)}^{1-\xe}
        \lVe\xf^4H_{\bx}^l\rVe_{W^{1,1}(\R^4)}^\xe\\
    &\les C
        \left(\int_{\R^4}
            \xf^4\lve\nabla H_{\bx}\rve^2\d\by\right)^{\xe/2}
        \left(\int_{\R^4}\xf^4H_{\bx}^4\d\by\right)^{(l-\xe)/4}\\
    &\quad+C
        \left(\int_{\R^4}\xf^4H_{\bx}^4\d\by\right)^{l/4},
    \qquad l=1,2,3.
\end{align*}
Putting together the above estimates, we obtain
\begin{align*}
    \int_{\R^4}
        \left(\xf^4\lve\nabla H_{\bx}\rve^2
        +\xf^4H_{\bx}^4\right)\d\by
    &\les C
        \left(\int_{\R^4}\xf^4
            \lve\nabla H_{\bx}\rve^2\d\by\right)^{1/2}
        \left(\int_{\R^4}\xf^4H_{\bx}^4\d\by\right)^{1/4}\\
    &\quad+C\sum_{l=1}^3
        \left(\int_{\R^4}\xf^4H_{\bx}^4\d\by\right)^{l/4}\\
    &\quad+C
        \left(\int_{\R^4}\xf^4
            \lve\nabla H_{\bx}\rve^2\d\by\right)^{\xe/2}
        \sum_{l=1}^3
        \left(\int_{\R^4}\xf^4H_{\bx}^4\d\by\right)^{(l-\xe)/4},
\end{align*}
where the constant $C$ only depends on $(a,k)$
and the norms
$\lVe\col z^j\col\rVe_{W^{-\xe,\i}(D)}$,
$j=1,2,3$, but is independent of $\bx$ and $\by_0$.
Since $\xe\in(0,1/4)$, we have
\[
    \frac12+\frac14<1,\qquad
    \frac l4<1,\qquad
    \frac{\xe}{2}+\frac{l-\xe}{4}<1,
    \qquad l=1,2,3.
\]
By Young's inequality, there exists a
$\xs(\xi)$-measurable random variable $\xG>0$
such that
\[
    \int_{\R^4}
        \left(\xf^4\lve\nabla H_{\bx}\rve^2
        +\xf^4H_{\bx}^4\right)\d\by
    \les\xG.
\]
Finally, recalling that $\xf=1$ on $Q_1(\by_0)$,
and enlarging $\xG$ if necessary, we have
\[
    \lVe H_{\bx}\rVe_{W^{1,2}(Q_1(\by_0))}
    +\lVe H_{\bx}\rVe_{L^4(Q_1(\by_0))}
    \les\xG.
\]
This completes the proof.
\end{proof}

As the rescaling near the boundary gives rise to unbounded limiting domains, we need a comparison principle on such domains.
The next lemma is a standard Phragm\'en--Lindel\"of type maximum principle, formulated in terms of Sobolev traces.
See Gilbarg--Trudinger \cite[Theorem 8.1]{Gilbarg-Trudinger-2001} for a version on bounded domains.

\begin{lemma}\label{lem:comparison-unbounded-domain}
Let $\OO=(-1,\i)\times I_2\times I_3\times I_4$, where each $I_i$ is either $\R$ or $(-c_i,\i)$ for some $c_i\ges1$.
Suppose that $w$ is non-negative, bounded and sub-harmonic in $\OO$.
If its zero extension belongs to $W_{\loc}^{1,2}(\R^4)$, then $w=0$ on $\OO$.
\end{lemma}

\begin{proof}
Let $0\les w\les M$.
Write the first coordinate as $y_1$ and the other three as $\by'=(y_2,y_3,y_4)$.
For $T>1$ and $\xd>0$, the function
\[
 H_{T,\xd}(\by)
 =\frac{M(y_1+1)}{T}+\xd\big(3(T^2-y_1^2)+y_2^2+y_3^2+y_4^2\big)
\]
is non-negative and harmonic on the band $\{-1<y_1<T\}$.
It is at least $M$ when $y_1=T$, and it is at least $M$ if $\lve\by'\rve_{\i}=L$ and $\xd L^2\ges M$.
The zero extension of $w$ ensures that its trace vanishes on the faces of the truncated box lying in $\partial\OO$. Hence $(w-H_{T,\xd})^+$ has zero trace on the entire boundary of the box, and the weak maximum principle gives
\[
w\les H_{T,\xd}\quad\text{on }\OO\cap\{-1<y_1<T,\ \lve\by'\rve_{\i}<L\}.
\]
For fixed $T$ and $\xd$, let $L\to\i$. Then let $\xd\downarrow0$ and finally $T\uparrow\i$.
This gives $w=0$ as required.
\end{proof}

The limiting equation $-\xD V+V^3=0$ is the four-dimensional Loewner--Nirenberg equation up to a constant normalization. For the deterministic problem, Han and Shen \cite{Han-Shen-2020} described approximation by tangent-cone solutions at singular boundary points. Han-Jiang-Shen \cite{Han-Jiang-Shen-2024} obtained expansions in finite cones in terms of the solution in the corresponding infinite cone. Thus a corner can retain angular dependence after rescaling. In our cube, every rescaled domain has a nearest face. Comparison with the one-dimensional large solution at that face gives the uniform lower bound needed in the difference equation.

\begin{proposition}\label{prop:boundary-liminf}
Any renormalized solution $v$ of SPDE \eqref{eq:renormalized-limit} satisfies
\[
\liminf_{\dist(\bx,\partial D)\downarrow0}\dist(\bx,\partial D)v(\bx)\ges\sqrt2.
\]
\end{proposition}

\begin{proof}
Let $\bx_n\in D$ and
$r_n=\dist(\bx_n,\partial D)\downarrow0$.
Define
\[
    D_n:=\frac{D-\bx_n}{r_n},\qquad
    V_n(\by):=r_nv(\bx_n+r_n\by).
\]
Write $\bx_n=(x_{n,1},\ldots,x_{n,4})$.
After passing to a subsequence and making some permutation
and reflection, we may assume that $x_{n,i}\les\pi/2$
for every $i$, and that
\[
    \frac{x_{n,i}}{r_n}\longrightarrow c_i\in[1,\i],
    \qquad c_1=1.
\]
Thus the limiting domain is
\[
    \OO=\{\by\in\R^4:-c_i<y_i<\i,\ i=1,\ldots,4\}.
\]
The origin belongs to $\OO$ and has distance one from
its boundary $\partial \OO$.
Notice that every compact subset of $\OO$ is contained
in $D_n$ for all sufficiently large $n$.
The equation for $V_n$ has the coefficients in \eqref{eq:renormalized-limit-rescaled},
with $r=r_n$.
Then by Lemma~\ref{lem:l-infinity-bound} and Lemma~\ref{lem:holder-bound}, after change of variable
and a finite covering argument, for every $\OO'\Subset \OO$,
there holds
\[
    \sup_{n\ges N}
    \left(
        \lVe V_n\rVe_{W^{1,2}(\OO')}
        +\lVe V_n\rVe_{C^{1/2}(\OO')}
    \right)<\i,
\]
where $N$ is sufficiently large such that $\OO'\subset D_n$
for all $n\ges N$.
By the Arzel\`a--Ascoli theorem and a diagonal argument,
passing to a subsequence if necessary, we obtain
\[
    V_n\longrightarrow V
    \quad\text{locally uniformly in }\OO.
\]

We next identify the equation satisfied by $V$.
Denote
\[
    Z_n(\by):=z(\bx_n+r_n\by),\qquad
    \col Z_n^l\col(\by):=(\col z^l\col)(\bx_n+r_n\by),
    \quad l=2,3.
\]
For any $\xf\in C_c^\i(\OO)$, the preceding local Sobolev
and uniform bounds of $V_n$ imply that
\[
    \sup_{n\ges N}
    \lVe V_n^l\xf\rVe_{W^{1,1}(\R^4)}<\i,
    \qquad l=0,1,2,
\]
where $V_n^l\xf$ is identified with its zero extension
to $\R^4$.
As in the proof of Lemma~\ref{lem:holder-bound}, by a change of variable
in the dual representation of negative-order Sobolev
norms, there holds
\begin{align*}
    r_n^{3-l}
    \lve\lan\col Z_n^{3-l}\col,V_n^l\xf\ran\rve
    &\les Cr_n^{3-l-\xe}
        \lVe\col z^{3-l}\col\rVe_{W^{-\xe,\i}(D)}
        \lVe V_n^l\xf\rVe_{W^{\xe,1}(\R^4)}\\
    &\longrightarrow0,
    \qquad l=0,1,2.
\end{align*}
Here, $\col Z_n\col:=Z_n$ and $\col z\col:=z$.
In the same manner, we have
\[
    ar_n^3\lan Z_n,\xf\ran\longrightarrow0.
\]
Meanwhile, the local uniform convergence of $V_n$
gives
\[
    \int_{D_n}ar_n^2V_n\xf\d\by\longrightarrow0,\qquad
    \int_{D_n}V_n^3\xf\d\by
    \longrightarrow\int_\OO V^3\xf\d\by.
\]
Consequently, testing the equation of $V_n$ with $\xf$
and letting $n\to\i$ yields
\[
    -\int_\OO V\xD\xf\d\by+\int_\OO V^3\xf\d\by=0.
\]
To sum up, we have
\[
    V_n\longrightarrow V
    \quad\text{locally uniformly in }\OO,\qquad
    -\xD V+V^3=0
    \quad\text{in }\OO.
\]
The limit $V$ is a classical solution by interior
elliptic regularity.
In particular, $V_n(\zero)\to V(\zero)$.

We next pass the boundary truncation condition to the limit. Local uniform convergence gives values of $V$ only on compact subsets of $\OO$. The faces of $D_n$ move with $n$, so this convergence gives no trace information at a limiting face. Lemma~\ref{lem:truncated-bound} controls the zero extensions on boxes meeting that face.
For every $k\in\Z_+$,
\[
    (k-V_n)^+
    =r_n(k/r_n-v)^+(\bx_n+r_n\cdot)
    \in W_0^{1,2}(D_n).
\]
Denote by $H_{n,k}$ the zero extension of $(k-V_n)^+$
from $D_n$ to $\R^4$.
According to Lemma~\ref{lem:truncated-bound}, there exists $\xG>0$,
depending on $(a,k)$ but independent of $n$ and
the patch location, such that
\[
    \sup_{\by_0\in\R^4}
    \left(
        \lVe H_{n,k}\rVe_{W^{1,2}(Q_1(\by_0))}
        +\lVe H_{n,k}\rVe_{L^4(Q_1(\by_0))}
    \right)
    \les\xG.
\]
In particular, by a finite covering argument,
$(H_{n,k})_{n\in\Z_+}$ is bounded in
$W^{1,2}(Q_R(\zero))$ for every $R>0$.
By weak compactness and a diagonal argument over integer $R$ and $k$, we may
choose a further subsequence and a function
$H_k\in W_{\loc}^{1,2}(\R^4)$ such that
\[
    H_{n,k}\to H_k
    \quad\text{weakly in }W^{1,2}(Q_R(\zero))
\]
for every $R>0$.

On the one hand, the local uniform convergence of $V_n$
implies that
\[
    H_k=(k-V)^+
    \quad\text{a.e. in }\OO.
\]
On the other hand, every compact subset of
$\R^4\setminus\overline \OO$ is disjoint from $D_n$
for all sufficiently large $n$, and hence,
\[
    H_k=0
    \quad\text{a.e. in }\R^4\setminus \OO,
\]
where we have used the fact that $\partial \OO$ has Lebesgue measure zero.
This means that $H_k$ is precisely the zero extension
of $(k-V)^+$ from $\OO$ to $\R^4$.
Since $H_k\in W_{\loc}^{1,2}(\R^4)$, it follows that
\[
    (k-V)^+=0\quad\text{on }\partial \OO
\]
in the sense of Sobolev traces.
Meanwhile, by weak lower semi-continuity of Sobolev norms,
we obtain
\[
    \sup_{\by_0\in\R^4}
    \left(
        \lVe H_k\rVe_{W^{1,2}(Q_1(\by_0))}
        +\lVe H_k\rVe_{L^4(Q_1(\by_0))}
    \right)
    \les\xG.
\]

Let $t=y_1+1$ be the distance to the face corresponding
to $y_1=-1$.
For $k\in\Z_+$, put
\[
    g_k(t):=\frac{\sqrt{2}}{t+\sqrt{2}/k}.
\]
Then $-g_k''+g_k^3=0$, and $0<g_k\les k$ for $t\ges0$.
Define
\[
    w_k(\by):=(g_k(y_1+1)-V(\by))^+,
    \qquad \by\in \OO,
\]
and we observe
\(
    0\les w_k\les(k-V)^+.
\)
To verify the regularity and boundary trace of $w_k$,
we extend $g_k(y_1+1)$ to $\R^4$ by setting
\[
    G_k(\by):=
    \begin{cases}
        g_k(y_1+1),&y_1>-1,\\
        k,&y_1\les-1.
    \end{cases}
\]
Notice that $G_k$ is Lipschitz continuous on $\R^4$
and that $G_k\les k$.
Denote by $\wtd_k$ the zero extension of $w_k$
from $\OO$ to $\R^4$.
It is easy to see that
\(
    \wtd_k=(H_k+G_k-k)^+.
\)
Since $H_k\in W_{\loc}^{1,2}(\R^4)$, this implies
\(
    \wtd_k\in W_{\loc}^{1,2}(\R^4).
\)
In particular, $w_k$ belongs to $W^{1,2}$ on bounded
subdomains of $\OO$ up to the boundary,
and its trace is zero on $\partial\OO$.

The Kato inequality \eqref{eq:kato-inequality} gives
\[
    -\xD w_k
    \les \one_{\{V<g_k\}}(V^3-g_k^3)
    \les 0
    \quad\text{in }\OO.
\]
For any non-negative $\xf\in C_c^\i(\R^4)$,
take $R>0$ sufficiently large such that
$\supp(\xf)\Subset Q_R(\zero)$.
Since $\widetilde w_k\in W_\loc^{1,2}(\R^4)$
and $\widetilde w_k=0$ a.e. in $\R^4\setminus\OO$,
we have
\[
    \xf w_k\in W_0^{1,2}(\OO\cap Q_R(\zero)).
\]
Hence, by approximation with non-negative
compactly supported smooth functions, we may use
$\xf w_k$ as a test function in the above inequality.
It then follows that
\[
\begin{aligned}
    0
    \ges\int_\OO
        \nabla w_k\cdot\nabla(\xf w_k)\d y=\int_\OO\xf\lve\nabla w_k\rve^2\d y
        +\int_\OO w_k\nabla w_k\cdot\nabla\xf\d y\ges\frac12\int_{\R^4}
        \nabla(\widetilde w_k^2)\cdot\nabla\xf\d y.
\end{aligned}
\]
This means that $\widetilde w_k^2$ is sub-harmonic
on $\R^4$.
Since $0\les\widetilde w_k\les H_k$,
the mean value inequality and H\"older's inequality
imply that
\[
    \widetilde w_k^2(\by)
    \les\frac1{|B_1(\by)|}
        \int_{B_1(\by)}\widetilde w_k^2(\bz)\d z
    \les C\lVe H_k\rVe_{L^4(Q_1(\by))}^2
    \les C\xG^2
\]
for a.e. $\by\in\R^4$.
Consequently,
\(
    \lVe w_k\rVe_{L^\i(\OO)}<\i.
\)
Now all the conditions of Lemma~\ref{lem:comparison-unbounded-domain}
are fulfilled, and hence $w_k=0$ in $\OO$.
Since $t=1$ when $\by=\zero$, we have
\[
    V(\zero)\ges\frac{\sqrt{2}}{1+\sqrt{2}/k}.
\]
Letting $k\to\i$ gives $V(\zero)\ges\sqrt{2}$.

Every sequence $\bx_n$ approaching the boundary $\partial D$
has a subsequence to which the same compactness
argument applies.
Hence, a sequence with
\[
    r_nv(\bx_n)=V_n(\zero)\les\sqrt{2}-\xd
\]
for some $\xd>0$ cannot exist.
This proves the lower bound for
\[
\liminf_{\dist(\bx,\partial D)\downarrow0}\dist(\bx,\partial D)v(\bx).
\]
\end{proof}

\begin{remark}
\label{rem:regularity-renormalized-solution}
For higher odd-order non-linearities $:u^{2q+1}:$, the proper rescaling is $V(y):=r^{1/q}v(x+ry)$, under which the equation becomes
\[
    -\Delta V+ar^2V+ar^{2+1/q}Z
    +\sum_{l=0}^{2q+1}\binom{2q+1}{l}
    r^{l/q}:Z^l:V^{2q+1-l}=0.
\]
Employ the fractional Sobolev estimates in Remark~\ref{rem:renormalized-solution} and Moser iteration of Lemma~\ref{lem:l-infinity-bound}, and one expects to obtain a uniform bound for $r^{1/q}\|v\|_{L^\infty(Q_r(x))}$.
The regularity lifting argument in Lemma~\ref{lem:holder-bound} then yields a uniform bound for $r^{1/q+1/2}\|v\|_{C^{1/2}(Q_r(x))}$.
Once the estimates of rescaled truncations in Lemma~\ref{lem:truncated-bound} are also extended, the rescaling limit solves the deterministic equation $-\Delta V+V^{2q+1}=0$ with boundary blow-up.
By comparison with the corresponding one-dimensional ODE solution, as in Proposition~\ref{prop:boundary-liminf}, we would obtain
\[
    \liminf_{\dist(x,\partial D)\downarrow0}
    \dist(x,\partial D)v(x)^q
    \ges \frac{\sqrt{q+1}}{q}.
\]
This would give the lower bound at the scale of the classical blow-up rate for the higher power.
\end{remark}

\section{Uniqueness with large mass}
\label{sec:uniqueness-renormalized-solution}

This section addresses the path-wise uniqueness of renormalized solutions.
Although the cubic non-linearity is monotone, the terms involving Wick powers in equation \eqref{eq:renormalized-limit} may destroy the coercivity of the equation for the difference of two solutions.
We show that a sufficiently large mass controls these terms in the quadratic form on $D$.

Another difficulty stems from the explosive boundary condition, since the difference of two solutions does not necessarily belong to the usual energy space.
We therefore test the difference equation with a weight. In the boundary layer, the positive potential supplied by Section~\ref{sec:regularity-renormalized-solution} has exactly the inverse-square order needed to control the derivative of that weight.
The resulting mass threshold is sample-dependent and determined by the limiting Wick powers.

Throughout the proof fix a sample point of the event in Corollary~\ref{cor:renormalization-as-convergence}, on which the enhanced noise is defined at every negative order used in Section~\ref{sec:regularity-renormalized-solution}. The arguments of that section are deterministic on this event.
We begin by controlling the negative part of a renormalized solution.
For the subsequent coercivity analysis, it is essential to quantify the dependence of this bound on the mass $a$.
The following result demonstrates that the negative part of $v$ grows at most linearly with $a$.

\begin{lemma}\label{lem:lower-bound}
There is a $\xs(\xi)$-measurable random variable $\xG\ges1$ such that, for every $a\ges1$, each renormalized solution of \eqref{eq:renormalized-limit} satisfies
\[
v\ges-a\xG\quad\text{in }D.
\]
\end{lemma}

\begin{proof}
By Proposition~\ref{prop:boundary-liminf}, we know that $v(\bx)\to+\i$
as $\dist(\bx,\partial D)\to0$.
Hence, $v^-$ has compact support in $D$.
Together with Lemma~\ref{lem:holder-bound} and the truncation condition, this implies that $v^-\in W_0^{1,2}(D)\cap L^\i(D)$.
All Sobolev and interpolation constants below are taken on the fixed cube and are independent of the size of this support.
We set
\[
M:=1+a\lVe z\rVe_{W^{-\xe,\i}(D)},\qquad w:=\frac{v^-}{M}.
\]
For $p\ges2$, use $w^{p-1}$ as a test function for \eqref{eq:renormalized-limit}.
We obtain
\begin{equation}\label{pf:lower-bound-1}
\begin{aligned}
&\int_D\bigg(\frac{4(p-1)}{p^2}\big\lve\nabla(w^{p/2})\big\rve^2+aw^p+M^2w^{p+2}\bigg)\\
&\qquad=\int_D\bigg(\frac{az}{M}w^{p-1}+\frac{\col z^3\col}{M}w^{p-1}-3\col z^2\col w^p+3Mzw^{p+1}\bigg).
\end{aligned}
\end{equation}
For the first term on the right, there holds
\begin{align}
\notag
\int_D\frac{az}{M}w^{p-1}
&\les\frac{a\lVe z\rVe_{W^{-\xe,\i}(D)}}{M}\lVe w^{p-1}\rVe_{W^{\xe,1}(D)}
\les C\lVe w^{p-1}\rVe_{L^1(D)}^{1-\xe}\lVe w^{p-1}\rVe_{W^{1,1}(D)}^{\xe}\\
\label{pf:lower-bound-2}
&\les C\lVe w^{p/2}\rVe_{W^{1,2}(D)}^{\xe}\lVe w\rVe_{L^p(D)}^{\frac{2-\xe}{2}p-1}
\les\frac{1}{4p}\lVe w^{p/2}\rVe_{W^{1,2}(D)}^2+Cp\Big(1+\lVe w\rVe_{L^p(D)}^p\Big)
\end{align}
The second and third integrals can be estimated similarly, and it follows
\begin{align}
\label{pf:lower-bound-3}
\int_D\frac{\col z^3\col}{M}w^{p-1}
&\les\frac{1}{4p}\lVe w^{p/2}\rVe_{W^{1,2}(D)}^2+Cp\lVe\col z^3\col\rVe_{W^{-\xe,\i}(D)}^{\frac{2}{2-\xe}}\Big(1+\lVe w\rVe_{L^p(D)}^p\Big),\\
\label{pf:lower-bound-4}
\int_D-3\col z^2\col w^p
&\les\frac{1}{4p}\lVe w^{p/2}\rVe_{W^{1,2}(D)}^2+Cp\lVe\col z^2\col\rVe_{W^{-\xe,\i}(D)}^{\frac{2}{2-\xe}}\lVe w\rVe_{L^p(D)}^p.
\end{align}
The last term is a bit different.
Actually, we observe
\begin{align}
\notag
\int_D3Mzw^{p+1}
&\les 3M\lVe z\rVe_{W^{-\xe,\i}(D)}\lVe w^{p+1}\rVe_{W^{\xe,1}(D)}\\
\notag
&\les CM\lVe z\rVe_{W^{-\xe,\i}(D)}\lVe w^{p+1}\rVe_{L^1(D)}^{1-\xe}\lVe w^{p+1}\rVe_{W^{1,1}(D)}^{\xe}\\
\notag
&\les CM\lVe z\rVe_{W^{-\xe,\i}(D)}\lVe w\rVe_{L^p(D)}^{\frac{p(1-\xe)}{2}}\lVe w\rVe_{L^{p+2}(D)}^{\frac{(p+2)(1-\xe)}{2}}\lVe w^{p/2}\rVe_{W^{1,2}(D)}^{\xe}\lVe w\rVe_{L^{p+2}(D)}^{\frac{(p+2)\xe}{2}}\\
\notag
&= CM\lVe z\rVe_{W^{-\xe,\i}(D)}\lVe w\rVe_{L^p(D)}^{\frac{p(1-\xe)}{2}}\lVe w\rVe_{L^{p+2}(D)}^{\frac{p+2}{2}}\lVe w^{p/2}\rVe_{W^{1,2}(D)}^{\xe}\\
\label{pf:lower-bound-5}
&\les\frac{1}{4p}\lVe w^{p/2}\rVe_{W^{1,2}(D)}^2+\frac{1}{2}M^2\lVe w\rVe_{L^{p+2}(D)}^{p+2}+Cp\lVe z\rVe_{W^{-\xe,\i}(D)}^{\frac{2}{1-\xe}}\lVe w\rVe_{L^p(D)}^p
\end{align}
Put together \eqref{pf:lower-bound-1}--\eqref{pf:lower-bound-5}, and since $4(p-1)/p^2\ges2/p$, we obtain
\[
\lVe w^{p/2}\rVe_{W^{1,2}(D)}^2+M^2\lVe w\rVe_{L^{p+2}(D)}^{p+2}
\les C\cdot p^2\bigg(1+\sum_{l=1}^3\lVe\col z^l\col\rVe_{W^{-\xe,\i}(D)}^{\frac{2}{1-\xe}}\bigg)\Big(1+\lVe w\rVe_{L^p(D)}^p\Big).
\]
Let $p=2$, and it follows from Young's inequality that
\[
\lVe w^{p/2}\rVe_{W^{1,2}(D)}^2+M^2\lVe w\rVe_{L^4(D)}^4\les\xG,
\]
with the above $\xG$ independent of $a$.
Also, the Sobolev embedding, $W^{1,2}\hookrightarrow L^4$, tells us
\[
\lVe w\rVe_{L^{2p}(D)}^p\les C\cdot p^2\bigg(1+\sum_{l=1}^3\lVe\col z^l\col\rVe_{W^{-\xe,\i}(D)}^{\frac{2}{1-\xe}}\bigg)\Big(1+\lVe w\rVe_{L^p(D)}^p\Big).
\]
Put $K=1+\sum_{l=1}^3\|\col z^l\col\|_{W^{-\xe,\i}(D)}^{2/(1-\xe)}$. For $p=2$ the preceding energy estimate and $M\ges1$ bound $\|w\|_{L^2(D)}$ by a deterministic function of $K$, by Young's inequality. With $Y_p=\max\{1,\|w\|_{L^p(D)}\}$, the last display gives $Y_{2p}\les(2CKp^2)^{1/p}Y_p$, after increasing the deterministic $C\ges1$. For $p=2,4,8,\ldots$ the product of these factors is finite since $\sum_p(1+\log p)/p<\i$ along this sequence. Thus $\|w\|_{L^\i(D)}$ is bounded by a Borel function of $K$ and deterministic constants, uniformly over the solutions and all $a\ges1$. Since $M\les a(1+\|z\|_{W^{-\xe,\i}(D)})$, we can choose a single $\xG$ with the same dependence.
The lower bound of $v$ follows from the definitions of $w$ and $M$. 
\end{proof}

When $z$ is paired with $(v_1+v_2)\xf^2$, differentiation of this function brings in $\nabla v_i$. The preceding lower bound allows a positive shift $v+c$. Testing with $\xf^2/(v+c)$ controls $\xf\nabla\log(v+c)$ with a constant independent of $a$. This motivates us to establish a log-Caccioppoli inequality.

\begin{lemma}\label{lem:log-caccioppoli}
Let $a\ges1$ and let $\xG$ be the random variable in Lemma~\ref{lem:lower-bound}.
Set $c=2a\xG$.
Then there exists another $\xs(\xi)$-measurable random variable $\xG'>0$, independent of $a$ and of the solution $v$, such that for any $\xf\in C_c^{\i}(D)$,
\[
\int_D\frac{\xf^2\lve\nabla v\rve^2}{(v+c)^2}\d\bx
\les\xG'\int_D\big(\lve\nabla\xf\rve^2+v^2\xf^2+c^2\xf^2\big)\d\bx.
\]
\end{lemma}

\begin{proof}
By Lemma~\ref{lem:lower-bound}, we know $v+c\ges c/2>0$.
The compactly supported $W^{1,2}$-function $\frac{\xf^2}{v+c}$ is an admissible test for the equation of $v$, and this gives
\begin{align}
\notag
\int_D\frac{\xf^2\lve\nabla v\rve^2}{(v+c)^2}
&=\int_D\bigg(\frac{2\xf}{v+c}\nabla v\cdot\nabla\xf+\frac{av+v^3}{v+c}\xf^2\\
\label{pf:log-caccioppoli-1}
&\no{=\int_D\bigg(}
+\frac{3v^2+a}{v+c}z\xf^2+\frac{3v}{v+c}\col z^2\col\xf^2+\frac{1}{v+c}\col z^3\col\xf^2\bigg)
\end{align}
Applying Cauchy's and Young's inequalities to the first integral on the right side, we have
\begin{align}
\notag
\int_D\frac{2\xf}{v+c}\nabla v\cdot\nabla\xf
&\les2\bigg(\int_D\frac{\xf^2\lve\nabla v\rve^2}{(v+c)^2}\bigg)^{\frac{1}{2}}\bigg(\int_D\lve\nabla\xf\rve^2\bigg)^{\frac{1}{2}}\\
\label{pf:log-caccioppoli-2}
&\les\frac{1}{4}\int_D\frac{\xf^2\lve\nabla v\rve^2}{(v+c)^2}+4\int_D\lve\nabla\xf\rve^2
\end{align}
Indeed, $v/(v+c)\les1$, and for the second term,
\begin{equation}
\label{pf:log-caccioppoli-3}
\int_D\frac{av+v^3}{v+c}\xf^2
\les\int_D(a\xf^2+v^2\xf^2).
\end{equation}
To deal with the other pairings, we define three functions:
\[
h_1(t):=\frac{3t^2+a}{t+c},\qquad
h_2(t):=\frac{3t}{t+c},\qquad
h_3(t):=\frac{1}{t+c}.
\]
If $t\ges-c/2$, then $|t|/(t+c)\les1$, $c/(t+c)\les2$ and $a/(t+c)\les1$. Differentiation gives $h_1'(t)=3-(3c^2+a)/(t+c)^2$ and $h_2'(t)=3c/(t+c)^2$. Since $c\ges2a\ges2$, these formulas give
\begin{align*}
\lve h_1(t)\rve&\les3\lve t\rve+1,&\lve h_2(t)\rve&\les3,&\lve h_3(t)\rve&\les\frac{2}{c},\\
\lve h_1'(t)\rve&\les20,&\lve h_2'(t)\rve&\les\frac{6}{t+c},&\lve h_3'(t)\rve&\les\frac{2}{c(t+c)}.
\end{align*}
Then it follows from H\"older's inequality that
\begin{align*}
\lVe h_1(v)\xf^2\rVe_{L^1(D)}
&\les3\lVe v\xf\rVe_{L^2(D)}\lVe\xf\rVe_{L^2(D)}+\lVe\xf\rVe_{L^2(D)}^2,\\
\lVe h_2(v)\xf^2\rVe_{L^1(D)}
&\les3\lVe\xf\rVe_{L^2(D)}^2,\qquad
\lVe h_3(v)\xf^2\rVe_{L^1(D)}
\les\frac{2}{c}\lVe\xf\rVe_{L^2(D)}^2,
\end{align*}
and that
\begin{align*}
\lVe h_1(v)\xf^2\rVe_{W^{1,1}(D)}
&\les C\Bigg(\bigg\lVe\frac{\xf\nabla v}{v+c}\bigg\rVe_{L^2(D)}+2\lVe\xf\rVe_{W^{1,2}(D)}\Bigg)\big(\lVe v\xf\rVe_{L^2(D)}+c\lVe\xf\rVe_{L^2(D)}\big),\\
\lVe h_2(v)\xf^2\rVe_{W^{1,1}(D)}
&\les C\Bigg(\bigg\lVe\frac{\xf\nabla v}{v+c}\bigg\rVe_{L^2(D)}+\lVe\xf\rVe_{W^{1,2}(D)}\Bigg)\lVe\xf\rVe_{L^2(D)},\\
\lVe h_3(v)\xf^2\rVe_{W^{1,1}(D)}
&\les C\Bigg(\frac{2}{c}\bigg\lVe\frac{\xf\nabla v}{v+c}\bigg\rVe_{L^2(D)}+\frac{4}{c}\lVe\xf\rVe_{W^{1,2}(D)}\Bigg)\lVe\xf\rVe_{L^2(D)}.
\end{align*}
Use the Sobolev interpolation \eqref{eq:sobolev-interpolation}, and we obtain
\begin{align}
\notag
\sum_{l=1}^{3}&\big\lve\lan\col z^l\col,h_l(v)\xf^2\ran\big\rve\\
\notag
&\les C\sum_{l=1}^{3}\lVe\col z^l\col\rVe_{W^{-\xe,\i}(D)}\Bigg(\bigg\lVe\frac{\xf\nabla v}{v+c}\bigg\rVe_{L^2(D)}+\lVe\xf\rVe_{W^{1,2}(D)}\Bigg)^{\xe}\big(\lVe v\xf\rVe_{L^2(D)}+c\lVe\xf\rVe_{L^2(D)}\big)^{2-\xe}\\
\label{pf:log-caccioppoli-4}
&\les\frac{1}{4}\bigg\lVe\frac{\xf\nabla v}{v+c}\bigg\rVe_{L^2(D)}^2+\xG'\Big(\lVe\xf\rVe_{W^{1,2}(D)}^2+\lVe v\xf\rVe_{L^2(D)}^2+c^2\lVe\xf\rVe_{L^2(D)}^2\Big).
\end{align}
Combining \eqref{pf:log-caccioppoli-1}--\eqref{pf:log-caccioppoli-4} provides the result, since $c^2\ges a,1$. Young's inequality in \eqref{pf:log-caccioppoli-4} uses only $D$, $\xe$ and the three noise norms in its constant. The shift $c$ appears explicitly in the integral on the right.
\end{proof}

Let $v_1,v_2$ be two renormalized solutions satisfying \eqref{eq:renormalized-limit}, and their difference $w=v_1-v_2$ solves the following equation:
\begin{equation}
\label{eq:renormalized-difference}
-\xD w+aw+(v_1^2+v_1v_2+v_2^2)w+3z(v_1+v_2)w+3\col z^{2}\col w=0\quad\text{in }D.
\end{equation}
Define the energy form associated with \eqref{eq:renormalized-difference} by
\begin{equation}
\label{eq:enery-form}
\EE(\xf)=\int_D\big[\lve\nabla\xf\rve^2+a\xf^2+(v_1^2+v_1v_2+v_2^2)\xf^2+3z(v_1+v_2)\xf^2+3\col z^2\col\xf^2\big]\d\bx.
\end{equation}
The term $v_1^2+v_1v_2+v_2^2$ provides a non-negative potential, while the terms involving $z$ and $:z^2:$ have no definite sign and are only defined in the distributional sense.
The key point is to control these random perturbations by the gradient energy and the non-negative potential, up to a lower-order contribution that grows sub-linearly with $a$.

\begin{proposition}\label{prop:coercivity}
Fix $0<\xe<1/4$.
There is a $\xs(\xi)$-measurable random variable $\xG'>0$, depending only on $D$, $\xe$ and the enhanced-noise norms in $W^{-\xe,\i}(D)$, with the following property. On $\xO_0$, for every $a\ges1$, every pair of weak large solutions in the class of Theorem~\ref{thm:renormalized-solution} at this mass, and all $\xf\in C_c^{\i}(D)$,
\[
\EE(\xf)\ges\frac34\int_D\big[\lve\nabla\xf\rve^2+(v_1^2+v_1v_2+v_2^2)\xf^2\big]+\big[a-\xG'(1+a^{\xk})\big]\int_D\xf^2,
\qquad\xk=\frac{4\xe}{1+\xe}.
\]
\end{proposition}

\begin{proof}
Since $(v_1+v_2)^2\les\frac{4}{3}(v_1^2+v_1v_2+v_2^2)$, it follows from Cauchy's inequality that
\[
\lVe(v_1+v_2)\xf^2\rVe_{L^1(D)}\les C\bigg(\int_D(v_1^2+v_1v_2+v_2^2)\xf^2\bigg)^{\frac{1}{2}}\bigg(\int_D\xf^2\bigg)^{\frac{1}{2}}.
\]
Differentiating $(v_1+v_2)\xf^2$ and applying Lemma~\ref{lem:log-caccioppoli}, we obtain, by Poincar\'e's inequality and $v_1^2+v_2^2\les2(v_1^2+v_1v_2+v_2^2)$,
\begin{align*}
\lVe(v_1+v_2)\xf^2\rVe_{W^{1,1}(D)}
&\les C\bigg(\int_D(v_1^2+v_1v_2+v_2^2)\xf^2\bigg)^{\frac{1}{2}}\bigg(\int_D\lve\nabla\xf\rve^2\bigg)^{\frac{1}{2}}\\
&\no{=}
+C\sum_{i=1}^2\bigg(\int_D\frac{\xf^2\lve\nabla v_i\rve^2}{(v_i+c)^2}\bigg)^{\frac{1}{2}}\bigg(\int_D(v_i+c)^2\xf^2\bigg)^{\frac{1}{2}}\\
&\les\xG'\int_D\big[\lve\nabla\xf\rve^2+(v_1^2+v_1v_2+v_2^2)\xf^2+c^2\xf^2\big].
\end{align*}
Consequently, interpolation gives
\begin{align*}
\bigg\lve\int_D3z(v_1+v_2)\xf^2\bigg\rve
&\les\xG'\bigg(\int_D\big[\lve\nabla\xf\rve^2+(v_1^2+v_1v_2+v_2^2)\xf^2\big]\bigg)^{\frac{1-\xe}{2}}\bigg(\int_D\xf^2\bigg)^{\frac{1-\xe}{2}}\\
&\no{=}
\times\bigg(\int_D\big[\lve\nabla\xf\rve^2+(v_1^2+v_1v_2+v_2^2)\xf^2\big]+c^2\int_D\xf^2\bigg)^{\xe}\\
&\les\xG'\bigg(\int_D\big[\lve\nabla\xf\rve^2+(v_1^2+v_1v_2+v_2^2)\xf^2\big]\bigg)^{\frac{1+\xe}{2}}\bigg(\int_D\xf^2\bigg)^{\frac{1-\xe}{2}}\\
&\no{=}
+c^{2\xe}\xG'\bigg(\int_D\big[\lve\nabla\xf\rve^2+(v_1^2+v_1v_2+v_2^2)\xf^2\big]\bigg)^{\frac{1-\xe}{2}}\bigg(\int_D\xf^2\bigg)^{\frac{1+\xe}{2}}.
\end{align*}
Using Young's inequality, we have
\begin{equation}\label{pf:coercivity-1}
\begin{aligned}
\bigg\lve\int_D3z(v_1+v_2)\xf^2\bigg\rve
&\les\frac{1}{8}\int_D\big[\lve\nabla\xf\rve^2+(v_1^2+v_1v_2+v_2^2)\xf^2\big]\\
&\quad+\xG'(1+c^\xk)\int_D\xf^2,
\qquad\xk=\frac{4\xe}{1+\xe}.
\end{aligned}
\end{equation}
Similarly, there holds the estimation as follows
\begin{equation}\label{pf:coercivity-2}
\bigg\lve3\int_D\col z^2\col\xf^2\bigg\rve
\les\xG'\bigg(\int_D\xf^2\bigg)^{1-\frac{\xe}{2}}\bigg(\int_D\lve\nabla\xf\rve^2\bigg)^{\frac{\xe}{2}}
\les\frac{1}{8}\int_D\lve\nabla\xf\rve^2+\xG'\int_D\xf^2.
\end{equation}
Both estimates are absolute bounds on duality pairings. By Lemmas~\ref{lem:lower-bound} and~\ref{lem:log-caccioppoli} their constants before inserting $c$ are Borel functions of the three noise norms, for fixed $D,\xe$. Substituting $c=2a\xG$ replaces $c^\xk$ by $(2\xG)^\xk a^\xk$. Absorbing the first factor into $\xG'$ in \eqref{eq:enery-form} gives one measurable constant for every mass and every pair of solutions.
This proves the proposition.
\end{proof}

Since $\kappa<1$, Proposition~\ref{prop:coercivity} ensures the coercivity of the energy form when the mass $a$ is sufficiently large.
To use this estimate for $w$, we first insert a weight which agrees with $\rho$ near the boundary and is constant farther inside. Proposition~\ref{prop:boundary-liminf} allows $v_i\ges 4/(3\rho)$ in a sufficiently thin layer since $4/3<\sqrt{2}$. There $\frac34(v_1^2+v_1v_2+v_2^2)\ges4/\rho^2$. This is precisely the coefficient required when the square of the weight is differentiated.
Combining these two results, we are now able to prove uniqueness in the weighted class of Theorem~\ref{thm:renormalized-solution}.

\begin{proof}[Proof of Theorem~\ref{thm:uniqueness}]

Let $\xO_0$ be the event of Corollary~\ref{cor:renormalization-as-convergence}, choosing the $\xs(\xi)$-measurable versions constructed there. On this event let $\xG'$ be the constant of Proposition~\ref{prop:coercivity} and set
\[
a_*=\max\{1,\,4\xG',\,(4\xG')^{1/(1-\xk)}\}.
\]
Put $a_*=1$ off $\xO_0$. This gives a measurable threshold finite on $\xO_0$. Fix $\xo\in\xO_0$ and $a>a_*(\xo)$. Then $\xG'\les a/4$ and $\xG'a^\xk\les a/4$.

Fix two renormalized solutions $v_1,v_2$, and let $w=v_1-v_2$.
By Proposition~\ref{prop:coercivity}, at this mass
\begin{equation}
\label{pf:uniqueness-1}
\EE(\xf)\ges\frac{3}{4}\int_D\big[\lve\nabla\xf\rve^2+(v_1^2+v_1v_2+v_2^2)\xf^2\big]+\frac{a}{2}\int_D\xf^2,
\qquad\xf\in C_c^{\i}(D).
\end{equation}
From Proposition~\ref{prop:boundary-liminf}, we know there exists $r>0$ satisfying for $\dist(\bx,\partial D)<r$,
\begin{equation}
\label{pf:uniqueness-2}
v_i(\bx)\ges\frac{4}{3\,\dist(\bx,\partial D)},\qquad i=1,2.
\end{equation}
The width $r$ may depend on the two solutions. It is chosen after the mass threshold has been fixed.
Put $\psi(\bx)=\min\{\dist(\bx,\partial D),r\}$, and for $0<\xd<r$, set $\psi_\xd=(\psi-\xd)^+$.
Since $w\in W_\loc^{1,2}(D)\cap L_\loc^{\i}(D)$ and $\psi_\xd$ has compact support in $D$, both $\psi_\xd^4w$ and $\psi_\xd^2w$ are compactly supported $W^{1,2}$-functions.
The former is an admissible test function for \eqref{eq:renormalized-difference}, and \eqref{pf:uniqueness-1} holds for the latter as well.
Indeed, on a fixed compact support $W^{1,2}$ convergence implies $L^4$ convergence. The product rule then gives $W^{1,1}$ convergence of $(v_1+v_2)\xf^2$ and $\xf^2$ for approximations to $\xf=\psi_\xd^2w$, so both pairings in the form pass to the limit.
Test equation \eqref{eq:renormalized-difference} by $\psi_\xd^4w$, and it follows
\[
\EE(\psi_\xd^2w)=\int_D4w^2\psi_\xd^2\lve\nabla\psi_\xd\rve^2
=4\int_{\xd<\dist(\bx,\partial D)<r}\psi_\xd^2w^2.
\]
The factor $4$ here comes from $|\nabla(\psi_\xd^2)|^2$. The retained potential in \eqref{pf:uniqueness-1} is at least $4/\rho^2$ in the same strip. The two contributions agree in the limit $\xd\downarrow0$.
On the other side, combining \eqref{pf:uniqueness-1} and \eqref{pf:uniqueness-2}, we obtain
\[
\EE(\psi_\xd^2w)
\ges\frac{3}{4}\int_D\big\lve\nabla(\psi_\xd^2w)\big\rve^2+\frac{a}{2}\int_D\psi_\xd^4w^2
\quad+4\int_{\dist(\bx,\partial D)<r}\frac{\psi_\xd^4w^2}{\dist(\bx,\partial D)^2}.
\]
By Lemma~\ref{lem:l-infinity-bound}, $\dist(\bx,\partial D)\lve w(\bx)\rve$ is bounded on $D$, and hence $\psi^2w^2\in L^1(D)$.
The product rule gives $\nabla(\psi_\xd^2w)\to\nabla(\psi^2w)$ a.e. in $D$. The cutoff error is dominated by $4\psi^2w^2$. Letting $\xd\downarrow0$ and applying Fatou's lemma to the lower bound and the dominated convergence theorem to the upper bound, we obtain
\[
\frac{3}{4}\int_D\big\lve\nabla(\psi^2w)\big\rve^2+\frac{a}{2}\int_D\psi^4w^2
+4\int_{\dist(\bx,\partial D)<r}\frac{\psi^4w^2}{\dist(\bx,\partial D)^2}
\les4\int_{\dist(\bx,\partial D)<r}\psi^2w^2.
\]
Since $\psi(\bx)=\dist(\bx,\partial D)$ for $\dist(\bx,\partial D)<r$, this means
\[
\frac{3}{4}\int_D\big\lve\nabla(\psi^2w)\big\rve^2+\frac{a}{2}\int_D\psi^4w^2\les0,
\]
so $w=0$ on $D$.
The proof of uniqueness is finished.
\end{proof}

A consequence from uniqueness with large mass is the stability of renormalized solutions, or say, independence of approximating schemes.
The next corollary says, if the linear part converges to the prescribed Wick powers, the non-linear part is determined uniquely and continuously.

\begin{corollary}\label{cor:approximation-stability}
Fix $0<\xe<1/4$ and let $a_*$ be the threshold constructed for this $\xe$ in the proof of Theorem~\ref{thm:uniqueness}.
Write $\rho(\bx)=\dist(\bx,\partial D)$ and $\mathbf Z=(z,\col z^2\col,\col z^3\col)$ with the Wick prescription of Section~\ref{sec:renormalized-solution}.
Let
\[
\AA=\{(a,\mathbf Z(\xo)):\xo\in\xO_0,\ a>a_*(\xo)\}.
\]
For each $(a,\mathbf Z)\in\AA$ there is a unique remainder $v$ in the class of Theorem~\ref{thm:renormalized-solution}.

\textup{(i)} Suppose $a_n\to a$ and $\mathbf Z_n=(Z_{n,1},Z_{n,2},Z_{n,3})\to\mathbf Z$ in $(W^{-\xe,\i}(D))^3$, where $(a,\mathbf Z)\in\AA$. For each $n$, let $v_n\in W_{\loc}^{1,2}(D)\cap L^4_{\loc}(D)$ be any distributional solution of
\[
-\xD v_n+a_n(v_n+Z_{n,1})+v_n^3+3 Z_{n,1}v_n^2+3 Z_{n,2}v_n+Z_{n,3}=0
\]
with $(v_n-k)^-\in W_0^{1,2}(D)$ for every $k\in\Z_+$. Then
\[
v_n\longrightarrow v\quad\text{in }L^2(D,\rho^2),\qquad
Z_{n,1}+v_n\longrightarrow z+v\quad\text{in }\DD'(D).
\]
Thus two schemes satisfying the above equation and truncated boundary condition give the same limiting solution whenever their data converge to the same pair in $\AA$. Only the limiting pair is required to lie in $\AA$.

\textup{(ii)} The solution map
\[
S:\AA\longrightarrow L^2(D,\rho^2),\qquad
(a,\mathbf Z)\longmapsto v,
\]
is continuous for the relative topology of $\R\times(W^{-\xe,\i}(D))^3$ on $\AA$.
\end{corollary}

\begin{proof}
We first record the estimates for any sequence as in \textup{(i)} for which remainders exist. The three coefficient norms and $|a_n|$ have a common bound. Choose $\psi=\rho/\max\{1,\|\rho\|_{L^\i(D)}\}$ and $\xg=4$. Test by $\psi_\xd^4v_n$ as in Lemma~\ref{lem:renormalized-measurable-compactness}, and by the negative of the truncation as justified in Lemma~\ref{lem:renormalized-identification}. We obtain, for each $k\in\Z_+$,
\[
\sup_n\int_D\rho^4\big(|\nabla v_n|^2+|v_n|^4\big)
+\sup_n\|(v_n-k)^-\|_{W_0^{1,2}(D)}^2\les C_k.
\]
Indeed, \eqref{pf:renormalized-solution-4}--\eqref{pf:renormalized-solution-6} use the coefficients only through their dual norms. In the unweighted test the compactly supported approximations to $H=(v_n-k)^-$ give the pairings with $H^j$, $1\les j\les3$, in \eqref{pf:renormalized-identification-3}--\eqref{pf:renormalized-identification-5}. Thus the constants are uniform also when both $a_n$ and $\mathbf Z_n$ vary. This argument applies in particular to coefficients smooth in $D$ which belong to the stated negative spaces, even if they grow near the boundary.

Every subsequence has a further subsequence converging in $L^2_{\loc}(D)$ and a.e. to a function $\vtd$. This follows by Rellich compactness and exhaustion of the cube. Weak compactness identifies $\nabla\vtd$ locally and gives the weighted energy bound for $\vtd$. This bound with $\rho^4$ implies the bounds for all the weights in Theorem~\ref{thm:renormalized-solution}. For $\xf\in C_c^\i(D)$ and $j=1,2,3$, the products $\xf v_n^j$ are bounded in $W_0^{1,1}(D)$ by the local $W^{1,2}$ and $L^4$ bounds. They converge to $\xf\vtd^j$ in $L^1$ by uniform integrability. Interpolation gives convergence in $W_0^{\xe,1}(D)$. Pairing with the convergent coefficients therefore passes every mixed term to the limit, as in \eqref{pf:renormalized-identification-1}. Weak compactness of each truncation and its strong local $L^2$ limit give $(\vtd-k)^-\in W_0^{1,2}(D)$ for every $k$. Thus every cluster point solves \eqref{eq:renormalized-limit} with the given mass, enhanced noise and boundary condition.

For $(a,\mathbf Z(\xo))\in\AA$, the spectral equations at this fixed sample and mass admit remainders at every cutoff by the deterministic construction in Section~\ref{sec:renormalized-solution}. Their enhanced noises converge by Corollary~\ref{cor:renormalization-as-convergence}. The preceding compactness argument gives existence, and Theorem~\ref{thm:uniqueness} gives uniqueness at the limiting pair. This also shows that $S$ is well defined if a pair has more than one realization. For any sequence in \textup{(i)}, we can now identify $\vtd=S(a,\mathbf Z)=v$.

For $E_\xd=\{\rho<\xd\}$, H\"older's inequality and the weighted fourth-power bound give
\[
\int_{E_\xd}\rho^2|v_n-v|^2
\les |E_\xd|^{1/2}
       \bigg(\int_D\rho^4|v_n-v|^4\bigg)^{1/2}
\les C|E_\xd|^{1/2}.
\]
On $\{\rho\ges\xd\}$ the further subsequence converges in $L^2$. Since $|E_\xd|\downarrow0$, it converges in $L^2(D,\rho^2)$. Every subsequence has such a further subsequence with the same limit, so the entire sequence converges. Adding the first component gives the distributional convergence in \textup{(i)}. A different finite Wick subtraction can change the limiting coefficients and hence the equation.

Finally, if $(a_n,\mathbf Z_n)\to(a,\mathbf Z)$ in $\AA$, the remainders $v_n=S(a_n,\mathbf Z_n)$ satisfy precisely the hypotheses of \textup{(i)}. Applying \textup{(i)} directly gives $S(a_n,\mathbf Z_n)\to S(a,\mathbf Z)$ in $L^2(D,\rho^2)$. The relative topology is metrizable, so this proves \textup{(ii)}.
\end{proof}

\begin{remark}\label{rem:uniqueness-higher-powers}
For higher odd-order non-linearities $:u^{2q+1}:$, difficulty lies in extending the estimate of the negative part and the log-Caccioppoli inequality in Lemma~\ref{lem:lower-bound} and \ref{lem:log-caccioppoli}, so as to establish a coercive estimate analogous to Proposition~\ref{prop:coercivity}.
Let
\[
    P_q(v_1,v_2):=
    \sum_{j=0}^{2q}v_1^{2q-j}v_2^j.
\]
The boundary lower bound discussed in Remark~\ref{rem:regularity-renormalized-solution} would imply
\[
    \liminf_{\operatorname{dist}(x,\partial D)\downarrow0}
    \operatorname{dist}(x,\partial D)^2 P_q(v_1,v_2)
    \ges \frac{(2q+1)(q+1)}{q^2}.
\]
Since
\[
    \frac34\cdot\frac{(2q+1)(q+1)}{q^2}
    > \left(1+\frac1q\right)^2,
\]
the weighted energy argument in the proof of Theorem~\ref{thm:uniqueness} can be adapted by replacing the test function $\rho^4w$ with $\rho^{2+2/q}w$.
This suggests that uniqueness for sufficiently large mass can also be established for elliptic $\Phi_4^{2q+2}$ models.
\end{remark}

\section*{Acknowledgements}
\phantomsection
\addcontentsline{toc}{section}{Acknowledgements}
We acknowledge financial support of EPSRC grant (EP/S005293/2).

\footnotesize
\bibliographystyle{siam}
\bibliography{ref}

\end{document}

%% file: symbol.tex
\def\xa{\alpha}
\def\xb{\beta}
\def\xg{\gamma}
\def\xG{\Gamma}
\def\xd{\delta}
\def\xD{\Delta}
\def\xe{\varepsilon}
\def\xf{\varphi}
\def\xk{\kappa}
\def\xl{\lambda}
\def\xL{\Lambda}
\def\xo{\omega}
\def\xO{\Omega}
\def\xs{\sigma}
\def\xS{\Sigma}
\def\xt{\tau}

\def\zero{\mathbf 0}
\def\one{\mathbf 1}

\def\bj{\mathbf j}
\def\bk{\mathbf k}
\def\bl{\mathbf l}

\def\bv{\mathbf v}
\def\bx{\mathbf x}
\def\by{\mathbf y}
\def\bz{\mathbf z}
\def\bxa{\boldsymbol\xa}
\def\bxb{\boldsymbol\xb}
\def\bxd{\boldsymbol\xd}

\def\E{\mathbb E}

\def\N{\mathbb N}
\def\P{\mathbb P}

\def\R{\mathbb R}

\def\T{\mathbb T}
\def\X{\mathbb X}
\def\Y{\mathbb Y}
\def\Z{\mathbb Z}

\def\AA{\mathcal A}

\def\DD{\mathcal D}
\def\EE{\mathcal E}
\def\FF{\mathcal F}

\def\HH{\mathcal H}
\def\KK{\mathcal K}

\def\NN{\mathcal N}
\def\OO{\mathcal O}

\def\Dba{\overline D}
\def\uba{\overline u}

\def\ulb{\underline u}

\def\fht{\hat f}

\def\xSht{\widehat{\xS}}

\def\vtd{\tilde v}
\def\wtd{\tilde w}

\def\Xtd{\widetilde X}
\def\Ytd{\widetilde Y}

\def\xftd{\widetilde{\xf}}

\def\d{\mathop{}\!\mathrm{d}}
\def\dist{\mathrm{dist}}
\def\e{\mathrm e}
\def\iu{\mathrm i}

\def\loc{\mathrm{loc}}

\def\sgn{\mathrm{sgn}}
\def\supp{\mathrm{supp}}

\def\les{\leqslant}
\def\ges{\geqslant}
\def\lan{\langle}
\def\ran{\rangle}
\def\lve{\lvert}
\def\rve{\rvert}
\def\lVe{\lVert}
\def\rVe{\rVert}
\def\i{\infty}
\def\col{\mathpunct{:}}
\def\no#1{\mathrel{\phantom{#1}}}

%% file: ref.bib
@article {Hess-1974,
    AUTHOR = {Hess, Peter},
     TITLE = {On a class of strongly nonlinear elliptic variational
              inequalities},
   JOURNAL = {Math. Ann.},
  FJOURNAL = {Mathematische Annalen},
    VOLUME = {211},
      YEAR = {1974},
     PAGES = {289--297},
      ISSN = {0025-5831,1432-1807},
   MRCLASS = {47H15 (35J35)},
  MRNUMBER = {367743},
MRREVIEWER = {David\ Kinderlehrer},
       DOI = {10.1007/BF01418226},
       URL = {https://doi.org/10.1007/BF01418226},
}

@article {Keller-1957,
    AUTHOR = {Keller, J. B.},
     TITLE = {On solutions of {$\Delta u=f(u)$}},
   JOURNAL = {Comm. Pure Appl. Math.},
  FJOURNAL = {Communications on Pure and Applied Mathematics},
    VOLUME = {10},
      YEAR = {1957},
     PAGES = {503--510},
      ISSN = {0010-3640,1097-0312},
   MRCLASS = {35.0X},
  MRNUMBER = {91407},
MRREVIEWER = {F.\ W.\ Perkins},
       DOI = {10.1002/cpa.3160100402},
       URL = {https://doi.org/10.1002/cpa.3160100402},
}

@article {Osserman-1957,
    AUTHOR = {Osserman, Robert},
     TITLE = {On the inequality {$\Delta u\geq f(u)$}},
   JOURNAL = {Pacific J. Math.},
  FJOURNAL = {Pacific Journal of Mathematics},
    VOLUME = {7},
      YEAR = {1957},
     PAGES = {1641--1647},
      ISSN = {0030-8730,1945-5844},
   MRCLASS = {35.00},
  MRNUMBER = {98239},
MRREVIEWER = {R.\ M.\ Redheffer},
       URL = {http://projecteuclid.org/euclid.pjm/1103043236},
}

@article {Marcus-Veron-1997,
    AUTHOR = {Marcus, M. and V\'eron, L.},
     TITLE = {Uniqueness and asymptotic behavior of solutions with boundary
              blow-up for a class of nonlinear elliptic equations},
   JOURNAL = {Ann. Inst. H. Poincar\'e{} C Anal. Non Lin\'eaire},
  FJOURNAL = {Annales de l'Institut Henri Poincar\'e{} C. Analyse Non
              Lin\'eaire},
    VOLUME = {14},
      YEAR = {1997},
    NUMBER = {2},
     PAGES = {237--274},
      ISSN = {0294-1449,1873-1430},
   MRCLASS = {35J60 (35B40)},
  MRNUMBER = {1441394},
MRREVIEWER = {Georg\ S.\ Weiss},
       DOI = {10.1016/S0294-1449(97)80146-1},
       URL = {https://doi.org/10.1016/S0294-1449(97)80146-1},
}

@article {Marcus-Veron-2006,
    AUTHOR = {Marcus, Moshe and V\'eron, Laurent},
     TITLE = {Maximal solutions of semilinear elliptic equations with
              locally integrable forcing term},
   JOURNAL = {Israel J. Math.},
  FJOURNAL = {Israel Journal of Mathematics},
    VOLUME = {152},
      YEAR = {2006},
     PAGES = {333--348},
      ISSN = {0021-2172,1565-8511},
   MRCLASS = {35J60 (35J25)},
  MRNUMBER = {2214467},
MRREVIEWER = {Lidia\ Sk\'ora},
       DOI = {10.1007/BF02771990},
       URL = {https://doi.org/10.1007/BF02771990},
}

@article {Garcia-Melian-2016,
    AUTHOR = {Garc\'ia-Meli\'an, Jorge},
     TITLE = {Large solutions for an elliptic equation with a nonhomogeneous
              term},
   JOURNAL = {J. Math. Anal. Appl.},
  FJOURNAL = {Journal of Mathematical Analysis and Applications},
    VOLUME = {434},
      YEAR = {2016},
    NUMBER = {1},
     PAGES = {872--881},
      ISSN = {0022-247X,1096-0813},
   MRCLASS = {35J91 (35A01 35A02 35B44)},
  MRNUMBER = {3404590},
       DOI = {10.1016/j.jmaa.2015.09.041},
       URL = {https://doi.org/10.1016/j.jmaa.2015.09.041},
}

@article {Leonori-2007,
    AUTHOR = {Leonori, Tommaso},
     TITLE = {Large solutions for a class of nonlinear elliptic equations with gradient terms},
   JOURNAL = {Adv. Nonlinear Stud.},
  FJOURNAL = {Advanced Nonlinear Studies},
    VOLUME = {7},
      YEAR = {2007},
    NUMBER = {2},
     PAGES = {237--269},
      ISSN = {1536-1365,2169-0375},
   MRCLASS = {35J60 (35B45 35J25)},
  MRNUMBER = {2308039},
       DOI = {10.1515/ans-2007-0204},
       URL = {https://doi.org/10.1515/ans-2007-0204},
}

@article {Hairer-Ryser-Weber-2012,
    AUTHOR = {Hairer, Martin and Ryser, Marc D. and Weber, Hendrik},
     TITLE = {Triviality of the 2{D} stochastic {A}llen-{C}ahn equation},
   JOURNAL = {Electron. J. Probab.},
  FJOURNAL = {Electronic Journal of Probability},
    VOLUME = {17},
      YEAR = {2012},
   NUMBER={39},
     PAGES = {1--14},
      ISSN = {1083-6489},
   MRCLASS = {60H15},
  MRNUMBER = {2928722},
MRREVIEWER = {Sergey\ V.\ Lototsky},
       DOI = {10.1214/EJP.v17-1731},
       URL = {https://doi.org/10.1214/EJP.v17-1731},
}

@article {Oh-Okamoto-Robert-2020,
    AUTHOR = {Oh, Tadahiro and Okamoto, Mamoru and Robert, Tristan},
     TITLE = {A remark on triviality for the two-dimensional stochastic
              nonlinear wave equation},
   JOURNAL = {Stochastic Process. Appl.},
  FJOURNAL = {Stochastic Processes and their Applications},
    VOLUME = {130},
      YEAR = {2020},
    NUMBER = {9},
     PAGES = {5838--5864},
      ISSN = {0304-4149,1879-209X},
   MRCLASS = {35R60 (35L15 35L71 60H15)},
  MRNUMBER = {4127348},
MRREVIEWER = {Baris\ Evren\ Ugurcan},
       DOI = {10.1016/j.spa.2020.05.010},
       URL = {https://doi.org/10.1016/j.spa.2020.05.010},
}

@book {Gilbarg-Trudinger-2001,
    AUTHOR = {Gilbarg, David and Trudinger, Neil S.},
     TITLE = {Elliptic partial differential equations of second order},
    SERIES = {Classics in Mathematics},
      NOTE = {Reprint of the 1998 edition},
 PUBLISHER = {Springer-Verlag, Berlin},
      YEAR = {2001},
     PAGES = {xiv+517},
      ISBN = {3-540-41160-7},
   MRCLASS = {35-02 (35Jxx)},
  MRNUMBER = {1814364},
}

@article {Hairer-Le-Rosati-2023,
    AUTHOR = {Hairer, Martin and L\^e, Khoa and Rosati, Tommaso},
     TITLE = {The {A}llen-{C}ahn equation with generic initial datum},
   JOURNAL = {Probab. Theory Related Fields},
  FJOURNAL = {Probability Theory and Related Fields},
    VOLUME = {186},
      YEAR = {2023},
    NUMBER = {3-4},
     PAGES = {957--998},
      ISSN = {0178-8051,1432-2064},
   MRCLASS = {60H15 (35R60 53E10)},
  MRNUMBER = {4603398},
MRREVIEWER = {Sergey\ V.\ Lototsky},
       DOI = {10.1007/s00440-023-01198-5},
       URL = {https://doi.org/10.1007/s00440-023-01198-5},
}

@article {Gabriel-Rosati-Zygouras-2025,
    AUTHOR = {Gabriel, Simon and Rosati, Tommaso and Zygouras, Nikos},
     TITLE = {The {A}llen-{C}ahn equation with weakly critical random
              initial datum},
   JOURNAL = {Probab. Theory Related Fields},
  FJOURNAL = {Probability Theory and Related Fields},
    VOLUME = {192},
      YEAR = {2025},
    NUMBER = {3-4},
     PAGES = {1373--1446},
      ISSN = {0178-8051,1432-2064},
   MRCLASS = {60H15 (35R60)},
  MRNUMBER = {4940332},
       DOI = {10.1007/s00440-024-01312-1},
       URL = {https://doi.org/10.1007/s00440-024-01312-1},
}

@article {Jones-1991,
    AUTHOR = {Jones, Dixon J.},
     TITLE = {Continued powers and roots},
   JOURNAL = {Fibonacci Quart.},
  FJOURNAL = {The Fibonacci Quarterly. The Official Journal of the Fibonacci
              Association},
    VOLUME = {29},
      YEAR = {1991},
    NUMBER = {1},
     PAGES = {37--46},
      ISSN = {0015-0517,2541-340X},
   MRCLASS = {11A67},
  MRNUMBER = {1089518},
MRREVIEWER = {Les\ Davison},
       DOI = {10.1080/00150517.1991.12429454},
       URL = {https://doi.org/10.1080/00150517.1991.12429454},
}

@incollection {Loewner-Nirenberg-1974,
    AUTHOR = {Loewner, Charles and Nirenberg, Louis},
     TITLE = {Partial differential equations invariant under conformal or
              projective transformations},
 BOOKTITLE = {Contributions to analysis (a collection of papers dedicated to
              {L}ipman {B}ers)},
     PAGES = {245--272},
 PUBLISHER = {Academic Press, New York-London},
      YEAR = {1974},
   MRCLASS = {35J65 (53C45)},
  MRNUMBER = {358078},
MRREVIEWER = {R.\ Osserman},
}

@article {Nelson-1973,
    AUTHOR = {Nelson, Edward},
     TITLE = {The free {M}arkoff field},
   JOURNAL = {J. Functional Analysis},
  FJOURNAL = {Journal of Functional Analysis},
    VOLUME = {12},
      YEAR = {1973},
     PAGES = {211--227},
      ISSN = {0022-1236},
   MRCLASS = {81.53},
  MRNUMBER = {343816},
MRREVIEWER = {J.\ Glimm},
       DOI = {10.1016/0022-1236(73)90025-6},
       URL = {https://doi.org/10.1016/0022-1236(73)90025-6},
}

@article {Albeverio-DeVecchi-Gubinelli-2020,
    AUTHOR = {Albeverio, Sergio and De Vecchi, Francesco C. and Gubinelli,
              Massimiliano},
     TITLE = {Elliptic stochastic quantization},
   JOURNAL = {Ann. Probab.},
  FJOURNAL = {The Annals of Probability},
    VOLUME = {48},
      YEAR = {2020},
    NUMBER = {4},
     PAGES = {1693--1741},
      ISSN = {0091-1798,2168-894X},
   MRCLASS = {60H15 (81Q60 82B44)},
  MRNUMBER = {4124523},
MRREVIEWER = {Vassili\ N.\ Kolokol\cprime tsov},
       DOI = {10.1214/19-AOP1404},
       URL = {https://doi.org/10.1214/19-AOP1404},
}

@article {Albeverio-DeVecchi-Gubinelli-2021,
    AUTHOR = {Albeverio, Sergio and De Vecchi, Francesco C. and Gubinelli,
              Massimiliano},
     TITLE = {The elliptic stochastic quantization of some two dimensional
              {E}uclidean {QFT}s},
   JOURNAL = {Ann. Inst. Henri Poincar\'e{} Probab. Stat.},
  FJOURNAL = {Annales de l'Institut Henri Poincar\'e{} Probabilit\'es et
              Statistiques},
    VOLUME = {57},
      YEAR = {2021},
    NUMBER = {4},
     PAGES = {2372--2414},
      ISSN = {0246-0203,1778-7017},
   MRCLASS = {60H15 (81T08 81T40)},
  MRNUMBER = {4415393},
MRREVIEWER = {Minoru\ Washizu\ Yoshida},
       DOI = {10.1214/20-aihp1145},
       URL = {https://doi.org/10.1214/20-aihp1145},
}

@article {Gubinelli-Hofmanova-2019,
    AUTHOR = {Gubinelli, Massimiliano and Hofmanov\'a, Martina},
     TITLE = {Global solutions to elliptic and parabolic {$\Phi^4$} models
              in {E}uclidean space},
   JOURNAL = {Comm. Math. Phys.},
  FJOURNAL = {Communications in Mathematical Physics},
    VOLUME = {368},
      YEAR = {2019},
    NUMBER = {3},
     PAGES = {1201--1266},
      ISSN = {0010-3616,1432-0916},
   MRCLASS = {35Q40 (35J91 35K91 35R60 60H15 60H99 81T17 82C31)},
  MRNUMBER = {3951704},
MRREVIEWER = {Peter\ Bernard\ Weichman},
       DOI = {10.1007/s00220-019-03398-4},
       URL = {https://doi.org/10.1007/s00220-019-03398-4},
}

@article {Hairer-2014,
    AUTHOR = {Hairer, M.},
     TITLE = {A theory of regularity structures},
   JOURNAL = {Invent. Math.},
  FJOURNAL = {Inventiones Mathematicae},
    VOLUME = {198},
      YEAR = {2014},
    NUMBER = {2},
     PAGES = {269--504},
      ISSN = {0020-9910,1432-1297},
   MRCLASS = {60H15 (35R60 60H40 81S20 82C28)},
  MRNUMBER = {3274562},
MRREVIEWER = {Dora\ Sele\v si},
       DOI = {10.1007/s00222-014-0505-4},
       URL = {https://doi.org/10.1007/s00222-014-0505-4},
}

@article {Catellier-Chouk-2018,
    AUTHOR = {Catellier, R\'emi and Chouk, Khalil},
     TITLE = {Paracontrolled distributions and the 3-dimensional stochastic
              quantization equation},
   JOURNAL = {Ann. Probab.},
  FJOURNAL = {The Annals of Probability},
    VOLUME = {46},
      YEAR = {2018},
    NUMBER = {5},
     PAGES = {2621--2679},
      ISSN = {0091-1798,2168-894X},
   MRCLASS = {60H15 (35K15 35R60 42B25 60H40)},
  MRNUMBER = {3846835},
MRREVIEWER = {Dora\ Sele\v si},
       DOI = {10.1214/17-AOP1235},
       URL = {https://doi.org/10.1214/17-AOP1235},
}

@article {Kupiainen-2016,
    AUTHOR = {Kupiainen, Antti},
     TITLE = {Renormalization group and stochastic {PDE}s},
   JOURNAL = {Ann. Henri Poincar\'e},
  FJOURNAL = {Annales Henri Poincar\'e. A Journal of Theoretical and
              Mathematical Physics},
    VOLUME = {17},
      YEAR = {2016},
    NUMBER = {3},
     PAGES = {497--535},
      ISSN = {1424-0637,1424-0661},
   MRCLASS = {35R60 (35A30 35K91 81T17)},
  MRNUMBER = {3459120},
MRREVIEWER = {Le\ Chen},
       DOI = {10.1007/s00023-015-0408-y},
       URL = {https://doi.org/10.1007/s00023-015-0408-y},
}

@article {Mourrat-Weber-2017-1,
    AUTHOR = {Mourrat, Jean-Christophe and Weber, Hendrik},
     TITLE = {Global well-posedness of the dynamic {$\Phi^4$} model in the
              plane},
   JOURNAL = {Ann. Probab.},
  FJOURNAL = {The Annals of Probability},
    VOLUME = {45},
      YEAR = {2017},
    NUMBER = {4},
     PAGES = {2398--2476},
      ISSN = {0091-1798,2168-894X},
   MRCLASS = {81T27 (35B30 35K58 35R60 60H15 81T40)},
  MRNUMBER = {3693966},
MRREVIEWER = {Dimitri\ Petritis},
       DOI = {10.1214/16-AOP1116},
       URL = {https://doi.org/10.1214/16-AOP1116},
}

@article {Mourrat-Weber-2017-2,
    AUTHOR = {Mourrat, Jean-Christophe and Weber, Hendrik},
     TITLE = {The dynamic {$\Phi^4_3$} model comes down from infinity},
   JOURNAL = {Comm. Math. Phys.},
  FJOURNAL = {Communications in Mathematical Physics},
    VOLUME = {356},
      YEAR = {2017},
    NUMBER = {3},
     PAGES = {673--753},
      ISSN = {0010-3616,1432-0916},
   MRCLASS = {60H15 (35K15 35K91 35R60)},
  MRNUMBER = {3719541},
       DOI = {10.1007/s00220-017-2997-4},
       URL = {https://doi.org/10.1007/s00220-017-2997-4},
}

@article {Gubinelli-Koch-Oh-2018,
    AUTHOR = {Gubinelli, Massimiliano and Koch, Herbert and Oh, Tadahiro},
     TITLE = {Renormalization of the two-dimensional stochastic nonlinear
              wave equations},
   JOURNAL = {Trans. Amer. Math. Soc.},
  FJOURNAL = {Transactions of the American Mathematical Society},
    VOLUME = {370},
      YEAR = {2018},
    NUMBER = {10},
     PAGES = {7335--7359},
      ISSN = {0002-9947,1088-6850},
   MRCLASS = {35L71 (35L15 35R60 60H15)},
  MRNUMBER = {3841850},
MRREVIEWER = {Jan\ I.\ Seidler},
       DOI = {10.1090/tran/7452},
       URL = {https://doi.org/10.1090/tran/7452},
}

@article {Gubinelli-Koch-Oh-Tolomeo-2022,
    AUTHOR = {Gubinelli, Massimiliano and Koch, Herbert and Oh, Tadahiro and
              Tolomeo, Leonardo},
     TITLE = {Global dynamics for the two-dimensional stochastic nonlinear
              wave equations},
   JOURNAL = {Int. Math. Res. Not. IMRN},
  FJOURNAL = {International Mathematics Research Notices. IMRN},
      YEAR = {2022},
    NUMBER = {21},
     PAGES = {16954--16999},
      ISSN = {1073-7928,1687-0247},
   MRCLASS = {60H15 (58J45)},
  MRNUMBER = {4504911},
MRREVIEWER = {Le\ Chen},
       DOI = {10.1093/imrn/rnab084},
       URL = {https://doi.org/10.1093/imrn/rnab084},
}

@article {Nagumo-1954,
    AUTHOR = {Nagumo, Mitio},
     TITLE = {On principally linear elliptic differential equations of the
              second order},
   JOURNAL = {Osaka Math. J.},
  FJOURNAL = {Osaka Mathematical Journal},
    VOLUME = {6},
      YEAR = {1954},
     PAGES = {207--229},
      ISSN = {0388-0699},
   MRCLASS = {35.0X},
  MRNUMBER = {70014},
MRREVIEWER = {M.\ H.\ Protter},
}

@article {Brezis-Mironescu-2018,
    AUTHOR = {Brezis, Ha\"im and Mironescu, Petru},
     TITLE = {Gagliardo-{N}irenberg inequalities and non-inequalities: the
              full story},
   JOURNAL = {Ann. Inst. H. Poincar\'e{} C Anal. Non Lin\'eaire},
  FJOURNAL = {Annales de l'Institut Henri Poincar\'e{} C. Analyse Non
              Lin\'eaire},
    VOLUME = {35},
      YEAR = {2018},
    NUMBER = {5},
     PAGES = {1355--1376},
      ISSN = {0294-1449,1873-1430},
   MRCLASS = {35A23 (26D10)},
  MRNUMBER = {3813967},
MRREVIEWER = {Jean\ Van Schaftingen},
       DOI = {10.1016/j.anihpc.2017.11.007},
       URL = {https://doi.org/10.1016/j.anihpc.2017.11.007},
}

@book {Triebel-2006,
    AUTHOR = {Triebel, Hans},
     TITLE = {Theory of function spaces. {III}},
    SERIES = {Monographs in Mathematics},
    VOLUME = {100},
 PUBLISHER = {Birkh\"auser Verlag, Basel},
      YEAR = {2006},
     PAGES = {xii+426},
      ISBN = {978-3-7643-7581-2; 3-7643-7581-7},
   MRCLASS = {46E35 (46-02)},
  MRNUMBER = {2250142},
MRREVIEWER = {Lubo\v s\ Pick},
}

@book {Triebel-2020,
    AUTHOR = {Triebel, Hans},
     TITLE = {Theory of function spaces {IV}},
    SERIES = {Monographs in Mathematics},
    VOLUME = {107},
 PUBLISHER = {Birkh\"auser/Springer, Cham},
      YEAR = {2020},
     PAGES = {x+160},
      ISBN = {978-3-030-35890-7; 978-3-030-35891-4},
   MRCLASS = {46-02 (42B35 42C40 46E30 46E35)},
  MRNUMBER = {4298338},
MRREVIEWER = {Petr\ Gurka},
       DOI = {10.1007/978-3-030-35891-4},
       URL = {https://doi.org/10.1007/978-3-030-35891-4},
}

@book {Nualart-2006,
    AUTHOR = {Nualart, David},
     TITLE = {The {M}alliavin calculus and related topics},
    SERIES = {Probability and its Applications (New York)},
   EDITION = {Second},
 PUBLISHER = {Springer-Verlag, Berlin},
      YEAR = {2006},
     PAGES = {xiv+382},
      ISBN = {978-3-540-28328-7; 3-540-28328-5},
   MRCLASS = {60-02 (60H07 60H30)},
  MRNUMBER = {2200233},
MRREVIEWER = {Daniel\ Ocone},
}

@article {Bally-Saussereau-2004,
    AUTHOR = {Bally, Vlad and Saussereau, Bruno},
     TITLE = {A relative compactness criterion in {W}iener-{S}obolev spaces
              and application to semi-linear stochastic {PDE}s},
   JOURNAL = {J. Funct. Anal.},
  FJOURNAL = {Journal of Functional Analysis},
    VOLUME = {210},
      YEAR = {2004},
    NUMBER = {2},
     PAGES = {465--515},
      ISSN = {0022-1236,1096-0783},
   MRCLASS = {46E35 (35R60 46E50 46N30 60H15)},
  MRNUMBER = {2053495},
MRREVIEWER = {Vladimir\ I.\ Bogachev},
       DOI = {10.1016/S0022-1236(03)00236-2},
       URL = {https://doi.org/10.1016/S0022-1236(03)00236-2},
}

@book {DaPrato-Zabczyk-2014,
    AUTHOR = {Da Prato, Giuseppe and Zabczyk, Jerzy},
     TITLE = {Stochastic equations in infinite dimensions},
    SERIES = {Encyclopedia of Mathematics and its Applications},
    VOLUME = {152},
   EDITION = {Second},
 PUBLISHER = {Cambridge University Press, Cambridge},
      YEAR = {2014},
     PAGES = {xviii+493},
      ISBN = {978-1-107-05584-1},
   MRCLASS = {60H15 (34F05 34Gxx)},
  MRNUMBER = {3236753},
MRREVIEWER = {David\ Nualart},
       DOI = {10.1017/CBO9781107295513},
       URL = {https://doi.org/10.1017/CBO9781107295513},
}

@incollection {DaPrato-Tubaro-2023,
    AUTHOR = {Da Prato, Giuseppe and Tubaro, Luciano},
     TITLE = {Wick powers in stochastic {PDE}s: an introduction},
 BOOKTITLE = {Quantum and stochastic mathematical physics},
    SERIES = {Springer Proc. Math. Stat.},
    VOLUME = {377},
     PAGES = {1--15},
 PUBLISHER = {Springer, Cham},
      YEAR = {2023},
      ISBN = {978-3-031-14030-3; 978-3-031-14031-0},
   MRCLASS = {35R60 (37L55 60H40 60J65)},
  MRNUMBER = {4592556},
       DOI = {10.1007/978-3-031-14031-0\_1},
}

@book {DaPrato-Zabczyk-1996,
    AUTHOR = {Da Prato, G. and Zabczyk, J.},
     TITLE = {Ergodicity for infinite-dimensional systems},
    SERIES = {London Mathematical Society Lecture Note Series},
    VOLUME = {229},
 PUBLISHER = {Cambridge University Press, Cambridge},
      YEAR = {1996},
     PAGES = {xii+339},
      ISBN = {0-521-57900-7},
   MRCLASS = {60H15 (28D05 60J25 60J35)},
  MRNUMBER = {1417491},
MRREVIEWER = {Bohdan\ Maslowski},
       DOI = {10.1017/CBO9780511662829},
       URL = {https://doi.org/10.1017/CBO9780511662829},
}

@article {Sickel-Triebel-1995,
    AUTHOR = {Sickel, W. and Triebel, H.},
     TITLE = {H\"older inequalities and sharp embeddings in function spaces
              of {$B^s_{pq}$} and {$F^s_{pq}$} type},
   JOURNAL = {Z. Anal. Anwendungen},
  FJOURNAL = {Zeitschrift f\"ur Analysis und ihre Anwendungen. Journal for
              Analysis and its Applications},
    VOLUME = {14},
      YEAR = {1995},
    NUMBER = {1},
     PAGES = {105--140},
      ISSN = {0232-2064,1661-4534},
   MRCLASS = {46E35 (26D15)},
  MRNUMBER = {1327495},
MRREVIEWER = {S.\ K.\ Vodop\cprime yanov},
       DOI = {10.4171/ZAA/666},
       URL = {https://doi.org/10.4171/ZAA/666},
}

@article {Kuratowski-Ryll-Nardzewski-1965,
    AUTHOR = {Kuratowski, K. and Ryll-Nardzewski, C.},
     TITLE = {A general theorem on selectors},
   JOURNAL = {Bull. Acad. Polon. Sci. S\'er. Sci. Math. Astronom. Phys.},
  FJOURNAL = {Bulletin de l'Acad\'emie Polonaise des Sciences. S\'erie des
              Sciences Math\'ematiques, Astronomiques et Physiques},
    VOLUME = {13},
      YEAR = {1965},
     PAGES = {397--403},
      ISSN = {0001-4117},
   MRCLASS = {54.65},
  MRNUMBER = {188994},
MRREVIEWER = {J.\ M.\ Day},
}

@book {Aliprantis-Border-2006,
    AUTHOR = {Aliprantis, Charalambos D. and Border, Kim C.},
     TITLE = {Infinite dimensional analysis},
   EDITION = {Third},
      NOTE = {A hitchhiker's guide},
 PUBLISHER = {Springer, Berlin},
      YEAR = {2006},
     PAGES = {xxii+703},
      ISBN = {978-3-540-32696-0; 3-540-32696-0},
   MRCLASS = {46-01 (28D05 46N10 47-01 54-01 60B10 60J05)},
  MRNUMBER = {2378491},
}

@article {Kato-1972,
    AUTHOR = {Kato, Tosio},
     TITLE = {Schr\"odinger operators with singular potentials},
   JOURNAL = {Israel J. Math.},
  FJOURNAL = {Israel Journal of Mathematics},
    VOLUME = {13},
      YEAR = {1972},
     PAGES = {135--148},
      ISSN = {0021-2172},
   MRCLASS = {47F05 (35J10)},
  MRNUMBER = {333833},
MRREVIEWER = {Teruo\ Ikebe},
       DOI = {10.1007/BF02760233},
       URL = {https://doi.org/10.1007/BF02760233},
}

@book {Grafakos-2014,
    AUTHOR = {Grafakos, Loukas},
     TITLE = {Classical {F}ourier analysis},
    SERIES = {Graduate Texts in Mathematics},
    VOLUME = {249},
   EDITION = {Third},
 PUBLISHER = {Springer, New York},
      YEAR = {2014},
     PAGES = {xviii+638},
      ISBN = {978-1-4939-1193-6; 978-1-4939-1194-3},
   MRCLASS = {42-01 (42Bxx)},
  MRNUMBER = {3243734},
MRREVIEWER = {Atanas\ G.\ Stefanov},
       DOI = {10.1007/978-1-4939-1194-3},
       URL = {https://doi.org/10.1007/978-1-4939-1194-3},
}

@book {Grisvard-1985,
    AUTHOR = {Grisvard, P.},
     TITLE = {Elliptic problems in nonsmooth domains},
    SERIES = {Monographs and Studies in Mathematics},
    VOLUME = {24},
 PUBLISHER = {Pitman (Advanced Publishing Program), Boston, MA},
      YEAR = {1985},
     PAGES = {xiv+410},
      ISBN = {0-273-08647-2},
   MRCLASS = {35J25 (35-02)},
  MRNUMBER = {775683},
MRREVIEWER = {P.\ Szeptycki},
}

@article {Barraquand-Krajenbrink-LeDoussal-2020,
    AUTHOR = {Barraquand, Guillaume and Krajenbrink, Alexandre and Le Doussal, Pierre},
     TITLE = {Half-space stationary {K}ardar--{P}arisi--{Z}hang equation},
   JOURNAL = {J. Stat. Phys.},
    VOLUME = {181},
      YEAR = {2020},
    NUMBER = {4},
     PAGES = {1149--1203},
       DOI = {10.1007/s10955-020-02622-z},
       URL = {https://doi.org/10.1007/s10955-020-02622-z},
}

@article {Parekh-2022,
    AUTHOR = {Parekh, Shalin},
     TITLE = {Positive random walks and an identity for half-space {SPDE}s},
   JOURNAL = {Electron. J. Probab.},
    VOLUME = {27},
      YEAR = {2022},
     PAGES = {1--47},
      NOTE = {Article No. 45},
       DOI = {10.1214/22-EJP775},
       URL = {https://doi.org/10.1214/22-EJP775},
}

@article {Parisi-Sourlas-1979,
    AUTHOR = {Parisi, Giorgio and Sourlas, Nicolas},
     TITLE = {Random magnetic fields, supersymmetry, and negative dimensions},
   JOURNAL = {Phys. Rev. Lett.},
    VOLUME = {43},
    NUMBER = {11},
      YEAR = {1979},
     PAGES = {744--745},
       DOI = {10.1103/PhysRevLett.43.744},
       URL = {https://doi.org/10.1103/PhysRevLett.43.744},
}

@article {Gerencser-Hairer-2019,
    AUTHOR = {Gerencs\'er, M\'at\'e and Hairer, Martin},
     TITLE = {Singular {SPDE}s in domains with boundaries},
   JOURNAL = {Probab. Theory Related Fields},
    VOLUME = {173},
      YEAR = {2019},
    NUMBER = {3-4},
     PAGES = {697--758},
       DOI = {10.1007/s00440-018-0841-1},
       URL = {https://doi.org/10.1007/s00440-018-0841-1},
}

@article {Gerencser-Hairer-2022,
    AUTHOR = {Gerencs\'er, M\'at\'e and Hairer, Martin},
     TITLE = {Boundary renormalisation of {SPDE}s},
   JOURNAL = {Comm. Partial Differential Equations},
    VOLUME = {47},
      YEAR = {2022},
    NUMBER = {10},
     PAGES = {2070--2123},
       DOI = {10.1080/03605302.2022.2109173},
       URL = {https://doi.org/10.1080/03605302.2022.2109173},
}

@article {Han-Shen-2020,
    AUTHOR = {Han, Qing and Shen, Weiming},
     TITLE = {The {L}oewner--{N}irenberg problem in singular domains},
   JOURNAL = {J. Funct. Anal.},
    VOLUME = {279},
      YEAR = {2020},
    NUMBER = {6},
      NOTE = {Article 108604},
       DOI = {10.1016/j.jfa.2020.108604},
       URL = {https://doi.org/10.1016/j.jfa.2020.108604},
}

@article {Han-Jiang-Shen-2024,
    AUTHOR = {Han, Qing and Jiang, Xumin and Shen, Weiming},
     TITLE = {The {L}oewner--{N}irenberg problem in cones},
   JOURNAL = {J. Funct. Anal.},
    VOLUME = {287},
      YEAR = {2024},
    NUMBER = {8},
      NOTE = {Article 110566},
       DOI = {10.1016/j.jfa.2024.110566},
       URL = {https://doi.org/10.1016/j.jfa.2024.110566},
}
